\pdfoutput=1
\documentclass[12pt]{amsart}
\usepackage{amsmath, amssymb, amsthm, bbm}
\usepackage{enumitem}
\usepackage{xcolor}
\usepackage[UKenglish]{isodate}
\usepackage{graphicx}
\usepackage{float}
\usepackage[font=small,labelfont=it]{caption}
\usepackage{subcaption}
\usepackage{hyperref}
\usepackage{geometry}
\usepackage{mathtools}
\usepackage{booktabs}
\usepackage{array}
\mathtoolsset{showonlyrefs}

\DeclareMathOperator{\Var}{\mathsf{Var}}

\DeclareMathOperator*{\argmin}{arg\,min}

\newcommand{\e}{\mathrm e}

\newcolumntype{L}[1]{>{\raggedright\arraybackslash}p{#1}}

\newtheorem{theorem}{Theorem}[section]
\newtheorem{proposition}[theorem]{Proposition}
\newtheorem{lemma}[theorem]{Lemma}
\newtheorem{corollary}[theorem]{Corollary}
\newtheorem{assumption}[theorem]{Assumption}
\newtheorem{definition}[theorem]{Definition}
\newtheorem{remark}[theorem]{Remark}
\newtheorem{example}[theorem]{Example}

\makeatletter
\@namedef{subjclassname@2020}{\textup{2020}Mathematics Subject Classification}
\makeatother

\makeatletter
\newcommand{\jelclass}[2][2024]{%
  \def\@jelclass{%
    \textup{#1} \emph{JEL Classification:} #2%
  }%
}
\newcommand{\@setjelclass}{%
  \ifx\@jelclass\@empty\else
    \par\addvspace\medskipamount
    \noindent\@jelclass\par
  \fi
}
\let\@jelclass\@empty
\makeatother

\title[Eligibility Traces for Adaptive Score-Driven Filters]{Adaptive gain learning in score-driven filters: eligibility traces and quasi-traces}

\jelclass[]{C14, C22, C58, G12.}
\subjclass[2020]{62M10; 62F35; 62L20; 62P20; 90C25}

\keywords{Score-driven filters; observation-driven models; adaptive gain; eligibility trace; online learning; predictive loss;financial volatility}

\author[Livieri]{Giulia Livieri}
\author[Palmari]{Gianluca Palmari}
\address{G.\ Livieri: The London School of Economics and Political Science, Dept.\ Statistics, Columbia House, 69 Aldwych, London, United Kingdom.}
\email{\href{mailto:g.livieri@lse.ac.uk}{g.livieri@lse.ac.uk}}
\address{G.\ Palmari: Scuola Normale Superiore, Piazza Dei Cavalieri, 7, Pisa, Italy.}
\email{\href{mailto:gianluca.palmari@sns.it}{gianluca.palmari@sns.it}}

\date{\today}

\begin{document}

\begin{abstract}
Score-driven filters update time-varying parameters in the direction of the predictive score, but the gain that determines reaction speed is usually fixed, estimated once, or adapted using one-step feedback. This paper treats the gain rule as an observation-driven policy and delivers the exact finite-sample derivative of cumulative predictive loss with respect to that rule --- a credit assignment problem. This derivative, an \emph{eligibility trace}, is propagated pathwise through the filter's Jacobians. The resulting score-weighted policy-gradient identity is deterministic given the data path and does not require correct model specification or
stationarity. The score-product update used in accelerated GAS 
is shown to be a one-step truncation of the full trace. We analyse implementable trace signals: finite-memory truncation yields a geometric error bound under contraction and an online regret bound, while stored traces add a stale-credit term controlled by policy movement. In nonlinear filters, realised Jacobians may amplify observation noise through old credit. To address this, we introduce a quasi-trace that retains the realised score forcing but transports old credit through expected (Fisher) curvature. The quasi-trace is stable by construction under predictable contraction, preserves the mean under curvature matching, and dominates the exact trace in variance in a scalar count/volatility benchmark with an explicit moment threshold. Simulations verify the path-wise trace identity, isolate the implementation gaps, and show lower online regret when gain decisions have persistent consequences. In an equity-volatility panel, quasi-trace learning improves crisis-window predictive loss, especially under less robust score dynamics, while unconditional tracking differences remain small.
\end{abstract}
\maketitle
\makeatletter
\@setjelclass
\makeatother

\section{Introduction}\label{sec::Introduction}

A score-driven filter updates time-varying parameters by moving in the direction indicated by the score of its predictive density (\cite{creal2013gas,harvey2013dynamic}). Each update consists of two key components: the direction, determined by the score and curvature scaling, and the magnitude, set by a \emph{gain} factor that controls the filter’s responsiveness to each new observation. When the log-score is used, the update descends the one-step predictive Kullback-Leibler divergence. Even under (model) misspecification, this score direction remains the population-optimal choice (\cite{blasques2015information,gorgi2024optimality}). However, the gain is typically fixed and estimated once, or adjusted through local feedback, such as the product of consecutive score innovations (\cite{blasques2019accelerating}). While local feedback treats the gain as a one-step decision, in practice, the filter applies the gain recursively: the gain selected in one period determines the updated state,  influences subsequent scores, and affects all future predictive losses. As a result, the impact of any gain choice propagates along the entire filtered path. Gain selection is therefore not just a local reaction problem, but also a credit-assignment problem, and future predictive losses must be attributed to earlier gain decisions. This concept of credit assignment is central in reinforcement learning (e.g., \cite{minsky1961steps,sutton2018reinforcement}). The aim of this paper is to formulate and solve the credit-assignment problem for observation-driven filters.

The exact credit-assignment signal is obtained via a pathwise derivative. We treat the gain rule as the decision mechanism driving the filter recursion and differentiate the cumulative predictive loss with respect to this rule. The resulting derivative, known as an eligibility trace, quantifies the sensitivity of the filtered path to the gain policy and is propagated through the filter's Jacobians. The gradient of cumulative predictive loss is thus a score-weighted sum of eligibility traces -- an identity that is pathwise and requires neither correct model specification, stationarity, nor convexity. Notably, the one-step truncation recovers the score-product feedback of accelerated GAS (\cite{blasques2019accelerating}).

While the exact trace is the theoretical benchmark, it is not feasible for online filters. A deployable signal must approximate this benchmark in four ways: by truncating memory, initializing from a window state, propagating credit under a shifting gain policy, and transporting credit through realised curvature. Each approximation creates one gap between the implemented signal and the exact gradient. The current paper centres the analysis on these four gaps: finite memory, window start, stale credit, and curvature. The first three gaps are easy to control. The curvature, instead, is challenging because realised curvature can be noisy. In particular, in a nonlinear filter, the curvature that transports credit depends on the new observation. The exact trace carries observation noise forward and compounds it across lags. Beyond an explicit moment threshold its variance diverges. Thus, while the exact trace remains the benchmark, it becomes unstable as an online signal. We address this by transporting credit through the expected (Fisher) curvature rather than through the realised curvature \cite{amari1998natural}. We call the result a quasi-trace. The quasi-trace keeps the exact score forcing and and attains stability (by construction) under contractive expected transport. In a benchmark model, the quasi-trace also exhibits weakly lower variance than the exact trace while preserving the same mean. This stability result is our sharpest stability result, and the recommended credit signal for practice.
Simulations isolate the four gaps, confirm the moment threshold, and demonstrate when recursive credit is vital for gain learning. The exact trace achieves lower dynamic regret than the one-step truncation, particularly when early gain decisions have lasting effects or when the optimal gain is persistent; this advantage diminishes with offline maximum-likelihood re-estimation, as static parameters absorb credit signal differences. Hence, recursive credit is most beneficial when the optimal gain is path-dependent, and less relevant when offline refitting can reconcile gain signals. Empirical results from a twelve-index equity-volatility panel corroborate these findings: recursive credit reduces predictive loss during crises, especially where score dynamics are less robust, but unconditional tracking performance is indistinguishable—indicating a cross-sectional regularity rather than a filter ranking.

This work builds on four main strands of literature. First, the optimality and stability of score-driven updates, with the fixed update direction justified by local and global Kullback–Leibler arguments (\cite{blasques2015information,gorgi2024optimality}), expected-divergence characterisations (\cite{depunder2024expected}), and recent stability results (\cite{beutner2026consistency,donker2025stability}). Second, adaptive GAS, where the score-product recursion (\cite{blasques2019accelerating}) and one-step gain-learning (\cite{palmari2026gain}) address how filters should adjust their reaction speed.We extend the problem from a single reaction speed to a recursive gain policy. Separately, \cite{palmari_scoring_2026} generalizes the update direction to proper scoring rules—an extension orthogonal to the gain problem addressed here. Third, we draw on literature regarding eligibility traces and online convex optimisation (e.g., \cite{sutton2018reinforcement,williams1989learning,gupta2024past}), utilizing forward-sensitivity recursion and regret-with-memory machinery (e.g., \cite{zinkevich2003online,joulani2013online,anava2015memory,hazan2016introduction}), but reinterpreting these as exact derivatives rather than learning heuristics. Finally, the fourth strand is the invertibility theory for observation-driven filters using stochastic recurrence equations (e.g., \cite{straumann2006qmle,wintenberger2013continuous,blasques2022maximum,bougerol1993kalman}).This literature typically controls random products of realised Jacobians using Lyapunov conditions. By contrast, the quasi-trace avoids realised random-matrix products by transporting credit through expected curvature.In the gain dimension, expected curvature transport mirrors the role of expected information in Fisher scoring and the natural gradient (\cite{amari1998natural}), and helps avoid instability associated with empirical Fisher information (\cite{kunstner2019limitations}).

The paper is organised as follows. Section~\ref{sec:statistical_setup_gain_policy_objects} introduces the filter and distinguishes the local from the recursive gain problem. Section~\ref{sec:eligibility_traces} derives the eligibility trace, establishes the policy-gradient identity, and demonstrates that accelerated GAS is the one-step truncation of the exact trace. Section~\ref{sec:trace_regret} examines the finite-memory gap, proves the regret bound, and provides guidance on trace length selection. Section~\ref{sec:stale_traces} analyzes the stale-credit gap and compares different implementation strategies.Section~\ref{sec:quasi_traces} addresses the curvature gap, introduces the quasi-trace, proves stability by construction, derives the variance threshold, and assembles the organizing identity. Section~\ref{sec:numerical} presents simulation results, including gap isolation, online regret, variance threshold, gain-reaction experiment, and maximum-likelihood boundary. Section~\ref{sec:empirical} provides empirical results from the equity-volatility panel. Section~\ref{sec:conclusion} concludes, with appendices containing proofs.

\section{Statistical setup and gain-policy objects}
\label{sec:statistical_setup_gain_policy_objects}

A score-driven filter has two distinct gain problems.
The local problem concerns whether the most recent reaction speed was appropriate, taking the realised score direction as fixed. The recursive problem, in contrast,  asks how to attribute credit to a gain rule when earlier gain choices have also influenced the states that produced later scores. Only the recursive problem involves credit assignment.
This section introduces three concepts that distinguish the local problem from the recursive one: the pseudo-true state that the gain tracks, the observation-driven recursion that the gain policy drives, and the cumulative predictive loss that evaluates the policy. 
The section ends with a break diagnostic that measures how far apart the two problems are.

\subsection{The predictive target}
\label{subsec:working_family_pseudo_true}
\label{subsec:true_conditional_law}

Observations \((Y_t)\) are defined on \((\Omega,\mathcal G,\mathsf P)\) and generate the natural filtration \(\mathcal F_{t-1}=\sigma(Y_{t-1},Y_{t-2},\dots)\). 
The true conditional law of \(Y_t\) given \(\mathcal F_{t-1}\) is denoted by \(\widetilde Q_t\), with density \(\widetilde p_t\) with respect to a fixed reference measure \(\nu\).
We evaluate risks under \(\widetilde Q_t\), while the filter generates forecasts from a working model. We do not assume correct specification.

The working one-step predictive family is \(P_{\lambda,\theta}(\mathrm dy)=p(y\mid\lambda;\theta)\,\nu(\mathrm dy)\), with \(\lambda\) the time-varying predictive state and \(\theta\) a static parameter. We hold \(\theta\) fixed, we do not differentiate with respect to  \(\theta\) and when it is not needed we suppress \(\theta\) from the notation. 
The working family need not contain the true conditional density \(\widetilde p_t\). Each forecast is evaluated with a realised predictive loss \(\ell(y,\lambda)\). 
The prototypical example is the negative log-score \(-\log p(y\mid\lambda)\), but other loss functions, such as squared losses and proper-scoring-rule losses can also be considered (e.g., \cite{gneiting2007strictly,palmari_scoring_2026}). The filter updates with the likelihood score. The conditional risk is \(\mathcal L_{t\mid t-1}(\lambda)=\mathsf E_{t-1}[\ell(Y_t,\lambda)]\).
\begin{definition}[Pseudo-true set and state]
\label{def:pseudo_true_state}
The one-period pseudo-true set at date \(t\) is
\[
    \Lambda_t^\star
    =
    \arg\min_{\lambda\in\Lambda}
    \mathcal L_{t\mid t-1}(\lambda),
\]
whenever the conditional risk $ \mathcal L_{t\mid t-1}(\lambda)$ is well defined. If \(\Lambda_t^\star\) is a singleton, we denote the unique minimiser by \(\lambda_t^\star\).
\end{definition}
For the log-score the conditional risk differs from the conditional Kullback--Leibler divergence \(\mathsf{KL}(\widetilde Q_t\Vert P_\lambda)\) only by an entropy term independent of \(\lambda\). Thus, \(\lambda_t^\star\) serves as the one-step conditional analogue of the pseudo-true value of likelihood-based score-driven theory (e.g., \cite{blasques2015information,gorgi2024optimality,depunder2024expected}). Under correct specification, it is the true state. For other losses the target is loss-specific (e.g., \cite{palmari_scoring_2026}). The gain does not alter the target \(\Lambda_t^\star\); it determines the recursive path by which the filter tracks that target. This distinction between statistical target and reaction speed underpins the credit-assignment problem.

\subsection{Score, scaling, and the local gain}
\label{subsec:score_scaling_local_gains}
Assume the log-density is differentiable in the interior of \(\Lambda\), and define the score as \(s(y,\lambda) = \partial_\lambda \log p(y \mid \lambda)\). Let \(S(\lambda)\) denote a measurable scaling function. Upon observing \(Y_t\), the filter constructs the scaled score direction
\begin{equation}
\label{eq:scaled_score_signal}
    d_t(\lambda_t)
    =
    S(\lambda_t)s(Y_t,\lambda_t)\,.
\end{equation}
The gain sets the displacement along the realised direction. For an admissible gain \(\alpha\in\mathcal A\), the counterfactual post-observation state is
\begin{equation}
\label{eq:local_post_state}
    \widehat\lambda_t(\alpha)
    =
    \lambda_t+\alpha\odot d_t(\lambda_t),
\end{equation}
with the associated score-conditioned reachable set
\begin{equation}
\label{eq:local_reachable_set}
    \mathcal R_t
    =
    \{\widehat\lambda_t(\alpha):\alpha\in\mathcal A\}.
\end{equation}
The implemented gain is predictable: the filter selects the gain before observing \(Y_t\), and only then observes the realised score direction. Consequently, the reachable set \(\mathcal R_t\) is determined only after \(Y_t\) is observed. The local framework of \cite{palmari2026gain} evaluates admissible gains over \(\mathcal R_t\). The magnitude of a gain is meaningful only in relation to the score and scaling; rescaling the score direction and inversely rescaling the gain leaves the post-observation state unchanged. Therefore, the gain should not be viewed as an absolute coefficient. Throughout this paper, the gain represents a reaction speed on the score-conditioned reachable set defined by the filter.

\begin{definition}[Local gain loss]
\label{def:local_gain_loss}
For a candidate gain \(\alpha\in\mathcal A\), the realised local gain loss is
\[
    L_{t+1}^{\mathrm{loc}}(\alpha)
    =
    \ell\big(Y_{t+1},\widehat\lambda_t(\alpha)\big).
\]
The corresponding conditional local gain risk is
\[
    J_{t+1\mid t}^{\mathrm{loc}}(\alpha)
    =
    \mathsf E_t\!\left[
        L_{t+1}^{\mathrm{loc}}(\alpha)
    \right].
\]
Thus \(J_{t+1\mid t}^{\mathrm{loc}}(\alpha)\) is
\(\mathcal F_t\)-measurable.
\end{definition}
The timing clarifies why the loss is indexed at \(t+1\): the post-observation state \(\widehat\lambda_t(\alpha)\) is used to forecast the next observation \(Y_{t+1}\). The local criterion evaluates all candidate gains starting from the same pre-update state and the same realised score direction. Importantly, it does not consider which filtered path might have arisen from alternative past gain choices.

\begin{proposition}[Pulled-back predictive Kullback--Leibler criterion]
\label{prop:local_kl}
Let \(\ell(y,\lambda)=-\log p(y\mid\lambda)\). Assume that
\[
    C_{t+1}
    =
    -\int_{\mathcal Y}
        \widetilde p_{t+1}(y)\log \widetilde p_{t+1}(y)\nu(\mathrm dy)
\]
is finite almost surely, and that the cross-entropy
\[
    -\int_{\mathcal Y}
        \widetilde p_{t+1}(y)
        \log p\big(y\mid\widehat\lambda_t(\alpha)\big)
        \nu(\mathrm dy)
\]
is well defined as an extended random variable for every
\(\alpha\in\mathcal A\). Then, almost surely,
\begin{equation}
\label{eq:local_kl_representation}
    J_{t+1\mid t}^{\mathrm{loc}}(\alpha)
    =
    C_{t+1}
    +
    \mathsf{KL}\!\left(
        \widetilde Q_{t+1}\,\Vert\,
        P_{\widehat\lambda_t(\alpha)}
    \right),
\end{equation}
where the Kullback--Leibler divergence is understood with the usual
extended-value convention, set to \(+\infty\) when \(\widetilde Q_{t+1}\) is not
absolutely continuous with respect to \(P_{\widehat\lambda_t(\alpha)}\).
\end{proposition}
The proof is in Appendix~\ref{app:setup_proofs}. The entropy term \(C_{t+1}\) does not depend on \(\alpha\). Minimising the local log-loss over gains is equivalent to minimise the conditional Kullback--Leibler divergence at the reachable state. 
The gain does not introduce a new statistical target; rather, it pulls back the predictive Kullback--Leibler criterion to gain space via the mapping \(\alpha\mapsto\widehat\lambda_t(\alpha)\). This pull-back interpretation is the basis of the one-step theory of \cite{palmari2026gain}.

\subsection{Recursive gain policies}
\label{subsec:recursive_policies}

The recursive problem requires the full filter state, not just the predictive state. 
Let \(\mathcal X\) be the state space of the full filter and let \(\pi:\mathcal X\to\Lambda\) be a readout map that extracts the predictive state, \(\lambda_t=\pi(X_t)\). 
In a fixed-gain filter, the full state and predictive state coincide: \(X_t=\lambda_t\) and \(\pi\) is the identity map. 
In an adaptive-gain filter, the full state also carries a gain coordinate: for a scalar accelerated GAS (aGAS, henceforth) recursion, \(X_t=(\lambda_t,g_t)\) with \(\pi(\lambda_t,g_t)=\lambda_t\). 
Let \(\Phi\subseteq\mathbb R^d\) parametrise the class of gain policies. Each policy parameter \(\phi \in \Phi\) defines a transition \(F_\phi(x,y)=F(x,y,\phi)\), and the filter evolves by
\begin{equation}
\label{eq:policy_filter}
    X_{t+1}^{\phi}
    \,=\,
    F_\phi(X_t^{\phi},Y_t),
    \qquad
    \lambda_t^\phi=\pi(X_t^\phi)\,.
\end{equation}
The policy parameter \(\phi\) is static, but the realised gain varies over time because the gain is generated from the evolving state and the data. 
The parameter \(\phi\) therefore does not select a single gain; it selects a recursive rule mapping histories into future states, gains, scores, and losses. 
The gain is a reaction-speed decision variable, evaluated by predictive loss, rather than a structural parameter to be consistently estimated.

\begin{example}[Fixed-gain GAS as a policy]
\label{ex:fixed_gas_policy}
Consider the fixed-gain Gaussian location filter
\[
    \lambda_{t+1}^{\alpha}
    \,=\,
    \lambda_t^\alpha+\alpha\,(Y_t-\lambda_t^\alpha)\,.
\]
Here the full state is \(X_t^\alpha=\lambda_t^\alpha\), the readout map
\(\pi\) is the identity, and the policy parameter is the constant gain
\(\phi=\alpha\). Changing \(\alpha\) changes the entire future filtered path,
not only the current displacement along a realised score direction. A fixed-gain
policy does not use an online credit signal to adapt the gain. Nevertheless, the counterfactual
path has a recursive sensitivity with respect to the fixed gain \(\alpha\), because a change in \(\alpha\) changes all later states. In the trace hierarchy of
Section~\ref{sec:trace_regret}, the fixed-gain policy is the no-feedback \(L=0\) benchmark: no internal gain coordinate is adapted.
\end{example}

\begin{example}[Adaptive-gain GAS as an enlarged state]
\label{ex:agas_policy}
In a scalar adaptive-gain filter, the full state can be written as
\(X_t=(\lambda_t,g_t)\), where \(\lambda_t\) is the predictive state and \(g_t\) is an internal gain coordinate. A typical recursion is
\[
    \lambda_{t+1}
    \,=\,
    \lambda_t+a(g_t)d_t(\lambda_t)\,,
    \qquad
    g_{t+1}
    \,=\,
    U(g_t,Y_t,\lambda_t,\phi)\,.
\]
The map \(a(\cdot)\) send the internal coordinate into the admissible gain set. The policy parameter \(\phi\) may contain persistence, intercept, link, or learning-rate
parameters. 
We use \(U\) for the gain-coordinate update to avoid conflict with
the mirror-descent potential \(\Psi\) in \cite{palmari2026gain}. 
In this representation,
\(\pi(X_t)=\lambda_t\). 
The gain coordinate is not the predictive state,
but the gain coordinate affects future predictive states through the recursion.
\end{example}

\begin{definition}[Observation-driven gain policy]
\label{def:od_policy}
An observation-driven gain policy is a parameter value $\phi \in \Phi$ used in the recursion \eqref{eq:policy_filter}. Given an initial state $X_1$, it induces the full filtered path 
\begin{equation}
    \label{eq:od_policy_full_path}
    X^{\phi}_1,X^{\phi}_2,\dots,X^{\phi}_T\, \qquad \lambda^{\phi}_t = \pi(X^{\phi}_t)\,.
\end{equation}
\end{definition}
A policy, in this context, is a recursive rule rather than a point on the reachable set. The parameter \(\phi\) determines how the filter responds at each time and, through the resulting state, which score direction will be available in future periods. The local problem does not capture these recursive effects.
\begin{definition}[Recursive policy loss]
\label{def:policy_loss}
Fix a policy parameter \(\phi\in\Phi\), and let
\((X_t^\phi)_{t\geq 1}\) be the filtered state path generated by
\eqref{eq:policy_filter} from a given initial state. The finite-horizon
recursive policy loss is
\[
    L_T^{\mathrm{pol}}(\phi)
    =
    \sum_{t=1}^{T}
    \ell\big(Y_t,\lambda_t^\phi\big)
    =
    \sum_{t=1}^{T}
    \ell\big(Y_t,\pi(X_t^\phi)\big).
\]
Whenever the expectation is finite, the corresponding finite-horizon
conditional policy risk is
\[
    \mathcal J_T^{\mathrm{pol}}(\phi)
    =
    \mathsf E_0\!\left[
        L_T^{\mathrm{pol}}(\phi)
    \right].
\]
\end{definition}
Policy loss compares counterfactual filtered paths: while the observations are fixed, different policies generate different sequences of full states, predictive states, and thus, future scores and losses. Modifying \(\phi\) alters the entire filtered path and the resulting sequence of forecasts.

\subsection{The two problems side by side}
\label{subsec:two_problems}
The local gain loss (Definition~\ref{def:local_gain_loss}) fixes the realised pre-update state and the scaled score direction, then compares candidate gains on the same reachable set \(\mathcal R_t\). In contrast, the recursive policy loss (Definition~\ref{def:policy_loss}) compares the entire observation-driven paths generated by different gain policies. The local gain loss is conditional on a single realised score opportunity, while the recursive policy loss is pathwise and counterfactual: it accounts for how earlier gain decisions alter the states from which later scores and predictions are computed.

\begin{table}[t]
\centering
\footnotesize
\begin{tabular}{@{}lll@{}}
\toprule
Feature & Local gain learning \cite{palmari2026gain} & This paper \\
\midrule
decision & gain on the realised score line & recursive gain policy \\
state path & fixed pre-update state & counterfactual filtered path \\
loss & one-step predictive loss & cumulative predictive loss \\
gradient & delayed score product & eligibility trace \\
benchmark & reachable-set oracle, regret & trace, staleness, quasi-trace \\
main risk & scaling, realisability & random Jacobian products \\
\bottomrule
\end{tabular}
\caption{\textbf{Local gain learning versus recursive gain-policy learning.}
The table contrasts the one-step gain-learning problem of \cite{palmari2026gain}
with the recursive gain-policy problem studied in this paper.}
\label{tab:companion}
\end{table}
The local problem asks whether the most recent reaction speed was appropriate, treating the realised score direction as fixed. The recursive problem, by contrast, asks how to attribute predictive losses to a gain rule when earlier decisions have shaped the states that generate later scores. Only the recursive problem is a credit-assignment problem. The diagnostic below illustrates this distinction in a simple filter, setting the stage for Section~\ref{sec:eligibility_traces} on eligibility traces.

\subsection{Canonical diagnostic: slow filters after a break}
\label{subsec:canonical_motivation}
We isolate the difference between local gain learning and recursive credit assignment with a deterministic diagnostic. Consider a permanent break \(y_t=\delta\mathbf 1\{t\ge0\}\) forecast by the fixed-gain Gaussian location recursion,
\begin{equation} \label{eq:canonical_filter} 
\widehat\mu_{t+1}^{\alpha} = \widehat\mu_t^{\alpha} + \alpha\big(y_t-\widehat\mu_t^{\alpha}\big), \qquad \widehat\mu_0^{\alpha}=0, \quad \alpha\in(0,1)\,. 
\end{equation}
This deterministic setting removes noise and scaling, isolating the credit assigned to the gain after the break. Define the forecast error as \(r_t^\alpha = y_t - \widehat\mu_t^\alpha\); a direct iteration yields, for \(t \ge 0\),\begin{equation} \label{eq:canonical_residual} 
r_t^\alpha = \delta(1-\alpha)^t \,. 
\end{equation}

A small gain has two effects: the filter reacts little on impact, and the response becomes highly persistent because the Jacobian \((1-\alpha)\) is close to one. The next proposition shows that this persistence is exactly what a one-step signal misses.
\begin{proposition}
    \label{prop:canonical_myopia}
For $N \ge 0$, define 
\[ 
L_N(\alpha) \,=\, \frac12\sum_{t=0}^{N-1}(r_t^\alpha)^2\,, 
\qquad G_N^{\mathrm{loc}}(\alpha) \,=\, \sum_{t=1}^{N-1}r_t^\alpha r_{t-1}^\alpha\,, 
\qquad G_N^{\mathrm{pol}}(\alpha) \,=\, -\partial_\alpha L_N(\alpha)\,. 
\]
Write \(q=1-\alpha\) for the filter's one-step persistence factor. Then
\[ 
G_N^{\mathrm{loc}}(\alpha) \,=\, \delta^2\sum_{t=1}^{N-1}q^{2t-1}\,, 
\qquad G_N^{\mathrm{pol}}(\alpha) \,=\, \delta^2\sum_{t=1}^{N-1}tq^{2t-1}\,. 
\] 
If \(N=N_\alpha\) and \(N_\alpha\alpha\to\infty\) as \(\alpha\downarrow0\), then 
\[ 
\frac{G_N^{\mathrm{pol}}(\alpha)} {G_N^{\mathrm{loc}}(\alpha)} \,\sim\, \frac{1}{2\alpha}\,.
\]
\end{proposition}
The proof is in Appendix~\ref{app:setup_proofs}. This proposition demonstrates that the two signals are not interchangeable. The local score product has the correct sign but only compares adjacent errors, whereas the recursive signal captures the cumulative cost of using a gain that is too small. Under-reaction magnifies later errors, reflected by the multiplier \(t\) in \(G_N^{\mathrm{pol}}\). The summand \(t\,q^{2t-1}\) peaks at \(t \approx 1/(2\alpha)\), implying the recursive signal assigns credit over lags of length \(1/\alpha\), while the local signal only considers neighbouring forecast errors. For \(\delta=1\), \(N=200\), and \(\alpha=0.02\), the ratio \(1/(2\alpha)\) equals 25.

\begin{figure}[h!]
\centering
\includegraphics[width=0.95\linewidth]{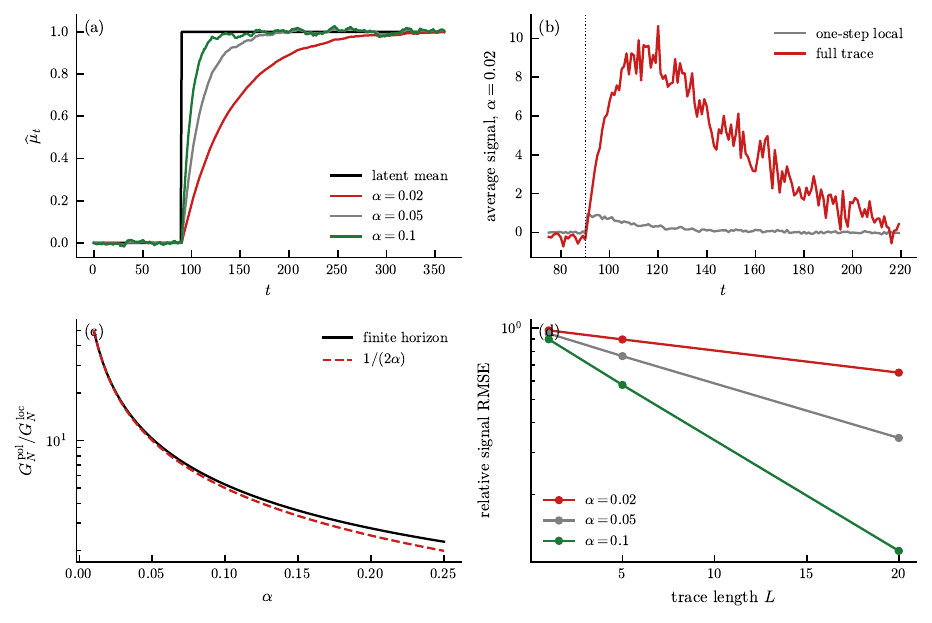}
\caption{\textbf{Recursive credit after a persistent break.}
Panel (a) shows the filtered mean after a permanent level shift for several fixed gains.
Panel (b) compares the one-step local signal with the full recursive trace signal for a slow filter.
Panel (c) reports the finite-horizon ratio \(G_N^{\mathrm{pol}}(\alpha)/G_N^{\mathrm{loc}}(\alpha)\) together with the asymptotic approximation \(1/(2\alpha)\).
Panel (d) shows the relative approximation error of finite-memory trace signals as the trace length \(L\) grows.
The figure illustrates Proposition~\ref{prop:canonical_myopia}: local adaptive-gain feedback has the right sign, but it underweights recursive credit when the filter is slow.}
\label{fig:canonical_recursive_credit}
\end{figure}
This break calculation already contains the key object that we formalise in Section~\ref{sec:eligibility_traces}. Differentiate \eqref{eq:canonical_filter} with respect to \(\alpha\), and obtain the path sensitivity \(\zeta_{t+1}^{\alpha} = r_t^\alpha + (1-\alpha)\zeta_t^\alpha\) that propagates past influences forward through the Jacobian \((1-\alpha)\). 
Under the Gaussian log-loss, the negative one-period gradient is \(r_t^\alpha \zeta_t^\alpha = t\delta^2(1-\alpha)^{2t-1}\), and it equals the summand in \(G_N^{\mathrm{pol}}\). In contrast, the local product \(r_t^\alpha r_{t-1}^\alpha\) captures only the most recent term. Thus, the break diagnostic already features the derivative that transmits this credit. Section~\ref{sec:eligibility_traces} generalises this to observation-driven filters and identifies it as the eligibility trace of the gain policy.

\section{Exact credit: eligibility traces}\label{sec:eligibility_traces}
A gain policy should be evaluated over the entire filtered path it generates. The fundamental credit-assignment object is thus the derivative of the filtered path with respect to the policy.
This section constructs this derivative for a general observation-driven filter and identifies it as the policy gradient.
The derivative evolves according to its own recursion: the filter Jacobian transports credit accumulated from earlier observations, while each new observation introduces the direct effect. We term this propagated sensitivity an eligibility trace, following the terminology of temporal-difference learning \cite{sutton2018reinforcement}.
In this context, the eligibility trace is not a learning heuristic; it is the exact pathwise derivative of the filter with respect to the gain policy.

The construction proceeds path by path. It does not require correct specification, stationarity, or convexity of the loss function. These conditions become relevant only when interpreting the derivative statistically, as the stochastic gradient of an expected policy risk.

\subsection{Pathwise trace identities}
\label{subsec:pathwise_trace_identities}

We work pathwise. Fix a horizon \(T\ge1\), a realised observation path \(y_{1:T}\), and a reference policy \(\phi\in\Phi\). At this stage, the observations are fixed values rather than random variables. We write \(u\) for a policy parameter near \(\phi\), and we reserve \(\phi\) for the point at which derivatives are evaluated. Given the recursion \eqref{eq:policy_filter}, the readout \(\pi\), and the finite-horizon policy loss of Definition~\ref{def:policy_loss}, the maps
\begin{equation}
\label{eq:finite_horizon_maps}
    u\mapsto X_t^u,\qquad
    u\mapsto \lambda_t^u=\pi(X_t^u),
    \qquad
    u\mapsto L_T^{\mathrm{pol}}(u)
\end{equation}
are ordinary finite-dimensional maps along the realised path. We differentiate these maps at \(u=\phi\) by differentiating the state recursion. Gradients are column vectors, and \(DG(x)\) denotes a Jacobian. Along the path generated by the reference policy, define the marginal loss gradient by
\[
    \ell_{\lambda,t}^{\phi}
    =
    \partial_\lambda \ell(y_t,\lambda_t^\phi)
    \in\mathbb R^m.
\]
For fixed \(y_t\) the loss depends on the policy only through the predictive state \(\lambda_t^\phi\). The first-order variation of the loss is therefore
\[
    \mathrm d\,\ell(y_t,\lambda_t^\phi)
    =
    \big(\ell_{\lambda,t}^{\phi}\big)^\top
    \mathrm d\lambda_t^\phi .
\]
The trace identities require smoothness only along the fixed path. The following assumption imposes exactly this requirement.
\begin{assumption}[Finite-horizon pathwise differentiability]
\label{ass:pathwise_trace}
Fix \(T\geq 1\) and a reference parameter
\(\phi\in\operatorname{int}(\Phi)\). For the realised observation path
\(y_{1:T}\), there exists an open neighbourhood \(\mathcal U\subset\Phi\) of
\(\phi\) such that, for every \(u\in\mathcal U\), the recursion
\[
    X_{t+1}^{u}=F_u(X_t^{u},y_t),
    \qquad
    \lambda_t^u=\pi(X_t^u),
\]
is well defined for \(t=1,\ldots,T-1\), with \(\lambda_t^u\) defined for
\(t=1,\ldots,T\). Moreover:
\begin{enumerate}[leftmargin=2em,label=(\roman*)]
    \item the initial state \(X_1\) is fixed and does not depend on \(u\);

    \item for each \(t=1,\ldots,T-1\), the map
    $
        (x,u)\mapsto F_u(x,y_t)
    $
    is continuously differentiable on an open set containing
    $
        \{(X_t^u,u):u\in\mathcal U\};
    $

    \item the readout map \(\pi\) is continuously differentiable on an open set
    containing
    $
        \{X_t^u:u\in\mathcal U,\ t=1,\ldots,T\};
    $

    \item for each \(t=1,\ldots,T\), the map
    $
        \lambda\mapsto \ell(y_t,\lambda)
    $
    is differentiable on an open set containing
    $
        \{\lambda_t^u:u\in\mathcal U\}.
    $
\end{enumerate}
\end{assumption}
Assumption~\ref{ass:pathwise_trace} is pathwise: it ensures the finite-horizon maps are differentiable at \(\phi\) along the fixed path \(y_{1:T}\), without requiring measurability, integrability, stationarity, or correct specification. Three local derivatives drive the sensitivity recursion.

For \(t=1,\ldots,T-1\), define
\[
    A_t^\phi
    =
    D_xF_\phi(X_t^\phi,y_t)\in\mathbb R^{r\times r},
    \qquad
    B_t^\phi
    =
    D_u F(X_t^\phi,y_t,u)\big|_{u=\phi}\in\mathbb R^{r\times d},
\]
where \(F(x,y,u):=F_u(x,y)\) exposes the policy argument of the transition map. Thus \(D_x F_\phi\) differentiates the state argument, while
\(D_u F\) the policy argument.
For \(t=1,\ldots,T\), define
\[
    P_t^\phi
    =
    D\pi(X_t^\phi)\in\mathbb R^{m\times r}.
\]
The timing of these matrices follows the timing of the filter.
The matrices \(A_t^\phi\) and \(B_t^\phi\) belong to the transition from \(X_t^\phi\) to \(X_{t+1}^\phi\). The matrix \(A_t^\phi\) transports a sensitivity already present in the state, and \(B_t^\phi\) records the direct effect of perturbing the policy in that transition. The matrix \(P_t^\phi\) maps full-state sensitivity into sensitivity of the predictive state \(\lambda_t^\phi\), which scores \(y_t\).
\begin{definition}[Observation-driven eligibility trace]
\label{def:eligibility_trace}
Under Assumption~\ref{ass:pathwise_trace}, the full-state eligibility trace of
the policy \(\phi\) is the pathwise derivative
\begin{equation}
\label{eq:full_trace_pathwise}
    Z_t^\phi
    =
    \partial_\phi X_t^\phi
    \in\mathbb R^{r\times d},
    \qquad
    t=1,\ldots,T.
\end{equation}
Since the initial state is fixed, \(Z_1^\phi=0\). The predictive eligibility
trace is
\begin{equation}
\label{eq:predictive_eligibility_trace_pathwise}
    z_t^\phi
    =
    \partial_\phi\lambda_t^\phi
    =
    P_t^\phi Z_t^\phi
    \in\mathbb R^{m\times d},
    \qquad
    t=1,\ldots,T.
\end{equation}
The one-period policy-gradient contribution is
\begin{equation}
\label{eq:policy_gradient_contribution_pathwise}
    h_t^\phi
    =
    (z_t^\phi)^\top\ell_{\lambda,t}^\phi
    \in\mathbb R^d,
    \qquad
    t=1,\ldots,T.
\end{equation}
\end{definition}
\begin{table}[t]
\centering
\small
\begin{tabular}{@{}lllll@{}}
\toprule
Object & Symbol & Set & Differentiated (theory) & Updated (implementation) \\
\midrule
predictive state & \(\lambda_t=\pi(X_t)\) & before \(Y_t\) & through \(Z_t\) & yes \\
full filter state & \(X_t\) & recursively & yes & yes \\
gain coordinate & \(g_t\) & recursively & through \(Z_t\) & yes \\
policy parameter & \(\phi\) & static / online & yes & static or online \\
realised gain & \(\alpha_t=\mathrm{link}(g_t)\) & before the update & via \(g_t\) & yes \\
\bottomrule
\end{tabular}
\caption{\textbf{Objects in the gain-policy filter.} The policy parameter \(\phi\) is
static in the pathwise theory (Sections~\ref{sec:eligibility_traces}--\ref{sec:trace_regret})
and learned online in Section~\ref{sec:stale_traces} and the experiments. The
eligibility trace \(Z_t=\partial X_t/\partial\phi\) is the object that differentiates
the filtered path with respect to \(\phi\). The realised gain \(\alpha_t\) enters
only through the internal coordinate \(g_t\).}
\label{tab:objects}
\end{table}

The trace is an auxiliary derivative process, not an additional statistical state. The full-state trace \(Z_t^\phi\) in in \eqref{eq:full_trace_pathwise} captures how the entire state responds to a policy perturbation, while the predictive trace \(z_t^\phi\) in \eqref{eq:predictive_eligibility_trace_pathwise} extracts the component of this response that affects the forecasting parameter. The contribution \(h_t^\phi\) in \eqref{eq:policy_gradient_contribution_pathwise} translates predictive sensitivity into a loss derivative via the chain rule. This distinction is important when the filter includes internal learning variables—such as gain coordinates, running averages, or score-product signals—which influence the current forecast only through the readout map \(\pi\), but also shape future states via the recursion. The full-state trace tracks these hidden channels, while the predictive trace reflects only their immediate impact on the forecast for \(y_t\).

The trace evolves forward. Differentiating the state recursion gives
\begin{equation}
\label{eq:trace_recursion}
    Z_{t+1}^\phi
    =
    A_t^\phi Z_t^\phi+B_t^\phi,
    \qquad
    t=1,\ldots,T-1,
    \qquad
    Z_1^\phi=0\,.
\end{equation}
The term \(A_t^\phi Z_t^\phi\) transports the sensitivity already present in the state. 
The term \(B_t^\phi\) injects the direct effect of the policy at date \(t\). 
The trace thus separates two effects: the propagation of past perturbations and the new sensitivity introduced by the current update. This recursion is the forward-sensitivity recursion familiar from real-time recurrent learning \cite{williams1989learning} and recursive prediction-error identification \cite{ljung1999system}. The novelty here lies not in the recursion itself, but in its identification as the exact pathwise derivative of an observation-driven filter with respect to its gain policy.

\begin{proposition}[Pathwise credit-assignment identity]
\label{prop:trace_gradient}
Suppose Assumption~\ref{ass:pathwise_trace} holds. For \(1\leq j<t\leq T\),
define the state-transition product
\begin{equation}
\label{eq:state_transition_product}
    \Pi_{t,j}^\phi
    =
    A_{t-1}^\phi A_{t-2}^\phi\cdots A_{j+1}^\phi,
\end{equation}
where the product runs from index \(t-1\) down to \(j+1\) inclusive, and the
empty product, corresponding to \(t=j+1\), equals \(I_r\). Then
\begin{equation}
\label{eq:unrolled_trace_pathwise}
    Z_t^\phi
    =
    \sum_{j=1}^{t-1}
    \Pi_{t,j}^\phi B_j^\phi,
    \qquad
    t=1,\ldots,T,
\end{equation}
where the sum is empty when \(t=1\). Consequently,
\begin{equation}
\label{eq:credit_assignment_decomposition}
    \nabla_\phi L_T^{\mathrm{pol}}(\phi)
    =
    \sum_{j=1}^{T-1}
    (B_j^\phi)^\top
    \sum_{t=j+1}^{T}
    (\Pi_{t,j}^\phi)^\top
    (P_t^\phi)^\top
    \ell_{\lambda,t}^\phi .
\end{equation}
\end{proposition}
The proof is in Appendix~\ref{app:eligibility_trace_proofs}. This identity describes credit flowing forward through the filter: a policy perturbation enters at date \(j\) via \(B_j^\phi\), is transported forward through the intervening Jacobians by \(\Pi_{t,j}^\phi\), and mapped into the predictive state by \(P_t^\phi\). The marginal loss gradient \(\ell_{\lambda,t}^\phi\) then converts this into a loss variation. The inner sum in \eqref{eq:credit_assignment_decomposition} represents the future loss attributable to the policy perturbation at date \(j\). The formula lacks a contemporaneous term because \(\lambda_j^\phi\) is fixed before \(y_j\) is observed.Under the negative log-score, \(\ell_{\lambda,t}^\phi=-s(y_t,\lambda_t^\phi)\). Hence the negative policy gradient is a score-weighted sum of predictive traces:

\[
    -\nabla_\phi L_T^{\mathrm{pol}}(\phi)
    =
    \sum_{t=1}^{T}
    (z_t^\phi)^\top s(y_t,\lambda_t^\phi).
\]
This formula is the recursive analogue of the score-product signal used in aGAS \cite{blasques2019accelerating}. The local signal keeps only the most recent gain direction. The trace keeps every past policy perturbation that remains active through the filter. The next subsection makes the relation exact: aGAS is the one-step truncation of this gradient.

\subsection{Measurable stochastic versions}
\label{subsec:measurable_stochastic_versions}

Proposition~\ref{prop:trace_gradient} is pathwise: it differentiates the realised loss along a fixed observation path. To use the same trace as a stochastic-gradient object, two further issues must be addressed separately. The first is measurability: the trace objects must be jointly measurable in both the sample point and the policy argument. This joint measurability ensures that evaluations at data-dependent policy values, such as \(h_t^{\phi_t}\), are well-defined random variables. The second issue concerns the interchange of differentiation and expectation: identifying an expected trace with the gradient of an expected policy risk requires sufficient conditions for swapping differentiation and expectation. This subsection focuses on the measurability requirement, while Corollary~\ref{cor:expected_policy_gradient} addresses the dominated-differentiation condition.

\begin{assumption}[Measurable trace versions]
\label{ass:measurable_trace_versions}
Fix \(T\geq 1\), and let \(K\subset\operatorname{int}(\Phi)\) be compact. For
almost every sample path, the finite-horizon pathwise differentiability
conditions of Assumption~\ref{ass:pathwise_trace} hold at every
\(u\in K\). Moreover, the objects defined in
Definition~\ref{def:eligibility_trace} and Proposition~\ref{prop:trace_gradient}
can be chosen with the following measurability and continuity
properties.
\begin{enumerate}[leftmargin=2em,label=(\roman*)]
    \item For \(t=1,\ldots,T\), the maps
    \[
        (\omega,u)\mapsto
        X_t^u(\omega),\quad
        (\omega,u)\mapsto Z_t^u(\omega),\quad
        (\omega,u)\mapsto z_t^u(\omega),\quad
        (\omega,u)\mapsto P_t^u(\omega)
    \]
    are \(\mathcal F_{t-1}\otimes\mathcal B(K)\)-measurable and are continuous
    in \(u\) almost surely.

    \item For \(t=1,\ldots,T-1\), the maps
    \[
        (\omega,u)\mapsto
        A_t^u(\omega),\quad
        (\omega,u)\mapsto B_t^u(\omega)
    \]
    are \(\mathcal F_t\otimes\mathcal B(K)\)-measurable and are continuous in
    \(u\) almost surely.

    \item For \(t=1,\ldots,T\), the maps
    \[
        (\omega,u)\mapsto
        \ell_{\lambda,t}^u(\omega),\quad
        (\omega,u)\mapsto h_t^u(\omega)
    \]
    are \(\mathcal F_t\otimes\mathcal B(K)\)-measurable and are continuous in
    \(u\) almost surely.

    \item The maps
    \[
        (\omega,u)\mapsto L_T^{\mathrm{pol}}(u,\omega),
        \qquad
        (\omega,u)\mapsto \nabla_u L_T^{\mathrm{pol}}(u,\omega)
    \]
    are \(\mathcal F_T\otimes\mathcal B(K)\)-measurable.
\end{enumerate}
\end{assumption}

Assumption~\ref{ass:measurable_trace_versions} is not required for the pathwise identities themselves. Its purpose is to ensure these identities have stochastic versions, so they can be evaluated at random policy values. For example, if \(U\) is an \(\mathcal F_t\)-measurable random variable taking values in \(K\), then \(h_t^U\) is also \(\mathcal F_t\)-measurable. A predictable choice of \(U\) suffices as well, since \(\mathcal F_{t-1}\subseteq\mathcal F_t\). The next result addresses a distinct issue: under what conditions can the fixed-policy pathwise derivative be averaged under the true law to yield the gradient of an expected policy risk?

Assumption~\ref{ass:measurable_trace_versions} can be verified by induction over the finite horizon, provided primitive joint-measurability and continuity conditions hold for \(F_u\), its derivatives, the readout map, and the marginal loss gradient. Remark~\ref{rem:primitive_measurable_versions} in Appendix~\ref{app:eligibility_trace_proofs} details these primitive conditions.

\begin{corollary}[Fixed-policy expected trace gradient]
\label{cor:expected_policy_gradient}
Fix \(\phi\in\operatorname{int}(\Phi)\). Suppose there exists a convex open
neighbourhood \(\mathcal U\subset\Phi\) of \(\phi\) such that
Assumption~\ref{ass:pathwise_trace} holds almost surely for every
\(u\in\mathcal U\). Suppose further that the maps
\[
    (\omega,u)\mapsto L_T^{\mathrm{pol}}(u,\omega),
    \qquad
    (\omega,u)\mapsto \nabla_u L_T^{\mathrm{pol}}(u,\omega)
\]
admit jointly measurable versions on \(\mathcal U\), and that
\(u\mapsto \nabla_u L_T^{\mathrm{pol}}(u,\omega)\) is continuous on
\(\mathcal U\) for almost every \(\omega\). Assume that there exists a
non-negative \(\mathcal F_T\)-measurable random variable \(M_T\) such that
\[
    \sup_{u\in\mathcal U}
    \big\|\nabla_u L_T^{\mathrm{pol}}(u)\big\|
    \leq
    M_T
    \quad\text{almost surely},
    \qquad
    \mathsf E_0[M_T]<\infty.
\]
Since \(\mathsf E_0\) denotes conditional expectation given \(\mathcal F_0\),
the second condition asks that the conditional expectation \(\mathsf E_0[M_T]\)
be almost surely finite; when \(\mathcal F_0\) is trivial it reduces to plain
integrability.
Finally, assume that
\(\mathsf E_0[|L_T^{\mathrm{pol}}(u_0)|]<\infty\) almost surely for some
\(u_0\in\mathcal U\). Then the fixed-policy risk
\[
    \mathcal J_T^{\mathrm{pol}}(u)
    =
    \mathsf E_0\!\left[L_T^{\mathrm{pol}}(u)\right]
\]
is differentiable at \(\phi\), and
\begin{equation}
\label{eq:expected_policy_gradient}
    \nabla_\phi \mathcal J_T^{\mathrm{pol}}(\phi)
    =
    \mathsf E_0\!\left[
        \sum_{t=1}^{T} h_t^\phi
    \right]
    =
    \mathsf E_0\!\left[
        \sum_{t=1}^{T}
        (z_t^\phi)^\top \ell_{\lambda,t}^\phi
    \right].
\end{equation}
\end{corollary}

The proof is given in Appendix~\ref{app:eligibility_trace_proofs}. 
The corollary does not change the object computed by the trace. 
The trace remains the pathwise derivative of the realised filter trajectory. 
The domination and measurability assumptions only justify averaging the pathwise derivative under the true law. 
Under these conditions, the fixed-policy trace gradient can serve as a stochastic-gradient signal for the expected recursive policy loss.

\begin{corollary}[Evaluation at random policy values]
\label{cor:random_policy_evaluation}
Fix \(t\leq T\), and let \(K\subset\operatorname{int}(\Phi)\) be compact.
Suppose Assumption~\ref{ass:measurable_trace_versions} holds on \(K\). If
\(U_t\) is a \(K\)-valued \(\mathcal F_t\)-measurable random policy value, then
\[
    h_t^{U_t}
    =
    h_t(\omega,U_t(\omega))
\]
is an \(\mathcal F_t\)-measurable random vector. If \(U_t\) is
\(K\)-valued and \(\mathcal F_{t-1}\)-measurable, then
\[
    X_t^{U_t},\qquad
    Z_t^{U_t},\qquad
    z_t^{U_t},\qquad
    P_t^{U_t}
\]
are \(\mathcal F_{t-1}\)-measurable, while
\[
    \ell_{\lambda,t}^{U_t},
    \qquad
    h_t^{U_t}
\]
are \(\mathcal F_t\)-measurable.
\end{corollary}

The proof is given in Appendix~\ref{app:eligibility_trace_proofs}.
Corollary~\ref{cor:random_policy_evaluation} is a measurability statement.
The corollary does not claim that the online signal is unbiased for a population
gradient. 
The corollary only ensures that trace-gradient expressions remain
well-defined random variables when the data update the policy value. 
Unbiasedness,
gradient-exchange identities, and regret bounds require additional conditioning
and domination arguments, such as those in
Corollary~\ref{cor:expected_policy_gradient}.

\subsection{aGAS is the one-step truncation}
\label{subsec:agas_truncation}

Section~\ref{subsec:pathwise_trace_identities} closed with a claim: the score-product feedback of aGAS is the one-step truncation of the trace signal. This subsection proves the claim in a general scalar score-driven filter, before turning to examples. The result places the existing adaptive-gain method at the shortest-memory end of the trace family. The result also explains why the rest of the paper studies longer memory.
Consider a scalar score-driven filter with an adaptive gain. The predictive
state \(f_t^\phi\) updates as
\begin{equation}
\label{eq:agas_filter}
    f_{t+1}^\phi
    =
    \omega+\beta f_t^\phi+\alpha_t^\phi u_t^\phi,
    \qquad
    u_t^\phi=s(y_t,f_t^\phi)\,.
\end{equation}
The quantity \(u_t^\phi\) is the in-recursion writing of the scaled score direction
\(d_t(f_t^\phi)\) of \eqref{eq:scaled_score_signal}.
In this scalar filter, the
scaling is folded into the gain, so (\(S\equiv1\)) and \(u_t^\phi=d_t(f_t^\phi)
=s(y_t,f_t^\phi)\). A gain
coordinate \(g_t\) generates the realised gain through a differentiable link \(\alpha_t^\phi=\alpha(g_t;\phi)\).
This recursion is the adaptive GAS
recursion of \cite{blasques2019accelerating}. The aGAS feedback updates the
gain coordinate through the product of consecutive scaled scores,
\begin{equation}
\label{eq:agas_feedback}
    R_t^{\mathrm{aGAS}}=u_t^\phi u_{t-1}^\phi .
\end{equation}
The next proposition states that this product is the one-step-truncated trace
signal, up to a known factor.

\begin{proposition}[aGAS is the one-step trace truncation]
\label{prop:agas_truncation}
Consider the filter \eqref{eq:agas_filter} with the log-score predictive loss,
so that the marginal loss gradient is proportional to the scaled score,
\(\ell_{\lambda,t}^\phi=-\kappa\,u_t^\phi\) for a constant \(\kappa>0\). Let
\(\alpha'(\phi)\) denote the derivative of the gain link in the policy
direction. Write \(h_t^{\phi,1}\) for the trace signal truncated to its most
recent forcing term (\(L=1\)); the general \(L\)-truncation \((\cdot)^{,L}\) is
defined in Section~\ref{sec:trace_regret}. Then, for every \(t\geq2\), this
one-step-truncated trace signal satisfies
\begin{equation}
\label{eq:agas_identity}
    -h_t^{\phi,1}
    =
    \kappa\,\alpha'(\phi)\,u_t^\phi u_{t-1}^\phi
    =
    \kappa\,\alpha'(\phi)\,R_t^{\mathrm{aGAS}} .
\end{equation}
In the Gaussian-location filter of
Example~\ref{ex:gaussian_location_trace} with the gain as the policy
parameter, \(\kappa=1\) and \(\alpha'(\phi)=1\), so the identity is exact:
\(-h_t^{\phi,1}=R_t^{\mathrm{aGAS}}\).
\end{proposition}

\begin{proof}
The direct effect of the policy at date \(t-1\) is
\(B_{t-1}^\phi=\partial_\phi\{\alpha(g_{t-1};\phi)u_{t-1}^\phi\}
=\alpha'(\phi)u_{t-1}^\phi\), holding the state fixed. The one-step truncation
keeps only this term, with transport equal to the identity, so
\(Z_t^{\phi,1}=B_{t-1}^\phi\) and, since the readout map is the identity,
\(z_t^{\phi,1}=\alpha'(\phi)u_{t-1}^\phi\). By the definition of the one-period
contribution, \(h_t^{\phi,1}=z_t^{\phi,1}\ell_{\lambda,t}^\phi
=\alpha'(\phi)u_{t-1}^\phi(-\kappa u_t^\phi)\), which is
\eqref{eq:agas_identity}. In the Gaussian-location case
\(\kappa=1\) and the identity gain link gives \(\alpha'(\phi)=1\).
\end{proof}

Proposition~\ref{prop:agas_truncation} gives the precise sense in which local
score-product feedback is a truncated trace. The factor \(\alpha'(\phi)\) is
the derivative of the gain link. The factor \(\kappa\) relates the scaled-score
update direction to the log-score gradient. Both factors are positive, so the
aGAS signal and the one-step trace signal point in the same direction. The two
signals differ only in scale, and the learning rate of the gain update can
absorb that scale. The content of the proposition is therefore not the constant
of proportionality. The content is the truncation: aGAS keeps one lag, whereas
the recursive trace keeps all active past perturbations.

\subsection{The four-gap identity}
\label{subsec:four_gap_identity}

The trace in Proposition~\ref{prop:trace_gradient} provides the exact credit assignment, but it is not directly computable in an online filter. The exact trace requires access to the entire sample history, the full sequence of past policies, and transports credit through the realised, data-dependent Jacobians. As a result, any practical (deployable) signal must differ from the exact trace in four ways: it may truncate memory to a finite window, initialize that window from an approximate state, reuse credit computed under earlier policies, or replace realised (data-dependent) transport with predictable transport. Notably, the window-start gap vanishes if the algorithm maintains a current-policy state.Each departure creates one gap between the exact one-period gradient \(h_t^\phi\) and the implementable signal \(\widehat h_t\):

\begin{equation}
\label{eq:four_gaps}
    h_t^\phi-\widehat h_t
    =
    \underbrace{\mathcal E^{\mathrm{mem}}_t}_{\text{finite memory}}
    +\underbrace{\mathcal E^{\mathrm{start}}_t}_{\text{window start}}
    +\underbrace{\mathcal E^{\mathrm{stale}}_t}_{\text{stale credit}}
    +\underbrace{\mathcal E^{\mathrm{curv}}_t}_{\text{curvature}}.
\end{equation}
This decomposition is the organising identity of the paper.

Section~\ref{sec:trace_regret} addresses the finite-memory gap \(\mathcal E^{\mathrm{mem}}\) and translates this control into a regret bound. Section~\ref{sec:stale_traces} analyses the stale-credit gap \(\mathcal E^{\mathrm{stale}}\), compares stored, refreshed, and lazy implementations, and eliminates the window-start gap \(\mathcal E^{\mathrm{start}}\) by construction. Section~\ref{sec:quasi_traces} studies the curvature gap \(\mathcal E^{\mathrm{curv}}\)—the most delicate of the four—and assembles the full identity. The experiments in Section~\ref{sec:numerical} systematically vary each gap in turn.

\subsection{The pseudo-true gain policy}
\label{subsec:pseudo_true_gain_policy}

Proposition~\ref{prop:trace_gradient} does not assume correct specification. 
The trace therefore gives the exact gradient of the predictive risk used to evaluate the filter, not the gradient of a correctly specified likelihood objective. 
We now define the gain-policy target induced by this predictive risk. 

\begin{definition}[Pseudo-true gain policy]
\label{def:pseudo_true_gain_policy}
Let \(\mathcal J_T^{\mathrm{pol}}(\phi)=\mathsf E[L_T^{\mathrm{pol}}(\phi)]\) be the expected finite-horizon policy risk under the true data-generating process. A \emph{pseudo-true gain policy} is any minimiser
\[
    \phi_T^\star\in\argmin_{\phi\in\Phi}\mathcal J_T^{\mathrm{pol}}(\phi).
\]
\end{definition}

The pseudo-true gain policy is the analogue in gain space of the pseudo-true state (Definition~\ref{def:pseudo_true_state}) and the pseudo-true parameter of \cite{white1982maximum}. The policy \(\phi^{\star}\) minimises the expected predictive loss along the filtered path within the class \(\Phi\), regardless of whether the working model is correctly specified.

\begin{remark}[The trace is the gradient of the pseudo-true objective]
\label{rem:trace_pseudo_true}
Proposition~\ref{prop:trace_gradient} does not use correct specification. 
The pathwise identity therefore holds at every \(\phi\in\Phi\), and in particular at \(\phi_T^\star\). 
Under the differentiation-under-the-expectation conditions of Corollary~\ref{cor:expected_policy_gradient} \(\mathcal J_T^{\mathrm{pol}}\). 
Thus, misspecification does not alter the target of the trace-gradient signal: it always points toward improvement in expected predictive loss, rather than toward a correctly specified structural parameter. The remaining question is quantitative: by how much does the full trace improve upon the one-step truncation when the pseudo-true policy changes over time?
\end{remark}
\subsection{Examples}
\label{subsec:trace_examples}

The scalar Gaussian-location filter gives the cleanest expression of the trace mechanism and of the one-step truncation in Proposition~\ref{prop:agas_truncation}. 
The Gaussian volatility filter shows the same trace structure in a nonlinear recursion \cite{creal2013gas,harvey2013dynamic}. 
The volatility example also exposes the data-dependent transport term that the rest of the paper must control.
\begin{example}[Scalar Gaussian-location filter]
\label{ex:gaussian_location_trace}
Consider the fixed-gain Gaussian-location filter
\[
    \lambda_{t+1}^{\alpha}
    =
    \lambda_t^{\alpha}+\alpha(y_t-\lambda_t^{\alpha}),
    \qquad
    \alpha\in(0,1).
\]
Let \(r_t^\alpha=y_t-\lambda_t^\alpha\) denote the forecast error. The full
state coincides with the predictive state, \(X_t^\alpha=\lambda_t^\alpha\),
the readout map is the identity, and the policy parameter is the scalar gain
\(\phi=\alpha\). This choice is the identity gain link, the special case
\(\alpha(\phi)=\phi\) (so \(\alpha'(\phi)=1\)) of the general differentiable
link \(\alpha(\phi)\) used from Proposition~\ref{prop:agas_truncation} onward.
The local derivatives are
\[
    A_t^\alpha=1-\alpha,
    \qquad
    B_t^\alpha=r_t^\alpha,
    \qquad
    P_t^\alpha=1.
\]
The trace recursion is therefore
\[
    Z_{t+1}^\alpha
    =
    (1-\alpha)Z_t^\alpha+r_t^\alpha,
    \qquad
    Z_1^\alpha=0.
\]
Equivalently,
\[
    Z_t^\alpha
    =
    \sum_{j=1}^{t-1}
    (1-\alpha)^{t-1-j}r_j^\alpha .
\]
Thus the trace is the derivative of the filtered mean with respect to the gain:
\[
    Z_t^\alpha=\partial_\alpha\lambda_t^\alpha .
\]

For the Gaussian negative log-likelihood with unit variance, up to an additive
constant,
\[
    \ell(y,\lambda)=\frac12(y-\lambda)^2,
    \qquad
    \ell_{\lambda,t}^\alpha=-r_t^\alpha .
\]
Hence the one-period contribution to the negative policy gradient is
\[
    -h_t^\alpha
    =
    Z_t^\alpha r_t^\alpha .
\]
If the trace is truncated to its most recent forcing term,
\(Z_t^\alpha\simeq B_{t-1}^\alpha=r_{t-1}^\alpha\), then
\[
    -h_t^\alpha
    \simeq
    r_{t-1}^\alpha r_t^\alpha .
\]
This product is the local score-product signal that drives aGAS-type gain updates in the Gaussian-location case \cite{blasques2019accelerating}. 
The full trace replaces the one-step product by a geometrically weighted history of past forecast errors. In a slow filter, the difference can be large. 
After a persistent break, the one-step product underweights the recursive credit assigned to earlier gain decisions, as shown in Proposition~\ref{prop:canonical_myopia}.
\end{example}

The next example gives the same calculation in a non-linear volatility filter.
Volatility filtering makes the credit-assignment problem especially concrete:
a large squared return may reflect either a persistent change in volatility or
a transitory shock. A local score-product signal reacts to short-run alignment
of volatility scores. The trace instead measures whether an earlier gain decision
improved the subsequent predictive likelihoods generated by the whole
volatility recursion.

\begin{example}[Gaussian volatility filter under stochastic volatility]
\label{ex:sv_volatility_trace}
Suppose that the data are generated by the parameter-driven stochastic
volatility model
\[
    y_t=\exp(H_t/2)\varepsilon_t,
    \qquad
    H_{t+1}=\mu+\varphi(H_t-\mu)+\sigma_u u_{t+1},
\]
where the innovations are centred. The econometrician uses the
observation-driven Gaussian volatility filter
\[
    y_t\mid\mathcal F_{t-1}\sim N(0,\exp(f_t^\phi)),
    \qquad
    f_{t+1}^\phi
    =
    \omega+\beta f_t^\phi+\alpha(\phi)\psi_t^\phi,
\]
where
\[
    \psi_t^\phi
    =
    y_t^2\exp(-f_t^\phi)-1.
\]
Here \(f_t^\phi\) is the predictive state and the readout map is the identity.
For the Gaussian negative log-likelihood, up to an additive constant,
\[
    \ell(y_t,f_t^\phi)
    =
    \frac12\{f_t^\phi+y_t^2\exp(-f_t^\phi)\},
    \qquad
    \ell_{\lambda,t}^\phi
    =
    \partial_f\ell(y_t,f_t^\phi)
    =
    -\frac12\psi_t^\phi .
\]

Assume that a differentiable link
\(\alpha(\phi)\) parametrises the gain. Since \(X_t^\phi=f_t^\phi\), the local derivatives are
\[
    A_t^\phi
    =
    \partial_f f_{t+1}^\phi
    =
    \beta-\alpha(\phi)y_t^2\exp(-f_t^\phi)
    =
    \beta-\alpha(\phi)(1+\psi_t^\phi),
\]
and
\[
    B_t^\phi
    =
    \partial_\phi f_{t+1}^\phi
    =
    \alpha'(\phi)\psi_t^\phi .
\]
Substituting these derivatives into \eqref{eq:trace_recursion}, the trace satisfies
\[
    Z_{t+1}^\phi
    =
    \{\beta-\alpha(\phi)(1+\psi_t^\phi)\}Z_t^\phi
    +
    \alpha'(\phi)\psi_t^\phi .
\]
The one-period contribution is
\[
    h_t^\phi
    =
    Z_t^\phi \ell_{\lambda,t}^\phi
    =
    -\frac12 Z_t^\phi\psi_t^\phi .
\]
If the trace is truncated to one step, then
\[
    Z_t^\phi\simeq \alpha'(\phi)\psi_{t-1}^\phi,
    \qquad
    -h_t^\phi
    \simeq
    \frac12\alpha'(\phi)\psi_{t-1}^\phi\psi_t^\phi .
\]
Thus, up to the positive factor \(\alpha'(\phi)/2\) generated by the gain
link, the local product of consecutive volatility-score innovations is the
one-step truncation of the recursive policy-gradient signal. The full trace
retains older volatility-score innovations, transported by the realised
Jacobians
\[
    \beta-\alpha(\phi)(1+\psi_k^\phi).
\]
These Jacobians are data-dependent: when \(\psi_k^\phi\) is large they may
leave the contraction interval, which is the source of the contraction and
trace-truncation conditions of Section~\ref{sec:trace_regret}.
\end{example}
\subsection{Fixed-gain, adaptive-gain, and recursive credit}
\label{subsec:credit_synthesis}

The eligibility trace places the standard gain mechanisms on a single scale. The score-driven recursion fixes the update direction, so the mechanisms differ only in how they treat the gain. Fixed-gain GAS, described in Example~\ref{ex:fixed_gas_policy}, holds the gain constant and estimates the gain offline. A fixed-gain filter does not use an online credit signal to adapt the gain, but the counterfactual filtered path still has a recursive sensitivity with respect to the fixed gain. Adaptive-gain GAS, described in Example~\ref{ex:agas_policy}) updates the gain online through the product of consecutive scaled scores.
Proposition~\ref{prop:agas_truncation} shows that this score product is the one-step, (\(L=1\)),truncation of the trace, up to the gain-link derivative. The exact eligibility trace \eqref{eq:trace_recursion} keeps every past forcing term that remains active through the realised filter Jacobians. The exact trace is therefore the pathwise credit object against which all truncations are measured.

\begin{figure}[t]
\centering
\includegraphics[width=\linewidth]{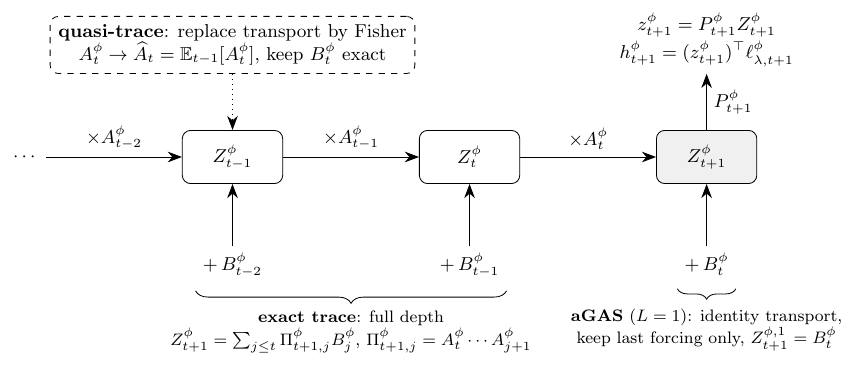}
\caption{\textbf{Credit flow in an adaptive score-driven filter.} The full-state
eligibility trace \(Z_t^\phi=\partial_\phi X_t^\phi\) obeys the forward
sensitivity recursion \(Z_{t+1}^\phi=A_t^\phi Z_t^\phi+B_t^\phi\). At each date the
direct policy effect \(B_t^\phi\) is \emph{injected} (upward arrows) and the
credit already carried in the state is \emph{transported} by the realised filter
Jacobian \(A_t^\phi\) (horizontal arrows); the readout \(P_t^\phi\) maps the trace
to the per-date policy-gradient contribution
\(h_t^\phi=(P_t^\phi Z_t^\phi)^\top\ell_{\lambda,t}^\phi\). Adaptive-gain GAS is
the one-step (\(L=1\)) truncation: it drops the transport and keeps only the most
recent forcing, \(Z_{t+1}^{\phi,1}=B_t^\phi\)
(Proposition~\ref{prop:agas_truncation}). The exact trace retains every past
forcing transported through the realised Jacobian products \(\Pi_{t+1,j}^\phi\).
The quasi-trace of Section~\ref{sec:quasi_traces} keeps the exact forcing
\(B_t^\phi\) but replaces the realised transport by its predictable Fisher
counterpart \(\widehat A_t=\mathbb E_{t-1}[A_t^\phi]\), which is stable by
construction.}
\label{fig:credit_flow}
\end{figure}

Figure~\ref{fig:credit_flow} summarises this credit flow. At each date the direct
policy effect \(B_t^\phi\) enters the trace, while the filter Jacobian \(A_t^\phi\) transports the credit already
accumulated. 
The readout
\(P_t^\phi\) then converts the full-state trace into the per-date contribution \(h_t^\phi\).
Adaptive-gain GAS keeps only the most recent injection, whereas the exact trace
keeps the whole transported chain.

The figure also clarifies two distinct roles played by curvature in a score-driven filter. The update direction uses a curvature scaling (S)—typically an inverse-information matrix—to determine the movement direction; Section~\ref{subsec:score_scaling_local_gains} fixes this scaling. The credit recursion, by contrast, employs the filter Jacobian \(A_t^\phi\) to determine how long past gain decisions remain eligible. These roles are logically separate: the paper keeps the direction scaling fixed and approximates only the transport of credit.

The figure also separates two roles played by curvature in a score-driven filter. The update direction uses a curvature scaling \(S\), typically an inverse-information matrix, to determine where the filter moves; Section~\ref{subsec:score_scaling_local_gains}) fixes this scaling. The credit recursion uses the filter Jacobian \(A_t^\phi\) to determine how long past gain decisions remain eligible. These two roles are logically distinct. The paper keeps the direction scaling fixed and approximates only the transport of credit.

The remainder of the paper develops the implementable hierarchy between the
one-step truncation and the exact trace. The exact trace is the right benchmark
but not a stable estimator, because the realised Jacobians transport observation
noise. Section~\ref{sec:trace_regret} truncates the trace to finite memory,
Section~\ref{sec:stale_traces} accounts for the stale credit carried by an online
policy, and Section~\ref{sec:quasi_traces} exploits the second curvature role
directly. 
The quasi-trace keeps the realised forcing \(B_t^\phi\) exact but replaces the
realised transport \(A_t^\phi\) by its expected, or Fisher, transport
\(\widehat A_t=\mathbb E_{t-1}[A_t^\phi]\). 
This replacement trades exactness for stability by construction.

\section{Implementable credit I: finite memory}
\label{sec:trace_regret}

Section~\ref{sec:eligibility_traces} established the eligibility trace \((Z_t^\phi)\) as the precise credit-assignment object under a fixed gain policy.
However, an online filter cannot maintain the full trace, as it extends all the way back to the beginning of the sample.
This section addresses the first of the four gaps in the organising identity~\eqref{eq:four_gaps}: the finite-memory error \((\mathcal E^{\mathrm{mem}})\).
By holding the policy fixed, the only source of approximation is the trace length. The central question becomes: how much credit accuracy does a filter lose when it retains only the most recent \(L\) periods of credit?
The answer is that contraction makes memory inexpensive. Under contraction, the truncation error decays geometrically with \(L\), so a learner using the truncated signal incurs only a logarithmic penalty in trace length.

Throughout this section, a current-policy object is computed on the counterfactual path that a single fixed policy \(\phi\) would have generated.
Holding the policy \(\phi\) fixed separates the finite-memory error from a second error. An online algorithm propagates the trace along the historical sequence of policies \(\phi_1,\dots,\phi_{t-1}\).
The stored online trace therefore carries stale credit, because earlier parts of the trace were computed under earlier policies.
Section~\ref{sec:stale_traces} studies that stale-credit error. In the present section, the policy is fixed, and finite memory is the only approximation.

\subsection{A hierarchy of credit-assignment objects}
\label{subsec:benchmark_hierarchy}

We now fix the hierarchy of trace objects used in this section and Section~\ref{sec:stale_traces}. The full current-policy trace \(Z_t^\phi\) is the exact derivative of the fixed-policy counterfactual path by a single fixed policy \(\phi\).
The finite-memory current-policy trace \(Z_t^{\phi,L}\) keeps only the most recent \(L\) forcing terms of that same counterfactual path. 
This section controls the error between \(Z_t^\phi\) and \(Z_t^{\phi,L}\).

Section~\ref{sec:stale_traces} then introduces two implementable traces. A refreshed trace recomputes recent credit under the current online policy \(\phi_t\). A stored trace instead propagates sensitivity along the historical sequence of online policies \(\phi_1,\ldots,\phi_{t-1}\). The approximation therefore has two steps:
\[
    \text{full current-policy trace}
    \ \longrightarrow\
    \text{finite-memory current-policy trace}
    \ \longrightarrow\
    \text{stored online trace},
\]
The first arrow is the truncation error studied in this section. The second arrow is the stale-credit error studied in Section~\ref{sec:stale_traces}. After Section~\ref{sec:quasi_traces} introduces the quasi-trace, Table~\ref{tab:hierarchy} gives a consolidated map of all trace objects, the gap each object pays, the cost of that gap, and the stability requirement attached to that object.

\subsection{Current-policy truncation}
\label{subsec:current_policy_truncation}

We now define the two current-policy objects used in the regret bound: the exact one-period gradient and its finite-memory approximation. 
For \(t=1,\dots,T\), the realised one-period policy loss is \(\ell_t(\phi)=\ell(y_t,\lambda_t^\phi)\), with the observations held fixed. Thus \(\ell_t(\phi)\) measures how the predictive loss at date \(t\) would change if the single policy \(\phi\) had generated the whole filtered path. By the pathwise identity, \(\nabla_\phi \ell_t(\phi)=h_t^\phi=(z_t^\phi)^\top\ell_{\lambda,t}^\phi\). For an integer \(L\ge1\), define the \(L\)-truncated full-state trace by
\begin{equation}
\label{eq:truncated_full_trace}
    Z_t^{\phi,L}
    =
    \sum_{j=\max\{1,t-L\}}^{t-1}
    \Pi_{t,j}^\phi B_j^\phi,
    \qquad
    t=1,\ldots,T,
\end{equation}
with the convention that an empty sum is zero. 
The corresponding predictive trace is
\begin{equation}
\label{eq:truncated_predictive_trace}
    z_t^{\phi,L}
    =
    P_t^\phi Z_t^{\phi,L}.
\end{equation}
The truncated one-period gradient signal is
\begin{equation}
\label{eq:truncated_gradient_signal}
    h_t^{\phi,L}
    =
    (z_t^{\phi,L})^\top\ell_{\lambda,t}^\phi
    =
    \widehat\nabla_\phi^{\,L} \ell_t(\phi).
\end{equation}
The notation \(\widehat\nabla_\phi^{\,L}\ell_t(\phi)\) denotes the approximate gradient used by the learner. In general, this approximate gradient is not the gradient of another loss. The approximation becomes exact only when \(L\ge t-1\). The case \(L=1\) keeps only the most recent forcing term \(B_{t-1}^\phi\) , and corresponds to the recursive analogue of local score-product feedback. The truncation error is the tail of discarded forcing terms. The size of that tail is determined by the Jacobian products that transport old perturbations forward. We therefore impose geometric forgetting on the linearised recursion, uniformly over a compact policy set, because the regret bound evaluates gradients along a sequence of policies in that set.

\begin{assumption}[Uniform trace stability]
\label{ass:trace_stability}
Fix a non-empty compact set
\(\Phi_0\subset\operatorname{int}(\Phi)\). Along the realised observation path
\(y_{1:T}\), Assumption~\ref{ass:pathwise_trace} holds for every
\(\phi\in\Phi_0\). All norms are Euclidean norms and their induced operator
norms. There exist constants
\[
    C_\Pi^{\mathrm{tr}}<\infty,\qquad
    C_B^{\mathrm{tr}}<\infty,\qquad
    C_P^{\mathrm{tr}}<\infty,\qquad
    C_\ell^{\mathrm{tr}}<\infty,
    \qquad
    \rho_{\mathrm{tr}}\in(0,1),
\]
such that, for every \(\phi\in\Phi_0\) and every \(1\leq j<t\leq T\),
\begin{equation}
\label{eq:state_transition_norm_geometric_bound}
    \|\Pi_{t,j}^\phi\|
    \leq
    C_\Pi^{\mathrm{tr}}\rho_{\mathrm{tr}}^{\,t-j-1},
\end{equation}
and, for all admissible indices,
\begin{equation}
\label{eq:auxiliary_bounds}
    \|B_j^\phi\|\leq C_B^{\mathrm{tr}},
    \qquad
    \|P_t^\phi\|\leq C_P^{\mathrm{tr}},
    \qquad
    \|\ell_{\lambda,t}^\phi\|\leq C_\ell^{\mathrm{tr}}.
\end{equation}
\end{assumption}
Assumption~\ref{ass:trace_stability} is a finite-horizon pathwise contraction condition. 
The bound \eqref{eq:state_transition_norm_geometric_bound} makes transported perturbations decay geometrically. 
The remaining bounds keep the forcing terms, readout maps, and marginal loss gradients from amplifying the discarded tail. 
The key parameter is \(\rho_{\mathrm{tr}}\), which measures the memory of the linearised recursion. A small value of \(\rho_{\mathrm{tr}}\) means that old perturbations fade quickly. A value of \(\rho_{\mathrm{tr}}\) close to one means that old perturbations remain eligible for many periods.

This condition is the trace analogue of the contraction and invertibility conditions used in score-driven filtering theory \cite{blasques2015information,gorgi2024optimality,beutner2026consistency,donker2025stability}. The condition is strong because the condition constrains realised Jacobian products. The condition can fail when the score has unbounded support.
For example, in the Poisson design the realised Jacobian \(\beta-\alpha_t y_t e^{-f_t}\) is unbounded, so no deterministic \(\rho_{\mathrm{tr}}<1\) satisfies the bound pathwise. A weaker stability theory would use a moment condition such as \(\mathsf E\log|A_t^\phi|<0\) \cite{straumann2006qmle,wintenberger2013continuous,blasques2022maximum,bougerol1993kalman}. Section~\ref{sec:quasi_traces} takes a different route: the quasi-trace restores deterministic contraction by replacing realised transport with predictable transport. Exactness of the trace is therefore distinct from stability of the online signal.
\begin{proposition}[Geometric trace-truncation error]
\label{prop:trace_truncation_error}
Suppose Assumption~\ref{ass:trace_stability} holds. Then, uniformly over
\(\phi\in\Phi_0\), \(t=1,\ldots,T\), and \(L\geq1\),
\begin{equation}
\label{eq:full_trace_truncation_bound}
    \|Z_t^\phi-Z_t^{\phi,L}\|
    \leq
    C_\Pi^{\mathrm{tr}} C_B^{\mathrm{tr}}
    \frac{\rho_{\mathrm{tr}}^L}{1-\rho_{\mathrm{tr}}}.
\end{equation}
Consequently,
\begin{equation}
\label{eq:predictive_trace_truncation_bound}
    \|z_t^\phi-z_t^{\phi,L}\|
    \leq
    C_P^{\mathrm{tr}} C_\Pi^{\mathrm{tr}} C_B^{\mathrm{tr}}
    \frac{\rho_{\mathrm{tr}}^L}{1-\rho_{\mathrm{tr}}},
\end{equation}
and
\begin{equation}
\label{eq:gradient_trace_truncation_bound}
    \|\nabla_\phi \ell_t(\phi)-\widehat\nabla_\phi^{\,L}\ell_t(\phi)\|
    \leq
    C_\ell^{\mathrm{tr}} C_P^{\mathrm{tr}} C_\Pi^{\mathrm{tr}} C_B^{\mathrm{tr}}
    \frac{\rho_{\mathrm{tr}}^L}{1-\rho_{\mathrm{tr}}}.
\end{equation}
If \(L\geq t-1\), the truncated trace is exact.
\end{proposition}

\begin{figure}[t]
\centering
\includegraphics[width=0.58\linewidth]{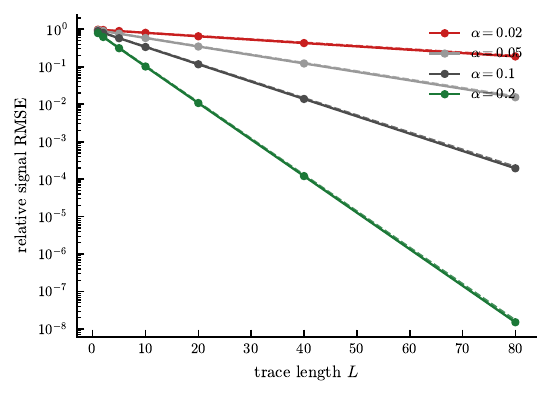}
\caption{\textbf{Geometric trace truncation.}
The figure compares full current-policy trace signals with finite-memory trace signals in the Gaussian location filter, on a logarithmic scale.
The relative approximation error against the trace length \(L\) (solid, with markers) decreases geometrically and matches the geometric reference \(\rho_{\mathrm{tr}}^L\) (dashed) line for line.
The decay is slow when the gain is small, because the relevant Jacobian is close to one.
This is the numerical counterpart of Proposition~\ref{prop:trace_truncation_error}: the geometric decay that underlies the logarithmic trace length of Corollary~\ref{cor:logarithmic_trace_length}.}
\label{fig:trace_truncation_geometry}
\end{figure}

The proof appears in Appendix~\ref{app:trace_regret_proofs}. This bound is deterministic, conditional on the realised path. Notably, the argument relies solely on geometric forgetting, requiring neither correct specification, stationarity, nor a population objective. The term \(\rho_{\mathrm{tr}}^L\) quantifies the impact of truncating the trace \(L\) periods into the past, while \((1-\rho_{\mathrm{tr}})^{-1}\) controls the geometric tail. At the signal level, this result bounds the finite-memory term \((\mathcal{E}^{\mathrm{mem}})\) in the organising identity~\eqref{eq:four_gaps}, and formalises the break calculation in Section~\ref{subsec:canonical_motivation}. Slow filters, with Jacobians near one, yield \(\rho_{\mathrm{tr}}\) close to one, so historical gain decisions persist, and short traces are accurate only for sufficiently contractive filters. Trace length \(L\) is a computational choice, whereas the decay rate \(\rho_{\mathrm{tr}}\) is set by the realised Jacobians. Figure~\ref{fig:trace_truncation_geometry} illustrates this geometric decay in the location filter and shows that decay is slow when the gain is small.

The truncation bound becomes a regret statement by the standard projected-gradient argument of online convex optimisation \cite{zinkevich2003online,hazan2016introduction}. We apply that argument to the realised current-policy losses \(\ell_t\). The learner uses the truncated signal \(\widehat\nabla_\phi^{,L}\ell_t(\phi_t)\) instead of the exact gradient \(\nabla_\phi\ell_t(\phi_t)\). 
The regret bound therefore contains the usual projected-gradient terms plus a deterministic bias from trace truncation, as in online learning with memory or delayed feedback \cite{anava2015memory,joulani2013online}. 
The convexity assumption below is a benchmark assumption on the realised current-policy losses. Convexity is not a general property of observation-driven filters. When the maps \(\phi\mapsto \ell_t(\phi)\) are non-convex, the trace identities and the truncation bound still hold, but a regret statement requires localisation or a convex surrogate.
\begin{assumption}[Convex current-policy losses]
\label{ass:convex_policy_losses}
The set \(\Phi_0\subset\mathbb R^d\) in
Assumption~\ref{ass:trace_stability} is convex and has finite Euclidean
diameter:
\[
    \|\phi-\phi'\|\leq D_\Phi,
    \qquad
    \phi,\phi'\in\Phi_0 .
\]
For each \(t=1,\ldots,T\), the realised current-policy loss
\(\ell_t:\Phi_0\to\mathbb R\) is convex and differentiable on an open
neighbourhood of \(\Phi_0\).
\end{assumption}

\begin{example}[Convexity in the canonical break experiment]
\label{ex:canonical_convexity}
In the noise-free break experiment of
Section~\ref{subsec:canonical_motivation}, the realised current-policy losses
are
\[
    \ell_t(\alpha)
    =
    \tfrac12(r_t^\alpha)^2
    =
    \tfrac{\delta^2}{2}(1-\alpha)^{2t},
    \qquad
    t\geq0,
\]
each of which is convex in \(\alpha\) on any compact
\(\Phi_0\subset(0,1)\). Assumption~\ref{ass:convex_policy_losses} therefore
holds exactly in the canonical diagnostic. In general observation-driven recursions,
the realised losses need not be convex in the policy parameter. In those cases,
the regret statement below should be read as a benchmark for localised or
surrogate formulations.
\end{example}
Define the gradient bound \(G\) and the truncation bias \(\varepsilon_L=G\rho_{\mathrm{tr}}^L\) in \eqref{eq:trace_regret_constants}. Under Assumption~\ref{ass:trace_stability}, \(\|\widehat\nabla_\phi^{\,L}\ell_t\|\le G\) and \(\|\nabla_\phi\ell_t-\widehat\nabla_\phi^{\,L}\ell_t\|\le\varepsilon_L\), uniformly; the first is the geometric-sum argument applied to the truncated trace, the second is \eqref{eq:gradient_trace_truncation_bound}.
Define
\begin{equation}
\label{eq:trace_regret_constants}
    G
    =
    \frac{
        C_\ell^{\mathrm{tr}}
        C_P^{\mathrm{tr}}
        C_\Pi^{\mathrm{tr}}
        C_B^{\mathrm{tr}}
    }{1-\rho_{\mathrm{tr}}},
    \qquad
    \varepsilon_L
    =
    G\rho_{\mathrm{tr}}^L .
\end{equation}
Under Assumption~\ref{ass:trace_stability},
\[
    \big\|\widehat\nabla_\phi^{\,L}\ell_t(\phi)\big\|
    \leq G,
    \qquad
    \big\|\nabla_\phi \ell_t(\phi)
        -\widehat\nabla_\phi^{\,L}\ell_t(\phi)\big\|
    \leq \varepsilon_L,
\]
uniformly over \(\phi\in\Phi_0\), \(t=1,\ldots,T\), and \(L\geq1\). The first
bound follows by applying the same geometric-sum argument directly to the
truncated trace. The second is
\eqref{eq:gradient_trace_truncation_bound}.

\begin{theorem}[Current-policy regret with truncated traces]
\label{thm:truncated_trace_regret}
Suppose Assumptions~\ref{ass:trace_stability} and
\ref{ass:convex_policy_losses} hold. Fix \(L\geq1\). Let
\(\phi_1\in\Phi_0\), let \(\mu>0\) be a step size, and define
\[
    \phi_{t+1}
    =
    \operatorname{Proj}_{\Phi_0}
    \left\{
        \phi_t-\mu\,\widehat\nabla_\phi^{\,L}\ell_t(\phi_t)
    \right\},
    \qquad
    t=1,\ldots,T,
\]
where \(\operatorname{Proj}_{\Phi_0}\) is Euclidean projection onto
\(\Phi_0\). Then, for every fixed comparator \(\phi^\star\in\Phi_0\),
\begin{equation}
\label{eq:truncated_trace_regret_bound}
    \sum_{t=1}^{T}
    \{\ell_t(\phi_t)-\ell_t(\phi^\star)\}
    \leq
    \frac{D_\Phi^2}{2\mu}
    +
    \frac{\mu T G^2}{2}
    +
    D_\Phi T\varepsilon_L .
\end{equation}
\end{theorem}

The proof appears in Appendix~\ref{app:trace_regret_proofs}. This result extends the standard projected-gradient regret bound by introducing an additional term. The first term captures the initialisation cost, the second reflects the step-size cost, and the third term, \(D_\Phi T\varepsilon_L\), quantifies the deterministic penalty from truncating the trace. The signal \(\widehat\nabla_\phi^{\,L}\ell_t(\phi_t)\) serves as the finite-memory current-policy gradient and is the appropriate benchmark for updating \(\phi_t\). However, it does not yet represent the trace produced by an online run that propagates credit through the entire historical sequence of policies \(\phi_1,\dots,\phi_{t-1}\).
In this theorem, truncation manifests solely as a deterministic bias. Section~\ref{sec:stale_traces} examines the additional stale-credit error arising from online propagation. While the theorem benchmarks the learner against a single fixed policy, a moving optimal gain policy requires comparison to a time-varying comparator sequence. The same projected-gradient framework yields the dynamic-regret bound below, which serves as the online performance guarantee used in Section~\ref{subsec:numerical_memory} to compare trace learning with a clairvoyant oracle.

\begin{corollary}[Dynamic regret against a moving comparator]
\label{cor:dynamic_regret}
Under the assumptions and the projected update of
Theorem~\ref{thm:truncated_trace_regret}, let \((\phi^\star_t)_{t=1}^{T}\) be any
comparator sequence in \(\Phi_0\), with path length
\(P_T=\sum_{t=1}^{T-1}\|\phi^\star_{t+1}-\phi^\star_t\|\). Then
\begin{equation}
\label{eq:dynamic_regret_bound}
    \sum_{t=1}^{T}\{\ell_t(\phi_t)-\ell_t(\phi^\star_t)\}
    \leq
    \frac{D_\Phi^2}{2\mu}
    +\frac{D_\Phi P_T}{\mu}
    +\frac{\mu T G^2}{2}
    +D_\Phi T\varepsilon_L .
\end{equation}
\end{corollary}
The proof is in Appendix~\ref{app:trace_regret_proofs}. 
When a comparator is fixed, (\(P_T=0\)), and the bound reduces to Theorem~\ref{thm:truncated_trace_regret}. When the comparator moves, the additional term \(D_\Phi P_T/\mu\) is the price of tracking a moving optimum. 
This price grows with the total distance travelled by the comparator sequence.
Section~\ref{subsec:numerical_memory} measures this terms against a clairvoyant oracle.
The comparison between the full trace and the truncated trace is unchanged: finite memory enters only through the common bias term \(D_\Phi T\varepsilon_L\).
\begin{remark}[Expected current-policy regret]
\label{rem:expected_current_policy_regret}
The bound is pathwise, so it also holds in expectation. Suppose
Assumption~\ref{ass:measurable_trace_versions} holds on \(\Phi_0\), and
Assumptions~\ref{ass:trace_stability} and~\ref{ass:convex_policy_losses} hold
almost surely with deterministic constants. If \(\phi_1\) is
\(\mathcal F_0\)-measurable and \(\Phi_0\)-valued and the regret summands are
integrable, then \eqref{eq:truncated_trace_regret_bound} holds with the
left-hand side replaced by its conditional expectation \(\mathsf E_0\),
obtained by averaging the pathwise inequality.
\end{remark}
\begin{corollary}[Logarithmic trace length]
\label{cor:logarithmic_trace_length}
Under the assumptions of Theorem~\ref{thm:truncated_trace_regret}, choose
\[
    \mu=\frac{D_\Phi}{G\sqrt T}.
\]
Then, for every fixed \(\phi^\star\in\Phi_0\) and every \(L\geq1\),
\begin{equation}
\label{eq:log_trace_precondition}
    \sum_{t=1}^{T}
    \{\ell_t(\phi_t)-\ell_t(\phi^\star)\}
    \leq
    D_\Phi G\sqrt T
    +
    D_\Phi G T\rho_{\mathrm{tr}}^L .
\end{equation}
In particular, if
$
    L
    \geq
    \frac{\log T}{2|\log\rho_{\mathrm{tr}}|},
$
then
\begin{equation}
\label{eq:log_trace_regret_bound}
    \sum_{t=1}^{T}
    \{\ell_t(\phi_t)-\ell_t(\phi^\star)\}
    \leq
    2D_\Phi G\sqrt T .
\end{equation}
\end{corollary}

The proof appears in Appendix~\ref{app:trace_regret_proofs}. With the standard step size, the regret consists of two terms: the projected-gradient term \((D_\Phi G\sqrt{T})\) and the truncation term \((D_\Phi G T\rho_{\mathrm{tr}}^L)\). To ensure the truncation term remains \(O(\sqrt{T})\), the trace length must satisfy \(L,|\log\rho_{\mathrm{tr}}| \geq \tfrac{1}{2}\log T\). As a result, the required memory grows only logarithmically with \(T\), with the proportionality constant governed by the forgetting rate. When \(\rho_{\mathrm{tr}}\) approaches one, \(|\log\rho_{\mathrm{tr}}|\approx 1-\rho_{\mathrm{tr}}\), implying that slow filters require long traces—the precise setting where one-step feedback is least effective, as established in Proposition~\ref{prop:canonical_myopia}.

\subsection{A bias--variance view of trace length}
\label{subsec:trace_length_bias_variance}

Corollary~\ref{cor:logarithmic_trace_length} shows that a longer trace reduces deterministic truncation bias. The corollary does not imply that the best online signal should use the largest possible trace length. The trace signal is random. Older credit terms may contain useful persistent direction, but older credit terms may also transport score noise and curvature shocks through the filter Jacobians. This subsection adds a complementary bias--variance diagnostic. The diagnostic is conditional on a chosen information benchmark. The diagnostic studies the learning signal and does not replace the pathwise identity.

By the unrolled representation \eqref{eq:unrolled_trace_pathwise}, the one-period signal is a sum of lagged credit terms \(C_{t,k}^\phi\),
\begin{equation}
\label{eq:lag_credit_contribution}
    C_{t,k}^\phi
    :=
    \begin{cases}
    \left(
        P_t^\phi
        \Pi_{t,t-1-k}^\phi
        B_{t-1-k}^\phi
    \right)^\top
    \ell_{\lambda,t}^\phi,
    & 0\leq k\leq t-2,\\[0.4em]
    0,
    & k>t-2,
    \end{cases}
    \qquad
    C_{t,k}^\phi\in\mathbb R^d .
\end{equation}
The second case sets the lagged contribution to zero when the lag reaches before the start of the sample. 
The full and truncated one-period signals are
\begin{equation}
\label{eq:lag_credit_sum}
    h_t^\phi
    =
    \sum_{k\geq0}C_{t,k}^\phi,
    \qquad
    h_t^{\phi,L}
    =
    \sum_{k=0}^{L-1}C_{t,k}^\phi .
\end{equation}
Fix a sub-\(\sigma\)-field \(\mathcal H_t\subseteq\mathcal F_t\). This information set defines the benchmark against which persistent credit is separated from zero-mean fluctuation. For each lag, decompose the credit contribution into its conditional mean and its zero-mean part:
\begin{equation}
\label{eq:signal_noise_decomposition}
    \overline{C}_{t,k}^\phi
    :=
    \mathsf E\!\left[
        C_{t,k}^\phi
        \mid
        \mathcal H_t
    \right],
    \qquad
    \xi_{t,k}^\phi
    :=
    C_{t,k}^\phi-\overline{C}_{t,k}^\phi .
\end{equation}
Then
\[
    \mathsf E[\xi_{t,k}^\phi\mid\mathcal H_t]=0.
\]
The conditional target associated with the full trace signal is
\begin{equation}
\label{eq:directional_trace_target}
    g_t^\phi
    :=
    \mathsf E[h_t^\phi\mid\mathcal H_t]
    =
    \sum_{k\geq0}\overline{C}_{t,k}^\phi .
\end{equation}
A coarser \(\mathcal H_t\) classifies more credit variation as noise. A finer choice of \(\mathcal H_t\) classifies more credit variation as persistent direction. The next result decomposes the trace-length error into a squared bias term and a variance term.
\begin{proposition}[Conditional bias--variance decomposition]
\label{prop:trace_length_mse_decomposition}
Fix \(t\leq T\), \(\phi\in\Phi_0\), and a sub-\(\sigma\)-field
\(\mathcal H_t\subseteq\mathcal F_t\). Assume that
\(C_{t,k}^\phi\in L^2\) for \(k=0,\ldots,t-2\), and define
\(\overline{C}_{t,k}^\phi\), \(\xi_{t,k}^\phi\), and \(g_t^\phi\) by
\eqref{eq:signal_noise_decomposition}--\eqref{eq:directional_trace_target}.
For \(L\geq1\), set
\[
    R_{t,L}^\phi
    :=
    \sum_{k\geq L}\overline{C}_{t,k}^\phi,
    \qquad
    \mathcal V_{t,L}^\phi
    :=
    \mathsf E\!\left[
        \left\|
        \sum_{k=0}^{L-1}\xi_{t,k}^\phi
        \right\|^2
        \,\middle|\,\mathcal H_t
    \right].
\]
Then
\begin{equation}
\label{eq:trace_length_mse_identity}
    \mathsf E\!\left[
        \|h_t^{\phi,L}-g_t^\phi\|^2
        \,\middle|\,\mathcal H_t
    \right]
    =
    \|R_{t,L}^\phi\|^2+\mathcal V_{t,L}^\phi .
\end{equation}
Moreover, increasing the trace length from \(L\) to \(L+1\) reduces the
conditional mean-square error if and only if
\begin{equation}
\label{eq:exact_marginal_trace_rule}
    \|R_{t,L}^\phi\|^2-\|R_{t,L+1}^\phi\|^2
    >
    \mathcal V_{t,L+1}^\phi-\mathcal V_{t,L}^\phi .
\end{equation}
The exact reduction in squared conditional bias is
\begin{equation}
\label{eq:exact_bias_reduction_alignment}
    \|R_{t,L}^\phi\|^2-\|R_{t,L+1}^\phi\|^2
    =
    2\langle R_{t,L}^\phi,\overline{C}_{t,L}^\phi\rangle
    -
    \|\overline{C}_{t,L}^\phi\|^2 .
\end{equation}
\end{proposition}
The proof is in Appendix~\ref{app:trace_regret_proofs}. 
The conditional mean-square error has two components. The first component is the squared bias \(|R_{t,L}^\phi|^2\), which comes from omitted mean credit. The second component is the variance \(\mathcal V_{t,L}^\phi\), which comes from retained zero-mean fluctuations. Adding one lag is useful exactly when the reduction in squared bias is larger than the increase in variance, as shown in \eqref{eq:exact_marginal_trace_rule}. The squared bias need not decrease monotonically. A new mean credit term reduces the bias only when that term is sufficiently aligned with the remaining tail, as shown in \eqref{eq:exact_bias_reduction_alignment}. An explicit trace-length rule follows from two envelope conditions: one condition controls the directional tail, and the other condition controls the noise covariance across lags.

\begin{assumption}[Signal and noise envelopes]
\label{ass:trace_length_envelopes}
Fix \(t\leq T\), \(\phi\in\Phi_0\), and the conditioning information
\(\mathcal H_t\) used in
Proposition~\ref{prop:trace_length_mse_decomposition}. There exist an
\(\mathcal H_t\)-measurable random variable
\(\mathfrak B_t^\phi<\infty\), an \(\mathcal H_t\)-measurable random variable
\(v_t^\phi<\infty\), constants
$
    \rho_{\mathrm{sig}}\in(0,1)
$, 
$
    \rho_{\mathrm{noise}}\in[0,1]
$, 
and a non-negative sequence \((\gamma_h)_{h\geq0}\) such that, for all \(L\geq1\),
\begin{equation}
\label{eq:directional_bias_envelope}
    \|R_{t,L}^\phi\|
    \leq
    \mathfrak B_t^\phi\rho_{\mathrm{sig}}^L,
\end{equation}
and, for all \(k,\ell\geq0\),
\begin{equation}
\label{eq:trace_noise_covariance_envelope}
    \left|
    \mathsf E\!\left[
        \langle \xi_{t,k}^\phi,\xi_{t,\ell}^\phi\rangle
        \,\middle|\,\mathcal H_t
    \right]
    \right|
    \leq
    v_t^\phi
    \rho_{\mathrm{noise}}^{k+\ell}
    \gamma_{|k-\ell|}.
\end{equation}
Finally,
\begin{equation}
\label{eq:trace_noise_covariance_sum}
    \Xi_\rho
    :=
    \gamma_0+2\sum_{h=1}^{\infty}\gamma_h\rho_{\mathrm{noise}}^h
    <\infty .
\end{equation}
\end{assumption}
\begin{corollary}[Trace-length envelope]
\label{cor:trace_length_envelope}
Under the conditions of
Proposition~\ref{prop:trace_length_mse_decomposition}, suppose
Assumption~\ref{ass:trace_length_envelopes} holds. Then, for every \(L\geq1\),
\begin{equation}
\label{eq:trace_length_mse_envelope}
    \mathsf E\!\left[
        \|h_t^{\phi,L}-g_t^\phi\|^2
        \,\middle|\,\mathcal H_t
    \right]
    \leq
    Q_t^\phi(L)
    :=
    (\mathfrak B_t^\phi)^2\rho_{\mathrm{sig}}^{2L}
    +
    v_t^\phi \Xi_\rho
    \sum_{k=0}^{L-1}\rho_{\mathrm{noise}}^{2k}.
\end{equation}
If
\[
    0<\rho_{\mathrm{sig}}<\rho_{\mathrm{noise}}\leq1,
    \qquad
    \mathfrak B_t^\phi>0,
    \qquad
    v_t^\phi \Xi_\rho>0,
\]
define
\begin{equation}
\label{eq:trace_length_tau}
    \tau_t^\phi
    :=
    \frac{
        \log\!\left\{
            (\mathfrak B_t^\phi)^2(1-\rho_{\mathrm{sig}}^2)
            /(v_t^\phi \Xi_\rho)
        \right\}
    }{
        2\log(\rho_{\mathrm{noise}}/\rho_{\mathrm{sig}})
    } .
\end{equation}
Then the smallest integer minimiser of the envelope \(Q_t^\phi(L)\) over
\(L\geq1\) is
\begin{equation}
\label{eq:trace_length_envelope_minimiser}
    L_t^{\mathrm{env}}
    =
    \max\{1,\lceil\tau_t^\phi\rceil\}.
\end{equation}
\end{corollary}
The proof is in Appendix~\ref{app:trace_regret_proofs}. The envelope \(Q_t^\phi(L)\) in \eqref{eq:trace_length_mse_envelope} has two terms. The first term is a squared-bias envelope, which decays at rate \(\rho_{\mathrm{sig}}^{2L}\). The second term is a variance envelope, which increases with the number of retained lags. When directional credit decays faster than noise, meaning \(\rho_{\mathrm{sig}}<\rho_{\mathrm{noise}}\), the envelope has a finite optimal trace length. The closed-form threshold \(\tau_t^\phi\) in \eqref{eq:trace_length_tau} shows how this optimal length depends on signal and noise scales. The optimal envelope length \(L_t^{\mathrm{env}}\) in \eqref{eq:trace_length_envelope_minimiser} is shorter when the noise scale \(v_t^\phi\Xi_\rho\) is larger, and longer when the directional scale \(\mathfrak B_t^\phi\) is larger.

When realised transport injects substantial noise, the variance term can dominate. This is the curvature gap studied in Section~\ref{sec:quasi_traces}. Trace length is therefore both a memory parameter and a regularisation parameter for the online signal. Both errors studied in the present section assume that the current policy generated the whole past path. Section~\ref{sec:stale_traces} drops this assumption and studies the stale credit carried by an online trace propagated through past policy values.

\section{Implementable credit II: stored and stale credit} \label{sec:stale_traces}

This section closes the second and third gaps of the organising
identity~\eqref{eq:four_gaps}: the window-start gap \(\mathcal E^{\mathrm{start}}\)
and the stale-credit gap \(\mathcal E^{\mathrm{stale}}\).
Section~\ref{sec:trace_regret} studied the truncated current-policy trace. This trace is obtained by evaluating the recent recursion under the current policy value 
\(\phi_t\). It is therefore the natural finite-memory derivative for updating \(\phi_t\). 
A live online filter, however, does not necessarily store this object. The stored trace has been propagated through the historical policy sequence \(\phi_1,\ldots,\phi_{t-1}\). When the policy has moved, the stored trace assigns credit using stale states, stale forcing terms, and stale Jacobians.

This is the observation-driven analogue of the stale-gradient issue for nonlinear eligibility traces \cite{gupta2024past}. In the present setting, staleness enters not only through old forcing terms, but also through the states and Jacobians generated by past policy values.
We isolate this error from the finite-memory error controlled in Proposition~\ref{prop:trace_truncation_error}.
We then bound the stale-credit error using a primitive staleness envelope and combine the resulting bound with
Theorem~\ref{thm:truncated_trace_regret}.

\subsection{From current-policy traces to stored traces}
\label{subsec:from_current_policy_to_stored}

Let \(\phi_t\) be the policy value used at date \(t\). The exact
current-policy gradient is \(\nabla_\phi \ell_t(\phi_t)\). The finite-memory
current-policy signal studied in Section~\ref{sec:trace_regret} is
\(\widehat\nabla_\phi^{\,L}\ell_t(\phi_t)\).
Both objects are benchmarks. They are computed by evaluating the relevant counterfactual recursion under the current policy value \(\phi_t\). 
A practical online implementation, however, usually carries a stored trace. That stored trace has been propagated under the historical policy sequence \(\phi_1,\ldots,\phi_{t-1}\).

It is useful to introduce an intermediate object between the current-policy signal and the stored online signal. We call this object the refreshed window signal. The refreshed signal recomputes the active window under the current policy value \(\phi_t\), but starts from the online state available at the beginning of the window. The total discrepancy between the exact current-policy gradient and the stored online signal can then be decomposed as
\begin{align}
\label{eq:total_stale_decomposition}
    \nabla_\phi \ell_t(\phi_t)-\widetilde h_t^L
    &=
    \{\nabla_\phi \ell_t(\phi_t)-\widehat\nabla_\phi^{\,L}\ell_t(\phi_t)\}
    \notag\\
    &\quad+
    \{\widehat\nabla_\phi^{\,L}\ell_t(\phi_t)-h_t^{{\rm R},L}\}
    \notag\\
    &\quad+
    \{h_t^{{\rm R},L}-\widetilde h_t^L\}.
\end{align}
Here \(\widetilde h_t^L\) denotes the signal delivered by the stored online
trace and \(h_t^{{\rm R},L}\) the refreshed window signal. 
Both objects are defined formally below and collected in \eqref{eq:refreshed_stored_signals}.

The first term in \eqref{eq:refreshed_stored_signals} is the finite-memory error controlled in
Proposition~\ref{prop:trace_truncation_error}. 
The second term is the window-start error. This error appears because the refreshed window starts from the online state at the beginning of the window, rather than from the current-policy counterfactual state. The window-start error vanishes if the current-policy state is maintained. The third term is the stale-credit error. This term compares a policy-consistent refreshed trace with a trace accumulated under historical policy values.

The remainder of this section isolates and bounds the stale-credit error. 
The three terms in \eqref{eq:total_stale_decomposition} are the finite-memory gap, the window-start gap, and the stale-credit gap.
Together with the curvature gap of Section~\ref{sec:quasi_traces} they form the
four-term identity~\eqref{eq:four_gaps} that organises the paper. The
curvature gap is absent from \eqref{eq:total_stale_decomposition} because the
stored and refreshed traces here are transported through the realised filter
Jacobians, exactly as the exact trace is.

\paragraph{\textbf{Historical state.}}
Fix a date \(t\), a trace length \(L\geq1\), and a realised policy sequence
\(\phi_1,\ldots,\phi_t\in\Phi_0\). The comparison is pathwise: the observations
and policy values inside the window are held fixed. The online state is generated
by the historical recursion
\[
    \bar X_{1}=X_1,
    \qquad
    \bar X_{k+1}
    =
    F(\bar X_k,y_k,\phi_k),
    \qquad
    k=1,\ldots,t-1 .
\]
Let
\[
    a_t:=\max\{1,t-L\}.
\]
The active window contains the transitions \(k=a_t,\ldots,t-1\). The refreshed
and stored traces defined below both start from the same online state
\(\bar X_{a_t}\). This convention removes initial-condition effects from the
comparison. The remaining difference comes only from using the current policy
value \(\phi_t\) or the historical policy values \(\phi_{a_t},\ldots,\phi_{t-1}\)
inside the active window.

\paragraph{\textbf{Refreshed window trace.}}
The refreshed path recomputes the active window under the current policy value
\(\phi_t\):
\[
    X_{a_t\mid t}^{\mathrm R}:=\bar X_{a_t},
    \qquad
    X_{k+1\mid t}^{\mathrm R}
    =
    F(X_{k\mid t}^{\mathrm R},y_k,\phi_t),
    \qquad
    k=a_t,\ldots,t-1 .
\]
Define
\[
    A_{k\mid t}^{\mathrm R}
    :=
    D_xF(X_{k\mid t}^{\mathrm R},y_k,\phi_t),
    \qquad
    B_{k\mid t}^{\mathrm R}
    :=
    D_u F(X_{k\mid t}^{\mathrm R},y_k,\phi_t).
\]
The refreshed window trace is
\begin{equation}
\label{eq:refreshed_window_trace}
    Z_{a_t\mid t}^{\mathrm R,L}=0,
    \qquad
    Z_{k+1\mid t}^{\mathrm R,L}
    =
    A_{k\mid t}^{\mathrm R}Z_{k\mid t}^{\mathrm R,L}
    +
    B_{k\mid t}^{\mathrm R},
    \qquad
    k=a_t,\ldots,t-1 .
\end{equation}
Equivalently,
\[
    Z_{t\mid t}^{\mathrm R,L}
    =
    \sum_{j=a_t}^{t-1}
    A_{t-1\mid t}^{\mathrm R}\cdots A_{j+1\mid t}^{\mathrm R}
    B_{j\mid t}^{\mathrm R},
\]
with the empty product equal to the identity. This is the policy-consistent
\(L\)-step trace on the active window, conditional on the chosen starting state
\(\bar X_{a_t}\).

\paragraph{\textbf{Stored window trace.}}
The stored trace uses the same observations and the same starting state \(\bar X_{a_t}\), but it
keeps the historical policy values used by the online recursion. Define
\[
    \bar A_k
    :=
    D_xF(\bar X_k,y_k,\phi_k),
    \qquad
    \bar B_k
    :=
    D_u F(\bar X_k,y_k,\phi_k).
\]
The stored window trace is
\begin{equation}
\label{eq:stored_window_trace}
    \widetilde Z_{a_t}^{L}=0,
    \qquad
    \widetilde Z_{k+1}^{L}
    =
    \bar A_k\widetilde Z_k^{L}
    +
    \bar B_k,
    \qquad
    k=a_t,\ldots,t-1 .
\end{equation}
Equivalently,
\[
    \widetilde Z_t^L
    =
    \sum_{j=a_t}^{t-1}
    \bar A_{t-1}\cdots \bar A_{j+1}\bar B_j\,,
\]
with the empty product equal to the identity.
If the policy is fixed over the window, \(\phi_{a_t}=\cdots=\phi_t\), then the
stored and refreshed recursions coincide. If the policy changes on the window, 
\(\widetilde Z_t^L\) is a mixed-policy sensitivity. It is not the derivative of
a single fixed-policy counterfactual path. This is the stale-credit effect.

\paragraph{\textbf{Trace-gradient signals.}}
At the terminal date of the window, define the refreshed projection and loss
derivative by
\[
    P_{t\mid t}^{\mathrm R}
    :=
    D\pi(X_{t\mid t}^{\mathrm R}),
    \qquad
    \ell_{\lambda,t\mid t}^{\mathrm R}
    :=
    \partial_\lambda\ell(y_t,\pi(X_{t\mid t}^{\mathrm R})).
\]
Define their stored counterparts by
\[
    \bar P_t:=D\pi(\bar X_t),
    \qquad
    \bar\ell_{\lambda,t}
    :=
    \partial_\lambda\ell(y_t,\pi(\bar X_t)).
\]
The refreshed and stored trace-gradient signals are
\begin{equation}
\label{eq:refreshed_stored_signals}
    h_t^{{\mathrm R},L}
    :=
    \left(P_{t\mid t}^{\mathrm R}Z_{t\mid t}^{\mathrm R,L}\right)^\top
    \ell_{\lambda,t\mid t}^{\mathrm R},
    \qquad
    \widetilde h_t^L
    :=
    \left(\bar P_t\widetilde Z_t^L\right)^\top
    \bar\ell_{\lambda,t}.
\end{equation}
The refreshed signal recomputes the active window under the current policy
value \(\phi_t\). The stored signal is the signal delivered by the online trace
that has been propagated under the historical policy sequence.

\begin{remark}[Measurability of window traces]
\label{rem:window_trace_measurability}
The preceding definitions are pathwise, but the same objects admit stochastic
versions on a finite horizon. 
Suppose the primitive measurability conditions used for the
trace recursions hold on the compact policy set \(\Phi_0\). 
Suppose the online policy sequence takes values in \(\Phi_0\) and is adapted at the dates at
which the policy is evaluated. For fixed \(L\), the finite recursions defining
\(\bar X_k\), \(X_{k\mid t}^{\mathrm R}\), \(\widetilde Z_k^L\),
\(Z_{k\mid t}^{\mathrm R,L}\), and the terminal signals
\(h_t^{{\mathrm R},L}\) and \(\widetilde h_t^L\) can then be chosen as
measurable random variables. 
In the expected statements below, the refreshed and
stored traces are understood in this sense.
\end{remark}

\subsection{A primitive staleness bound}
\label{subsec:primitive_staleness_bound}

We now give a primitive bound for the stale-credit term
\(h_t^{{\mathrm R},L}-\widetilde h_t^L\). The bound requires two forms of
control on the active window. First, the state recursion must be contractive in
the state variable. Second, the transition map, its Jacobians, the readout map,
and the marginal loss gradient must vary regularly when either the policy value
or the window state is changed.

\begin{assumption}[Window Lipschitz stability]
\label{ass:window_lipschitz}
Fix a compact set \(\Phi_0\subset\operatorname{int}(\Phi)\) and a trace length
\(L\geq1\). For every date \(t\) and every policy sequence
\(\phi_1,\ldots,\phi_t\in\Phi_0\), the following bounds hold on a set containing
the online window states \(\bar X_k\) and the refreshed window states
\(X_{k\mid t}^{\mathrm R}\), for the realised observations in the active
window. There exist constants
\[
    \rho_{\mathrm{win}}\in(0,1),
    \qquad
    C_B^{\mathrm{win}},C_P^{\mathrm{win}},C_\ell^{\mathrm{win}}<\infty,
    \qquad
    L_F,L_A,L_B,L_P,L_\ell<\infty,
\]
such that, for all relevant \(x,x'\), all \(u,u'\in\Phi_0\), and all realised
observations \(y\) in the window,
\begin{equation}
\label{eq:window_state_policy_lipschitz}
    \|F(x,y,u)-F(x',y,u)\|
    \leq
    \rho_{\mathrm{win}}\|x-x'\|,
    \qquad
    \|F(x,y,u)-F(x,y,u')\|
    \leq
    L_F\|u-u'\|.
\end{equation}
The Jacobians satisfy
\begin{equation}
\label{eq:window_jacobian_bounds}
    \|D_xF(x,y,u)\|\leq\rho_{\mathrm{win}},
    \qquad
    \|D_u F(x,y,u)\|\leq C_B^{\mathrm{win}},
\end{equation}
and
\begin{equation}
\label{eq:window_jacobian_lipschitz}
\begin{aligned}
    \|D_xF(x,y,u)-D_xF(x',y,u')\|
    &\leq
    L_A\{\|x-x'\|+\|u-u'\|\}, \\
    \|D_u F(x,y,u)-D_u F(x',y,u')\|
    &\leq
    L_B\{\|x-x'\|+\|u-u'\|\}.
\end{aligned}
\end{equation}
Finally, the readout and marginal loss gradient satisfy
\begin{equation}
\label{eq:window_readout_loss_bounds}
    \|D\pi(x)\|\leq C_P^{\mathrm{win}},
    \qquad
    \|\partial_\lambda\ell(y,\pi(x))\|
    \leq
    C_\ell^{\mathrm{win}},
\end{equation}
and
\begin{equation}
\label{eq:window_readout_loss_lipschitz}
\begin{aligned}
    \|D\pi(x)-D\pi(x')\|
    &\leq
    L_P\|x-x'\|, \\
    \|\partial_\lambda\ell(y,\pi(x))
      -\partial_\lambda\ell(y,\pi(x'))\|
    &\leq
    L_\ell\|x-x'\|.
\end{aligned}
\end{equation}
\end{assumption}

Assumption~\ref{ass:window_lipschitz} is local to the realised window. The bound
is imposed only on the region visited by the online path \((\bar X_k)\) and the
refreshed path \((X_{k\mid t}^{\mathrm R})\). The window contraction rate
\(\rho_{\mathrm{win}}\) is the restriction of the trace-stability rate
\(\rho_{\mathrm{tr}}\) of Assumption~\ref{ass:trace_stability} to the active
window; we keep a separate symbol only because the bound here is imposed on the
realised window rather than uniformly, and the stored-trace regret of
Theorem~\ref{thm:stored_trace_regret} reads with
\(\rho_{\mathrm{win}}=\rho_{\mathrm{tr}}\) whenever both hold. 

The first inequalities in 
\eqref{eq:window_state_policy_lipschitz} and
\eqref{eq:window_jacobian_bounds} control how quickly state and trace
discrepancies are forgotten inside the window. 
The inequality in 
\eqref{eq:window_state_policy_lipschitz} controls the direct effect of replacing
a historical policy value by the current policy value. 
The Lipschitz bounds in
\eqref{eq:window_jacobian_lipschitz} control how the linearised recursion changes
when either the state or the policy changes. 
The terminal bounds
\eqref{eq:window_readout_loss_bounds}--\eqref{eq:window_readout_loss_lipschitz}
control how discrepancies in the terminal window state affect the projected trace and the marginal loss gradient. 

In score-driven applications, such bounds can be enforced by compact policy restrictions, bounded score scaling, and gain links that keep the recursion inside a stable region.
As with Assumption~\ref{ass:trace_stability}, the almost-sure Jacobian bound
\eqref{eq:window_jacobian_bounds} can fail for scores with unbounded support. In
the Poisson count design the window Jacobian
\(D_xF=\beta-\alpha_t y_t e^{-f_t}\) is unbounded. The bound therefore holds for
the Gaussian location filter, where \(D_xF=1-\alpha\) is deterministic, but not
for the count filter. The moment-Lyapunov weakening and the by-construction
remedy are the subject of Section~\ref{sec:quasi_traces}.

For \(r=1,\ldots,L\), define the recent policy movement at lag \(r\) by
\[
    \Delta_{t,r}
    :=
    \begin{cases}
    \|\phi_t-\phi_{t-r}\|,
    & 1\leq r\leq t-a_t,\\
    0,
    & r>t-a_t.
    \end{cases}
\]
Thus \(\Delta_{t,r}\) records only policy changes that fall inside the active window. We decompose the staleness accumulated over that window into a direct component and a propagated component:
\begin{equation}
\label{eq:staleness_direct_propagated}
    \mathcal D_{t,L}
    :=
    \sum_{r=1}^{L}
    \rho_{\mathrm{win}}^{\,r-1}\Delta_{t,r},
    \qquad
    \mathcal M_{t,L}
    :=
    L_F
    \sum_{r=2}^{L}
    (r-1)\rho_{\mathrm{win}}^{\,r-2}\Delta_{t,r},
\end{equation}
with the convention that the second sum is zero when \(L=1\). The resulting staleness envelope is
\begin{equation}
\label{eq:staleness_envelope}
    \mathcal S_{t,L}
    :=
    \mathcal D_{t,L}+\mathcal M_{t,L}.
\end{equation}

The term \(\mathcal D_{t,L}\) measures direct policy mismatch inside the
linearised recursion. In the refreshed trace, Jacobians and forcing terms are
evaluated at the current policy value \(\phi_t\). In the stored trace, the same
objects are evaluated at historical policy values \(\phi_{t-r}\). The term
\(\mathcal M_{t,L}\) measures the induced state mismatch. Historical policy
values move the intermediate window states, and those state discrepancies then
affect later Jacobians and forcing terms. The powers of
\(\rho_{\mathrm{win}}\) come from contraction inside the observation-driven
recursion. In particular, \(\mathcal S_{t,L}=0\) whenever the policy is constant
on the active window.

\begin{lemma}[Refreshed-online window path discrepancy]
\label{lem:window_path_discrepancy}
Suppose Assumption~\ref{ass:window_lipschitz} holds. Then, for every
\(k=a_t,\ldots,t\),
\begin{equation}
\label{eq:window_path_discrepancy}
    \|X_{k\mid t}^{\mathrm R}-\bar X_k\|
    \leq
    L_F
    \sum_{\ell=a_t}^{k-1}
    \rho_{\mathrm{win}}^{\,k-1-\ell}
    \|\phi_t-\phi_\ell\|,
\end{equation}
with the empty sum equal to zero.
\end{lemma}

The proof is given in Appendix~\ref{app:stale_trace_proofs}.
Lemma \ref{lem:window_path_discrepancy} bounds the distance between the refreshed window path and the online path. The bound is a geometrically weighted sum of policy movements inside the active window. Recent policy movements matter most, and older movements are discounted by the window contraction rate \(\rho_{\mathrm{win}}\). 

The next theorem propagates the path discrepancy through the trace recursion. It bounds the stored-trace error by recent policy movement times a stability constant.

\begin{theorem}[Stored-trace staleness]
\label{thm:stored_trace_staleness}
Suppose Assumption~\ref{ass:window_lipschitz} holds. Define
\[
    C_{\mathrm{Z}}
    :=
    L_B+
    \frac{L_A C_B^{\mathrm{win}}}{1-\rho_{\mathrm{win}}}.
\]
Then
\begin{equation}
\label{eq:stored_trace_staleness_bound}
    \|Z_{t\mid t}^{\mathrm R,L}-\widetilde Z_t^L\|
    \leq
    C_{\mathrm{Z}}\mathcal S_{t,L}.
\end{equation}
\end{theorem}

The proof is given in Appendix~\ref{app:stale_trace_proofs}.
Theorem~\ref{thm:stored_trace_staleness}
propagates the window path discrepancy through the trace recursion. The bound shows that the stale-credit error at the trace level is controlled by two quantities. The first quantity is the stability constant \(C_{\mathrm Z}\), which depends on the Lipschitz behaviour of the linearised recursion. The second quantity is the movement envelope \(\mathcal S_{t,L}\), which records how much the policy has moved inside the active window.

If the policy is constant on the active window, then \(\mathcal S_{t,L}=0\), and the stored and refreshed traces coincide. If the policy moves on the active window, the stale-credit error is determined jointly by recent policy movement and filter memory. When \(\rho_{\mathrm{win}}\) is close to one, the same policy movement remains visible for longer.

\begin{corollary}[Trace-gradient staleness]
\label{cor:trace_gradient_staleness}
Suppose Assumption~\ref{ass:window_lipschitz} holds. Define
\[
    M_Z
    :=
    \frac{C_B^{\mathrm{win}}}{1-\rho_{\mathrm{win}}},
    \qquad
    C_{\mathrm{Z}}
    :=
    L_B+\frac{L_A C_B^{\mathrm{win}}}{1-\rho_{\mathrm{win}}},
\]
and
\[
    C_{\mathrm{stale}}
    :=
    C_P^{\mathrm{win}}C_\ell^{\mathrm{win}}C_{\mathrm{Z}}
    +
    M_ZL_F
    \big(
        C_\ell^{\mathrm{win}}L_P
        +
        C_P^{\mathrm{win}}L_\ell
    \big).
\]
Then
\begin{equation}
\label{eq:trace_gradient_staleness_bound}
    \|h_t^{{\mathrm R},L}-\widetilde h_t^L\|
    \leq
    C_{\mathrm{stale}}\mathcal S_{t,L}.
\end{equation}
\end{corollary}

The proof is in Appendix~\ref{app:stale_trace_proofs}. Corollary~\ref{cor:trace_gradient_staleness} converts trace-level staleness into signal-level staleness. The first term in \(C_{\mathrm{stale}}\) comes from the direct trace discrepancy
\[
Z_{t\mid t}^{\mathrm R,L}-\widetilde Z_t^L,
\]
which is controlled by Theorem~\ref{thm:stored_trace_staleness}. The second term comes from evaluating the readout Jacobian \(D\pi\) and the marginal loss gradient \(\partial_\lambda\ell\) at the online terminal state \(\bar X_t\), rather than at the refreshed terminal state \(X_{t\mid t}^{\mathrm R}\). Thus the same policy-movement envelope \(\mathcal S_{t,L}\) controls the implementable gradient signal.

\begin{corollary}[Slow policy movement]
\label{cor:slow_policy_movement}
Suppose Assumption~\ref{ass:window_lipschitz} holds and, on the active window,
\[
    \|\phi_{k+1}-\phi_k\|\leq\Gamma,
    \qquad
    k=a_t,\ldots,t-1 .
\]
Then
\begin{equation}
\label{eq:slow_policy_staleness}
    \|h_t^{{\mathrm R},L}-\widetilde h_t^L\|
    \leq
    C_{\mathrm{stale}}\Gamma
    \left\{
        \frac{1}{(1-\rho_{\mathrm{win}})^2}
        +
        \frac{2L_F}{(1-\rho_{\mathrm{win}})^3}
    \right\}.
\end{equation}
\end{corollary}

The proof is in Appendix~\ref{app:stale_trace_proofs}. Corollary~\ref{cor:slow_policy_movement} gives a simple sufficient condition for small stale-credit error. If each policy update is small, then every lagged movement \(\Delta_{t,r}\) is controlled by the step-size envelope \(\Gamma\). The factors \((1-\rho_{\mathrm{win}})^{-2}\) and \((1-\rho_{\mathrm{win}})^{-3}\) show why persistent filters are demanding. When \(\rho_{\mathrm{win}}\) is close to one, even small policy movements remain visible for many periods. Slow filters therefore require either smaller policy steps or more frequent refreshes.

\begin{remark}[Expected staleness]
\label{rem:expected_staleness}
The staleness bounds are pathwise, so they average directly. If the window
signals use the measurable versions of
Remark~\ref{rem:window_trace_measurability},
Assumption~\ref{ass:window_lipschitz} holds almost surely with deterministic
constants, and \(\mathsf E_0[\mathcal S_{t,L}]<\infty\), then
\eqref{eq:trace_gradient_staleness_bound} holds in conditional expectation,
\(\mathsf E_0\|h_t^{{\mathrm R},L}-\widetilde h_t^L\|
\leq C_{\mathrm{stale}}\,\mathsf E_0[\mathcal S_{t,L}]\).
If the slow-movement bound \(|\phi_{k+1}-\phi_k|\leq\Gamma\) holds almost surely, then the deterministic bound \eqref{eq:slow_policy_staleness} also holds in expectation with the same constants.
\end{remark}

\subsection{Regret with stored traces}
\label{subsec:regret_with_stored_traces}

The preceding results bound the discrepancy between a refreshed window signal and a stored window signal. We now record how such a discrepancy enters the regret calculation. The statement is deliberately abstract. Different implementations may refresh from a maintained current-policy path, from the online window state, or only at selected dates. All these cases enter the same regret bound through a bound on the stored-signal error.

\begin{theorem}[Stored-trace regret with staleness error]
\label{thm:stored_trace_regret}
Suppose Assumptions~\ref{ass:trace_stability} and
\ref{ass:convex_policy_losses} hold. Fix \(L\geq1\). Let
\(\phi_1\in\Phi_0\), let \(\mu>0\) be a step size, and update the policy by
projected descent on the stored signal:
\[
    \phi_{t+1}
    =
    \operatorname{Proj}_{\Phi_0}
    \{\phi_t-\mu\,\widetilde h_t^L\},
    \qquad
    t=1,\ldots,T.
\]
Assume that, for some finite \(\widetilde G\),
\[
    \|\widetilde h_t^L\|\leq \widetilde G,
    \qquad
    t=1,\ldots,T,
\]
and suppose that the stored signal satisfies
\[
    \|\widehat\nabla_\phi^{\,L}\ell_t(\phi_t)-\widetilde h_t^L\|
    \leq
    \delta_t^{\mathrm{stale}},
    \qquad
    t=1,\ldots,T.
\]
Then, for every fixed comparator \(\phi^\star\in\Phi_0\),
\begin{equation}
\label{eq:stored_trace_regret_bound}
    \sum_{t=1}^{T}
    \{\ell_t(\phi_t)-\ell_t(\phi^\star)\}
    \leq
    \frac{D_\Phi^2}{2\mu}
    +
    \frac{\mu T\widetilde G^2}{2}
    +
    D_\Phi T\varepsilon_L
    +
    D_\Phi\sum_{t=1}^{T}\delta_t^{\mathrm{stale}}.
\end{equation}
\end{theorem}

The proof is given in Appendix~\ref{app:stale_trace_proofs}.
Theorem~\ref{thm:stored_trace_regret} is the stored-trace analogue of
Theorem~\ref{thm:truncated_trace_regret}. 
The first two terms are the usual projected-gradient terms, now written with the stored-signal bound \(\widetilde G\). The third term, \(D_\Phi T\varepsilon_L\), is the finite-memory cost already present for current-policy traces. The fourth term, \(D_\Phi\sum_{t=1}^{T}\delta_t^{\mathrm{stale}}\), is the cumulative cost of using the stored signal instead of the finite-memory current-policy signal.

The error \(\delta_t^{\mathrm{stale}}\) is defined relative to the current-policy truncated signal \(\widehat\nabla_\phi^{,L}\ell_t(\phi_t)\). Therefore, in the decomposition \eqref{eq:total_stale_decomposition}, this error contains the window-start gap and the stale-credit gap. The primitive bound \(\delta_t^{\mathrm{stale}}=C_{\mathrm{stale}}\mathcal S_{t,L}\) from Corollary~\ref{cor:trace_gradient_staleness} controls the stale-credit gap \(h_t^{\mathrm R,L}-\widetilde h_t^L\). This primitive bound is the full stored-signal error only when the current-policy state is maintained, so that the window-start gap vanishes and \(\widehat\nabla_\phi^{,L}\ell_t(\phi_t)=h_t^{\mathrm R,L}\). Otherwise, the window-start error in \eqref{eq:total_stale_decomposition} must be added.

\begin{remark}[Expected stored-trace regret]
\label{rem:expected_stored_trace_regret}
The bound is again pathwise. Under
Assumption~\ref{ass:measurable_trace_versions} on \(\Phi_0\), with the stored
signal evaluated through the measurable versions of
Remark~\ref{rem:window_trace_measurability}, and with the assumptions of
Theorem~\ref{thm:stored_trace_regret} holding almost surely with deterministic
constants and integrable summands, the bound
\eqref{eq:stored_trace_regret_bound} holds in conditional expectation
\(\mathsf E_0\), with the staleness term replaced by
\(D_\Phi\sum_t\mathsf E_0[\delta_t^{\mathrm{stale}}]\).
\end{remark}

\subsection{Refreshed and lazy-refreshed traces}
\label{subsec:refreshed_lazy_traces}

The analysis suggests three implementations. A stored trace is the cheapest option, at \(O(1)\) work per date. It updates \(\widetilde Z_t^L\) along the online path. The stored trace is therefore easy to maintain, but it is biased relative to the finite-memory current-policy signal. The size of this bias is controlled by the staleness envelope \(\mathcal S_{t,L}\), and the regret bound carries the corresponding cumulative stale-credit term.

A refreshed trace is the policy-consistent benchmark. It recomputes the window trace \eqref{eq:refreshed_window_trace} under the current policy value \(\phi_t\). The within-window stale-credit term is therefore removed by construction. The cost is computational: a full refresh costs (O(L)) per refresh. The algorithm must store the active window, restart from the chosen window state, and recompute the Jacobians and forcing terms on that window.

A lazy-refreshed trace is the intermediate option. The algorithm uses the stored trace while the policy-movement envelope remains small, and refreshes only when the staleness bound indicates that the stored trace is no longer reliable. For example, the algorithm may refresh whenever
\begin{equation}
\label{eq:lazy_refresh_rule}
    C_{\mathrm{stale}}\mathcal S_{t,L}>\kappa_{\mathrm{stale}},
\end{equation}
for a chosen tolerance \(\kappa_{\mathrm{stale}}>0\). This gives the implemented signal
\begin{equation}
\label{eq:lazy_signal}
    h_t^{\mathrm{lazy},L}
    =
    \begin{cases}
        h_t^{{\mathrm R},L}, & C_{\mathrm{stale}}\mathcal S_{t,L}>\kappa_{\mathrm{stale}},\\[0.2em]
        \widetilde h_t^L, & C_{\mathrm{stale}}\mathcal S_{t,L}\leq\kappa_{\mathrm{stale}}.
    \end{cases}
\end{equation}
If the implementation guarantees
\(C_{\mathrm{stale}}\mathcal S_{t,L}\leq\kappa_{\mathrm{stale}}\) whenever a stored trace is
used, then the stale-credit contribution in
Theorem~\ref{thm:stored_trace_regret} is bounded by \(D_\Phi T\kappa_{\mathrm{stale}}\), apart
from any separate window-start error.

Refreshed traces are not a trick. They are the policy-consistent objects against which stored traces are measured. Stored traces are justified when the policy moves slowly relative to filter memory. Lazy refresh uses the staleness envelope \(\mathcal S_{t,L}\) as a diagnostic for deciding when a new computation is worth the cost.
All three implementations keep the transport mechanism fixed: credit is transported through the realised Jacobians, as in the finite-memory analysis. The transport mechanism itself is the fourth gap, \(\mathcal E^{\mathrm{curv}}\), and the
paper's sharpest result. Section~\ref{sec:quasi_traces} examines it. The
controlled simulations of Section~\ref{sec:numerical} quantify the
stored-versus-refreshed compromise.

\section{Implementable credit III: curvature and quasi-traces}
\label{sec:quasi_traces}

Sections~\ref{sec:trace_regret} and~\ref{sec:stale_traces} closed the finite-memory and stale-credit gaps.
Both sections took trace transport as given. The trace was propagated through the realised Jacobians
\(
A_t^\phi=D_xF(X_t^\phi,y_t,\phi)
\), 
and these Jacobians were treated as stable inputs. This section closes the fourth and last gap by studying the transport mechanism itself.
In a nonlinear filter, the realised Jacobian depends on the observation. Old credit is therefore carried forward through products of random matrices. This creates two problems. First, the almost-sure product bounds used in the previous sections can fail when the score has unbounded support. Second, even when these bounds hold, realised Jacobian products can inject observation noise into the learning signal, and this noise increases with memory. The gap studied in this section is the curvature gap \(\mathcal E^{\mathrm{curv}}\). It is the price of using realised transport, and it is the last term in the organising identity~\eqref{eq:four_gaps}.

Both problems have the same source: transport is computed from the realised observation. The remedy is to transport credit through a predictable approximation of the Jacobian, while keeping the realised score as the forcing term. We call the resulting object a \emph{quasi-trace}. The name follows quasi-likelihood methods, where an exact derivative is replaced by a more stable surrogate while the estimating signal itself is kept unchanged.

\subsection{Definition and examples}
\label{subsec:quasi_definition}

The quasi-trace replaces the realised transport matrix by a predictable
matrix, while keeping the realised forcing term unchanged. 
The next definition makes this precise.

\begin{definition}[Predictable-curvature quasi-trace]
\label{def:quasi_trace}
Let \((\widehat A_t)_{t\geq1}\) be a sequence of
\(\mathbb R^{r\times r}\)-valued, \(\mathcal F_{t-1}\)-measurable random
matrices. The associated quasi-trace and quasi-trace signal are
\begin{equation}
\label{eq:quasi_trace_recursion}
    Z^{\mathrm Q}_{t+1}
    =
    \widehat A_t Z^{\mathrm Q}_t + B_t^\phi,
    \qquad
    Z^{\mathrm Q}_1=0,
    \qquad
    h^{\mathrm Q}_t
    =
    \big(P_t^\phi Z^{\mathrm Q}_t\big)^\top \ell_{\lambda,t}^\phi .
\end{equation}
The leading choice is the expected-curvature, or Fisher, transport
\begin{equation}
\label{eq:fisher_transport}
    \widehat A_t
    =
    \int_{\mathcal Y} D_xF(X_t^\phi,y,\phi)\,
    p(y\mid \lambda_t^\phi)\,\nu(\mathrm dy),
\end{equation}
whenever the integral is finite. 
This matrix is the conditional expectation of the realised Jacobian under the working predictive density. 
For score-driven filters, \(\widehat A_t\) is the analogue of the expected information in Fisher scoring. 
We therefore call \(\widehat A_t\) Fisher transport. 
For \(w\in[0,1]\), the interpolated transport
\(\widehat A^{(w)}_t=(1-w)\widehat A_t+wA_t^\phi\) connects the Fisher
transport \((w=0)\) to the exact trace \((w=1)\); we write \(Z^{(w)}_t\) for the
trace it drives, with \(Z^{(0)}_t=Z^{\mathrm Q}_t\) and \(Z^{(1)}_t=Z_t^\phi\). The curvature noise is the
difference between the realised and predictable transport, written
\(\xi_t=A_t^\phi-\widehat A_t\). The curvature gap is the resulting error in the
trace itself, written \(D_t=Z^{\mathrm Q}_t-Z_t^\phi\).
\end{definition}

\begin{remark}[Interpretation under misspecification]
Under misspecification, the trace is not the derivative of a structural latent truth.
The trace is the derivative of the working filter's predictive loss along the realised
observation path. The quasi-trace replaces realised transport by expected transport
under the working model. 
Its bias therefore reflects the discrepancy between working
expected curvature and true conditional curvature.
\end{remark}

Three properties hold by construction. First, the quasi-trace does not change the
filter. 
The state path, the predictive states, and the realised losses are
those of the original filter. 
Only the derivative process carried alongside
the filter is modified. Second, the forcing term \(B_t^\phi\) is kept exact, so the
realised score enters the signal unchanged, and only the transport of old
credit is approximated. Third, the Fisher transport \eqref{eq:fisher_transport}
is computable, because \(\widehat A_t\) uses only the working density at
the current predictive state.

The construction is explicit in the examples of
Section~\ref{subsec:trace_examples}. In the Gaussian-location filter
\(A_t^\alpha=1-\alpha\) is deterministic. 
Hence \(\xi_t\equiv0\) and the quasi-trace coincides with the exact trace. The construction is degenerate exactly when the score is linear. In the Gaussian volatility filter,
\(A_t^\phi=\beta-\alpha(\phi)(1+\psi_t^\phi)\), the working density gives
\(\widehat A_t=\beta-\alpha(\phi)\), and \(\xi_t=-\alpha(\phi)\psi_t^\phi\). In the Poisson count filter with exposure \(E\),
the realised Jacobian is \(A_t=\beta-\alpha_t y_t/(Ee^{f_t})\) and the Fisher
transport is \(\widehat A_t=\beta-\alpha_t\). 
The curvature noise is therefore 
\(\xi_t=-\alpha_t u_t\), with \(u_t=y_t/(Ee^{f_t})-1\), and the noise \(\xi_t\) is the score noise scaled by the realised gain. In each case the quasi-trace is
obtained from the exact trace by deleting the observation from the transport
coefficient.

\subsection{Stability by construction}
\label{subsec:quasi_stability}

The first benefit of the predictable transport is stability. 
The finite-memory theory in Section~\ref{sec:stale_traces} required pathwise control of products of realised Jacobians. 
That requirement can fail when the score has unbounded support.
The quasi-trace avoids this difficulty by imposing contraction directly on the predictable transport. 

\begin{assumption}[Quasi-transport contraction]
\label{ass:quasi_contraction}
There exists \(\widehat\rho\in(0,1)\) such that
\(\|\widehat A_t\|\leq\widehat\rho\) almost surely for all \(t\) and all
\(\phi\in\Phi_0\).
\end{assumption}

Assumption\ref {ass:quasi_contraction} constrains the predictable transport, not the realised observation.
This assumption is therefore verifiable from the policy parametrisation and the working predictive model. In the volatility and count examples, Fisher transport takes the form \(\widehat A_t=\beta-\alpha_t\) with \(\beta<1\) and
\(\alpha_t\in[\underline a,\overline a]\). 
Hence, one may take \(\widehat\rho=\max(|\beta-\underline a|,|\beta-\overline a|)\), and the contraction condition holds whenever this quantity is strictly smaller than one. 
A bounded gain link helps, but does not guarantee the contraction condition. The predictable transport \(\|\widehat A_t\|\) also depends on \(\beta\) and on the expected curvature. 
The condition can fail even under a bounded link; for instance for a
near-integrated filter (\(\beta\to1\)) or an expanding predictable transport.
An unbounded gain link, such as a linear link with no clipping, can violate the condition outright.

The next proposition states two consequences needed later. First, a predictable transport gives a deterministic geometric bound on transport products. Second, the quasi-trace has moments whenever the forcing terms have moments. 

\begin{proposition}[Stability by construction]
\label{prop:quasi_stability}
Let \(\widehat\Pi_{t,j}=\widehat A_{t-1}\cdots\widehat A_{j+1}\), with the
empty product equal to \(I_r\). Under
Assumption~\ref{ass:quasi_contraction}, almost surely
\begin{equation}
\label{eq:quasi_product_bound}
    \|\widehat\Pi_{t,j}\|
    \leq
    \widehat\rho^{\,t-j-1},
    \qquad
    1\leq j<t,
\end{equation}
and for every \(p\geq1\),
\begin{equation}
\label{eq:quasi_moment_bound}
    \sup_{t\geq1}
    \big(\mathsf E\|Z^{\mathrm Q}_t\|^p\big)^{1/p}
    \leq
    \frac{1}{1-\widehat\rho}
    \sup_{j\geq1}
    \big(\mathsf E\|B_j^\phi\|^p\big)^{1/p}.
\end{equation}
\end{proposition}

The proof is given in Appendix~\ref{app:quasi_trace_proofs}. The result is
elementary, but it changes the nature of the stability requirement. For the
exact trace, the geometric product bound
\eqref{eq:state_transition_norm_geometric_bound} concerns products of realised
Jacobians. When the score has unbounded support, as in the Poisson count design,
no deterministic constants satisfy this bound pathwise. The honest conditions are
then Lyapunov conditions on random matrix products, \(\mathsf E\log\|A_t\|<0\)
\cite{bougerol1993kalman}. Moment bounds on \(Z_t^\phi\) require the
corresponding moment-Lyapunov conditions. These are the conditions used in the
invertibility theory of score-driven filters
\cite{straumann2006qmle,wintenberger2013continuous,blasques2022maximum}. 

For
the quasi-trace, the product bound is deterministic. The moment bound
\eqref{eq:quasi_moment_bound} needs only marginal moments of the score
forcing. The quasi-trace therefore replaces a moment-Lyapunov condition on
Jacobian products by a marginal moment condition on the score. The whole
truncation theory of Section~\ref{sec:trace_regret} therefore applies to the
quasi-trace with \(C_\Pi^{\mathrm{tr}}=1\) and
\(\rho_{\mathrm{tr}}=\widehat\rho\), by construction.

\subsection{The curvature gap}
\label{subsec:curvature_gap}

The stabilised transport has a cost. The quasi-trace is stable by construction, but it is no longer the pathwise derivative of the filtered path. This section identifies the resulting error, bounds it, and separates the part that is bias from the part that is variance.

\begin{proposition}[Curvature-gap recursion and bounds]
\label{prop:curvature_gap}
The curvature gap \(D_t=Z^{\mathrm Q}_t-Z_t^\phi\) satisfies
\begin{equation}
\label{eq:curvature_gap_recursion}
    D_{t+1}
    =
    \widehat A_t D_t-\xi_t Z_t^\phi,
    \qquad
    D_1=0,
    \qquad
    D_t
    =
    -\sum_{j=1}^{t-1}\widehat\Pi_{t,j}\,\xi_j Z_j^\phi .
\end{equation}
Under Assumption~\ref{ass:quasi_contraction}, pathwise
\(\|D_t\|\leq(1-\widehat\rho)^{-1}\max_{1\leq j<t}\|\xi_jZ_j^\phi\|\), and if
\(\sigma_{\xi Z}^2:=\sup_j\mathsf E\|\xi_jZ_j^\phi\|^2<\infty\), then
\begin{equation}
\label{eq:curvature_gap_l2}
    \sup_{t\geq1}\big(\mathsf E\|D_t\|^2\big)^{1/2}
    \leq
    \frac{\sigma_{\xi Z}}{1-\widehat\rho}.
\end{equation}
\end{proposition}

The proof is given in Appendix~\ref{app:quasi_trace_proofs}. 
The recursion
\eqref{eq:curvature_gap_recursion} is the perturbed contraction recursion of
the staleness analysis in Section~\ref{sec:stale_traces}, with the
policy-movement forcing replaced by the curvature-noise forcing
\(\xi_tZ_t^\phi\). The curvature gap is therefore a fourth approximation
layer, parallel to truncation, window start, and staleness. 
The structure of the forcing decides what
the gap costs. Under the true law, split the curvature noise into a predictable
part and a martingale part. The predictable part \(m_t\) is its conditional
mean; the martingale part \(e_t\) is the conditionally centred remainder:
\[
    \xi_t=m_t+e_t,
    \qquad
    m_t=\mathsf E_{t-1}[\xi_t],
    \qquad
    \mathsf E_{t-1}[e_t]=0 .
\]
The martingale part contributes variance. The predictable part contributes bias. The predictable component \(m_t\) is the difference between the expected Jacobian under the true conditional law and the expected Jacobian under the working predictive density. Hence \(m_t\) is a tracking-error term. 

In the Poisson count filter, write \(x_t\) for
the true latent log-intensity, so that \(\mathsf E_{t-1}[y_t]=E\mathrm e^{x_t}\),
and specialise to unit exposure \(E=1\) as in the count illustration of
Section~\ref{sec:trace_regret}. The predictable part is then
\(m_t=-\alpha_t\{\exp(x_t-f_t)-1\}\), first order in the tracking error
\(x_t-f_t\) and zero at correct tracking. The conditional
variance of the martingale part is \(\alpha_t^2\exp(x_t-2f_t)\), which falls as
the intensity grows. 
Thus the bias of the quasi-trace reflects tracking quality, while the variance reflects observation noise. The next result shows that, When the predictable transport matches conditional curvature, the curvature gap has no mean bias.

\begin{proposition}[Mean preservation under curvature matching]
\label{prop:mean_preservation}
Suppose the transport is deterministic,
\(\widehat A_t=\bar A_t\) with \(\|\bar A_t\|\leq\widehat\rho<1\), and the
curvature-matching condition \(m_t=\mathsf E_{t-1}[A_t^\phi]-\bar A_t=0\) holds
almost surely for all \(t\). If \(\mathsf E\|\xi_tZ_t^\phi\|<\infty\) for all
\(t\), then \(\mathsf E[D_t]=0\), that is
\(\mathsf E[Z^{\mathrm Q}_t]=\mathsf E[Z_t^\phi]\) for all \(t\).
\end{proposition}

The proof is given in Appendix~\ref{app:quasi_trace_proofs}. Deterministic
transport covers constant-gain policies and any implementations that freeze
the transport over the active window. The curvature matching condition \(m_t=0\) holds when the working density matches the conditional moment in
the realised Jacobian. At correct tracking, the quasi-trace therefore preserves the mean of the exact trace.
For state-dependent predictable transports the products
\(\widehat\Pi_{t,j}\) involve information after date \(j\). Exact mean
preservation then fails by a covariance between future transports and current
curvature noise. This covariance is bounded through
\eqref{eq:curvature_gap_l2}. Under misspecification the bias is driven by
\(\mathsf E[m_jZ_j^\phi]\), first order in the tracking error.

\subsection{Variance dominance and the stability threshold}
\label{subsec:variance_dominance}

We now reach the paper's central quantitative result. The exact trace is the
correct benchmark, but the previous subsections showed it is a fragile signal.
In a benchmark where every quantity is in closed form, we locate the exact
threshold past which it becomes unusable, and show the quasi-trace never crosses
it. The benchmark removes persistent latent movement, so the directional signal
is zero and only the curvature-noise mechanism remains.

\begin{assumption}[Scalar independent-score benchmark]
\label{ass:benchmark}
The scalar arrays satisfy \(A_j=a+c\,u_j\), \(B_j=b\,u_j\),
\(\widehat A_j=a\), where \((u_j)_{j\geq1}\) are independent with
\(\mathsf E u_j=0\), \(\mathsf E u_j^2=\sigma^2\in(0,\infty)\), and
\(a\in(-1,1)\), \(b\neq0\), \(c\in\mathbb R\) are constants.
\end{assumption}

Assumption~\ref{ass:benchmark} is the constant-gain version of the volatility
and count examples at correct tracking. 
The variable \(u_j\) is the scaled score, with
\(a=\beta-\alpha\) and \(c=-\alpha\). 
In the Poisson exposure model
\(\sigma^2=1/\chi\), with effective exposure \(\chi=Ee^{x}\). Independence is
a benchmark simplification of the martingale-difference property. The
benchmark is a modelling device, not a maintained hypothesis: it isolates the
variance mechanism and is not meant to be checked on data.

The theorem states the three properties that make the quasi-trace useful in this benchmark. The exact trace and the quasi-trace have the same mean. The quasi-trace has weakly lower variance at every horizon. The exact trace crosses an explicit second-moment threshold, while the quasi-trace remains stable.

\begin{theorem}[Unbiasedness, variance dominance, and threshold]
\label{thm:variance_dominance}
Under Assumption~\ref{ass:benchmark}, set
\(\rho_2:=\mathsf E[A_j^2]=a^2+c^2\sigma^2\), the second moment of the realised
transport (a moment-Lyapunov coefficient, not a contraction rate like
\(\rho_{\mathrm{tr}}\) or \(\widehat\rho\)). Then:
\begin{enumerate}[leftmargin=2em,label=(\roman*)]
\item \(\mathsf E[Z_t^\phi]=\mathsf E[Z^{\mathrm Q}_t]=0\) for all \(t\);
\item \(\displaystyle\Var(Z^{\mathrm Q}_t)
      =b^2\sigma^2\,\frac{1-a^{2(t-1)}}{1-a^2}\);
\item \(\displaystyle\Var(Z_t^\phi)
      =b^2\sigma^2\,\frac{1-\rho_2^{\,t-1}}{1-\rho_2}\),
      with the value \(b^2\sigma^2(t-1)\) at \(\rho_2=1\);
\item \(\Var(Z_t^\phi)\geq\Var(Z^{\mathrm Q}_t)\) for all \(t\), strictly for
      \(t\geq3\) when \(c^2\sigma^2>0\) (the two variances coincide at
      \(t\leq2\)); the lag-\(k\) credit variance is
      amplified by \((\rho_2/a^2)^k=(1+c^2\sigma^2/a^2)^k\) relative to the
      quasi-trace;
\item if \(\rho_2\geq1\) then \(\Var(Z_t^\phi)\to\infty\) as \(t\to\infty\),
      while \(\sup_t\Var(Z^{\mathrm Q}_t)\leq b^2\sigma^2/(1-a^2)<\infty\);
\item \(\Var(Z^{(w)}_t)\) is nondecreasing in the interpolation weight
      \(w\in[0,1]\).
\end{enumerate}
\end{theorem}

The proof is given in Appendix~\ref{app:quasi_trace_proofs}. Part~(iv) is the
core statement. The exact trace carries a per-lag variance amplification that
grows geometrically in the credit depth \(k\). Deep credit is therefore
exponentially more fragile to curvature noise than shallow credit. Part~(v) is
the stability threshold in its sharpest form. The exact-trace variance is
finite for all horizons only if \(\rho_2<1\). At \(\rho_2=1\) it grows
linearly in \(t\) and then diverges. The quasi-trace variance stays bounded by
\(b^2\sigma^2/(1-a^2)\) regardless. The next corollary expresses the threshold in
the units of the count application.

\begin{corollary}[Poisson exposure threshold]
\label{cor:poisson_threshold}
In the count benchmark with \(a=\beta-\alpha\), \(c=-\alpha\),
\(\sigma^2=1/\chi\),
\begin{equation}
\label{eq:poisson_threshold}
    \rho_2=(\beta-\alpha)^2+\frac{\alpha^2}{\chi},
    \qquad\text{so}\qquad
    \Var(Z_t^\phi)\ \text{diverges as }t\to\infty
    \iff
    \chi\leq\chi^\star:=\frac{\alpha^2}{1-(\beta-\alpha)^2},
\end{equation}
and for \(\chi>\chi^\star\) the lag-\(k\) credit variance of the exact trace
exceeds the quasi-trace one by the factor
\(\{1+\alpha^2/(\chi(\beta-\alpha)^2)\}^{k}\). Both the threshold and the
amplification fall as the observation becomes more informative.
\end{corollary}

The proof is given in Appendix~\ref{app:quasi_trace_proofs}.
Corollary~\ref{cor:poisson_threshold} turns the count experiments of the full
paper into a quantitative prediction. The exposure sweep
holds the latent design fixed and raises \(E\), hence \(\chi\). The penalty of
deep exact credit should then fall as \(\chi^{-1}\) per lag. 
The Fisher-stabilised trace has no corresponding amplification factor in its transport variance. It should therefore support longer useful memory when the exposure is large enough. Both patterns are visible in the numerical results below. The benchmark does not prove full dominance under persistent latent movement. In that case, the directional signal is no longer zero, and the comparison also depends on the tracking-error bias \(\mathsf E[m_jZ_j^\phi]\); that comparison is left for
future work.

\subsection{Quasi-trace signals in the regret bound}
\label{subsec:quasi_regret}

Because the quasi-trace leaves the filter path unchanged, the quasi-trace signal differs from the exact trace signal only through the curvature gap. This curvature gap enters the regret bound in the same additive way as finite-memory, window-start, and stale-credit errors.

\begin{theorem}[Regret with truncated quasi-trace signals]
\label{thm:quasi_regret}
Suppose Assumptions~\ref{ass:convex_policy_losses}
and~\ref{ass:quasi_contraction} hold, and that along the realised path the
forcing terms, readout Jacobians, and marginal loss gradients are bounded,
\(\|B_j^\phi\|\leq C_B^{\mathrm{tr}}\), \(\|P_t^\phi\|\leq C_P^{\mathrm{tr}}\),
and \(\|\ell_{\lambda,t}^\phi\|\leq C_\ell^{\mathrm{tr}}\). Let
\(h^{\mathrm Q,L}_t\) be the \(L\)-truncated quasi-trace signal obtained from
\eqref{eq:quasi_trace_recursion} by keeping the most recent \(L\) forcing
terms. Define
\[
    \widehat G
    =
    \frac{C_\ell^{\mathrm{tr}}C_P^{\mathrm{tr}}C_B^{\mathrm{tr}}}
    {1-\widehat\rho},
    \qquad
    \widehat\varepsilon_L
    =
    \widehat G\,\widehat\rho^{\,L},
    \qquad
    \delta^{\mathrm{curv}}_t
    =
    C_P^{\mathrm{tr}}C_\ell^{\mathrm{tr}}\|D_t\| .
\]
With \(\phi_1\in\Phi_0\), a step size \(\mu>0\), and
\(\phi_{t+1}=\operatorname{Proj}_{\Phi_0}\{\phi_t-\mu\,h^{\mathrm Q,L}_t(\phi_t)\}\)
evaluated along the current-policy path, every comparator
\(\phi^\star\in\Phi_0\) satisfies
\begin{equation}
\label{eq:quasi_regret_bound}
    \sum_{t=1}^{T}\{\ell_t(\phi_t)-\ell_t(\phi^\star)\}
    \leq
    \frac{D_\Phi^2}{2\mu}
    +\frac{\mu T\widehat G^2}{2}
    +D_\Phi T\widehat\varepsilon_L
    +D_\Phi\sum_{t=1}^{T}\delta^{\mathrm{curv}}_t(\phi_t).
\end{equation}
\end{theorem}

The proof is given in Appendix~\ref{app:quasi_trace_proofs}. The bound makes
the trade explicit. Unlike Theorem~\ref{thm:truncated_trace_regret}, it needs no
condition on the realised filter Jacobians; the rate \(\widehat\rho\) is
deterministic. The gradient constant \(\widehat G\) and the truncation constant
\(\widehat\varepsilon_L\) are now controlled by \(\widehat\rho\). The constant \(\widehat G\) bounds the gradient size and
grows as \(\widehat\rho\to1\); the term \(\widehat\varepsilon_L\) is the
truncation bias and decays geometrically in the trace length \(L\). Both are
finite under marginal moment conditions on the score. The price is the
cumulative curvature term. It is bounded in expectation through
\eqref{eq:curvature_gap_l2} and zero in mean under the conditions of
Proposition~\ref{prop:mean_preservation}. When the quasi-trace is also stored
or lazily refreshed, the staleness analysis of
Section~\ref{sec:stale_traces} applies to it unchanged, and its term adds to
\eqref{eq:quasi_regret_bound}. Writing \(\widetilde h^{\,\mathrm Q,L}_t\) for the
stored length-\(L\) quasi-trace signal, the quasi-trace propagated along the
realised online path and truncated to the most recent \(L\) forcing terms, the
four gaps are additive at the level of the regret bound:
\begin{equation}
    \nabla_\phi \ell_t(\phi_t)-\widetilde h^{\,\mathrm Q,L}_t
    =
    \underbrace{\mathcal E^{\mathrm{mem}}_t}_{\text{finite memory}}
    +\underbrace{\mathcal E^{\mathrm{start}}_t}_{\text{window start}}
    +\underbrace{\mathcal E^{\mathrm{stale}}_t}_{\text{stale credit}}
    +\underbrace{\mathcal E^{\mathrm{curv}}_t}_{\text{curvature}} .
\end{equation}
This realises the organising identity~\eqref{eq:four_gaps} at the level of the
implemented signal. Each term now carries a result: finite memory by
Proposition~\ref{prop:trace_truncation_error}, window start by construction,
stale credit by Corollary~\ref{cor:trace_gradient_staleness}, and curvature by
Proposition~\ref{prop:curvature_gap} and Theorem~\ref{thm:variance_dominance}.
The curvature term is the signal image of the trace-level gap \(D_t\), namely
\(\mathcal E^{\mathrm{curv}}_t=-(P_t^\phi D_t)^\top\ell_{\lambda,t}^\phi\), just
as the memory and stale terms are the signal images of their trace-level errors.
The theory is therefore complete. The implemented signal differs from the exact policy gradient by four, and only four, controlled terms. The experiments of
Section~\ref{sec:numerical} switch each one on in isolation.

\begin{table}[t]
\centering
\small
\begin{tabular}{@{}llll@{}}
\toprule
Trace object & Gaps incurred & Cost & Stability condition \\
\midrule
Exact \(Z_t^\phi\) & none (benchmark) & \(O(t)\) & moment-Lyapunov on realised \(A_t^\phi\) \\
Truncated \(Z_t^{\phi,L}\) & \(\mathcal E^{\mathrm{mem}}\) & \(O(L)\) & contraction \(\rho_{\mathrm{tr}}<1\) \\
Stored \(\widetilde Z_t^{L}\) & \(\mathcal E^{\mathrm{mem}}{+}\mathcal E^{\mathrm{start}}{+}\mathcal E^{\mathrm{stale}}\) & \(O(1)\) & window Lipschitz \\
Refreshed \(Z_{t\mid t}^{\mathrm R,L}\) & \(\mathcal E^{\mathrm{mem}}\) & \(O(L)\)/refresh & window Lipschitz \\
Lazy \(h_t^{\mathrm{lazy},L}\) & \(\mathcal E^{\mathrm{mem}}{+}\) bounded stale & \(O(1)\) amortised & window Lipschitz \\
Quasi \(Z_t^{\mathrm Q,L}\) & \(\mathcal E^{\mathrm{mem}}{+}\mathcal E^{\mathrm{curv}}\) & \(O(L)\) & deterministic \(\widehat\rho<1\) (score moments) \\
\bottomrule
\end{tabular}
\caption{\textbf{The hierarchy of trace objects.} Each implementable object
differs from the exact trace by a subset of the four gaps of the organising
identity~\eqref{eq:four_gaps}, at a stated cost and under a stated stability
condition. The exact trace is the benchmark; the quasi-trace is the only object
with a deterministic stability condition, needing marginal moments of the score
alone.}
\label{tab:hierarchy}
\end{table}

\section{Numerical experiments}
\label{sec:numerical}

The experiments have one purpose: to test the four gaps in the organising identity~\eqref{eq:four_gaps} one at a time. We begin by checking the benchmark itself. The eligibility trace is compared with finite differences and automatic differentiation, to verify that the trace is the exact policy gradient on a realised path. We then study online gain learning in the regime covered by the regret theory. In that experiment, recursive credit lowers dynamic regret relative to its one-step truncation. We next isolate the curvature gap and locate the variance threshold predicted by Section~\ref{sec:quasi_traces}. The final experiments examine gain reactions around breaks and the maximum-likelihood boundary at which offline refitting removes the advantage of recursive credit.

All experiments use the same score-driven recursion
\(f_{t+1}=\omega+\beta f_t+\alpha_t u_t\) where \(u_t\) is the scaled score of the design. The methods differ only in the credit signal used to update the gain coordinate
\(g_{t+1}=\rho_g g_t+\gamma R_t\), with \(\alpha_t=\mathrm{link}(g_t)\).
The constant-gain benchmark sets \(R_t=0\), which is the \(L=0\) corner. The aGAS benchmark uses the one-step signal \(R_t=u_tu_{t-1}\). The stored exact trace uses \(R_t=u_t Z_t^L\). The Fisher quasi-trace uses \(R_t=u_t Z_t^{\mathrm Q,L}\). The predictive family, score, gain parametrisation, and random draws are held fixed across methods. Therefore RMSE and regret comparisons are paired.

We distinguish three types of experiment. Controlled experiments fix the gain to isolate a single mechanism. Online experiments learn the gain sequentially from a fixed policy, without re-estimating the static parameters. These are the experiments closest to the regret theory of
Section~\ref{sec:trace_regret}.
Fitted experiments estimate the static parameters path by path by predictive maximum likelihood, and then filter on convergence. The nonlinear count and volatility experiments are diagnostics for trace and quasi-trace behaviour. They are not direct applications of Theorem~\ref{thm:truncated_trace_regret}, because that theorem assumes convex realised current-policy losses on the relevant compact set. All computations use double precision, and each figure is reproducible from a single script.

\begin{table}[t]
\centering
\footnotesize
\setlength{\tabcolsep}{3pt}
\begin{tabular}{@{}llllll@{}}
\toprule
Section & Design & Gap isolated & Purpose & Main object & Output \\
\midrule
\ref{subsec:numerical_identity} & Gaussian, Poisson paths & --- (benchmark) & trace identity & Prop.~\ref{prop:trace_gradient} & FD/autodiff error \\
\ref{subsec:numerical_memory} & MS local level & \(\mathcal E^{\mathrm{mem}}\), \(\mathcal E^{\mathrm{stale}}\) & online regret, memory & Cor.~\ref{cor:dynamic_regret} & dynamic regret vs.\ oracle \\
\ref{subsec:numerical_threshold} & Poisson count & \(\mathcal E^{\mathrm{curv}}\) & variance threshold & Thm.~\ref{thm:variance_dominance} & exact vs.\ quasi variance \\
\ref{subsec:numerical_reaction} & break event time & --- (reaction) & gain reaction & Prop.~\ref{prop:agas_truncation} & excess gain \\
\ref{subsec:numerical_nfl} & ML-fitted local level & offline boundary & ML boundary & estimation & tracking tie \\
\bottomrule
\end{tabular}
\caption{\textbf{Overview of the numerical experiments.} Design, the gap of the
organising identity~\eqref{eq:four_gaps} each isolates, purpose, the theoretical
object each tests, and the reported output. The window-start gap
\(\mathcal E^{\mathrm{start}}\) is eliminated by construction and gets no separate
experiment.}
\label{tab:experiments}
\end{table}

\subsection{The credit object is exact}
\label{subsec:numerical_identity}
We first verify the pathwise identity of Proposition~\ref{prop:trace_gradient}. Along a fixed observation path, we compare the trace-weighted gradient \(\sum_t (z_t^\phi)^\top\ell_{\lambda,t}^\phi\)
with the gradient of the cumulative predictive loss
\(L_T^{\mathrm{pol}}(\phi)\), computed both by central finite differences and by automatic differentiation. 
Table~\ref{tab:identity_check} reports the comparison in two designs: a linear Gaussian-location filter with a level break, and a nonlinear Poisson-intensity filter with a random, unbounded realised Jacobian. 

The trace reproduces the gradient up to the finite-difference floor. Automatic differentiation gives agreement at machine precision. In the Gaussian-location case, the one-step truncation also reproduces the aGAS score product exactly, as predicted by Proposition~\ref{prop:agas_truncation}. Thus every comparison below is measured relative to a genuine pathwise derivative benchmark. The later experiments do not compare heuristics against heuristics; they switch on controlled gaps relative to the exact credit object.

\begin{table}[t]
\centering
\small
\begin{tabular}{lcc}
\toprule
Design (score) & finite-difference & autodiff \\
\midrule
Gaussian location (linear), with a level break & \(2.3\times10^{-8}\) & \(2.5\times10^{-16}\) \\
Poisson intensity (nonlinear, random Jacobian) & \(1.8\times10^{-8}\) & \(3.4\times10^{-16}\) \\
\bottomrule
\end{tabular}
\caption{\textbf{The trace is the exact policy gradient.} Maximum relative error
between the trace-weighted gradient and the gradient of the cumulative predictive
loss, by central finite difference and by automatic differentiation, on a single
realised path (\(T=300\)) at a fixed, arbitrary policy \(\phi\) (the pathwise
identity needs no fitting, so this exhibit is exempt from the
controlled/fitted dichotomy). The finite-difference column is at its truncation
floor; the identity holds even where the transport Jacobian is random and
unbounded.}
\label{tab:identity_check}
\end{table}

\subsection{Recursive credit helps when consequences persist}
\label{subsec:numerical_memory}
The trace is most useful when a gain decision has long-lived consequences. The relevant test is therefore online gain learning, rather than tracking under a gain re-estimated after the fact. We learn the gain sequentially from a fixed policy and measure dynamic regret against a computable oracle. The design is a Markov-switching local-level model. On each realised regime path, the one-step-optimal gain is the clairvoyant Kalman gain of the true regime. With \(\omega=0\) and \(\beta=\phi_\mu\), this oracle gain belongs to the score-driven gain class. The regret, defined as cumulative predictive loss above the oracle-gain filter, therefore has no model-class floor. It measures only the quality of online gain learning. Each credit signal is tuned on a separate calibration sample, with its own step size and forgetting rate. The comparison is therefore between best-tuned online learners.

\begin{figure}[t]
\centering
\includegraphics[width=\linewidth]{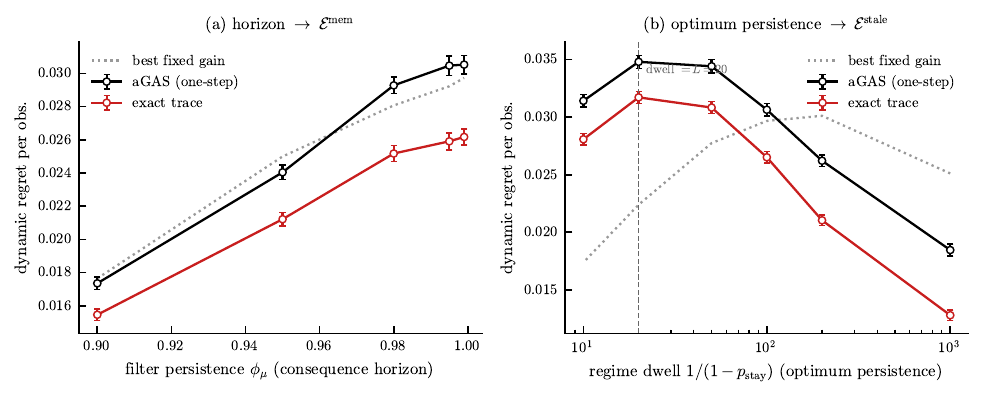}
\caption{\textbf{The exact trace learns the gain with lower regret than its one-step truncation.}
The experiment is an online Markov-switching local-level design. The figure reports dynamic regret per observation, measured as cumulative predictive loss above the clairvoyant in-class Kalman-gain oracle, for the best fixed gain, aGAS, and the exact trace. Each learner is tuned on a separate calibration sample. Panel~(a) varies filter persistence \(\phi_\mu\). The trace advantage over aGAS grows as the consequences of gain decisions persist, which isolates the memory gap. Panel~(b) varies the regime dwell time \(1/(1-p_{\mathrm{stay}})\). The trace advantage grows with the persistence of the oracle gain and collapses when the dwell time approaches the trace length (L), which isolates the stale-credit gap.}
\label{fig:regret}
\end{figure}

Figure~\ref{fig:regret} reads the regret along two axes of the organising
identity~\eqref{eq:four_gaps}. Panel~(a) varies filter persistence. As persistence increases, the exact trace achieves lower regret than the one-step signal, and the advantage widens with the horizon. This is the finite-memory gap \(\mathcal E^{\mathrm{mem}}\): one-step credit underweights the delayed consequences of a gain decision. Panel~(b) varies the persistence of the oracle gain, through the regime dwell time. The trace advantage is largest when the oracle gain moves slowly. The advantage collapses when the regime dwell approaches the trace length (L), because the active credit window then straddles regime changes and old credit is misattributed. This is the stale-credit gap \(\mathcal E^{\mathrm{stale}}\). Across the design, the exact trace removes between one tenth and one third of the one-step method's excess loss over the oracle. Recursive credit helps when both the filter consequences and the optimal gain are persistent.

The same runs also test the fixed-comparator regret bound directly. As in Theorem~\ref{thm:truncated_trace_regret}, the comparator is the best fixed gain chosen in hindsight. Relative to this benchmark, the exact trace achieves lower static regret than aGAS at every design point. This comparison isolates the truncation-bias term in the regret bound. When the oracle gain is persistent, the trace's static regret can even be negative: online recursive credit beats the best fixed gain. The trace does so over a wider range of persistence than one-step feedback. Dynamic regret against the moving oracle is the object covered by Corollary~\ref{cor:dynamic_regret}. Its comparator-drift term \(D_\Phi P_T/\mu\) grows with the movement of the optimal gain policy, which is the dependence shown in Figure~\ref{fig:regret}(b).

\begin{figure}[t]
\centering
\includegraphics[width=\linewidth]{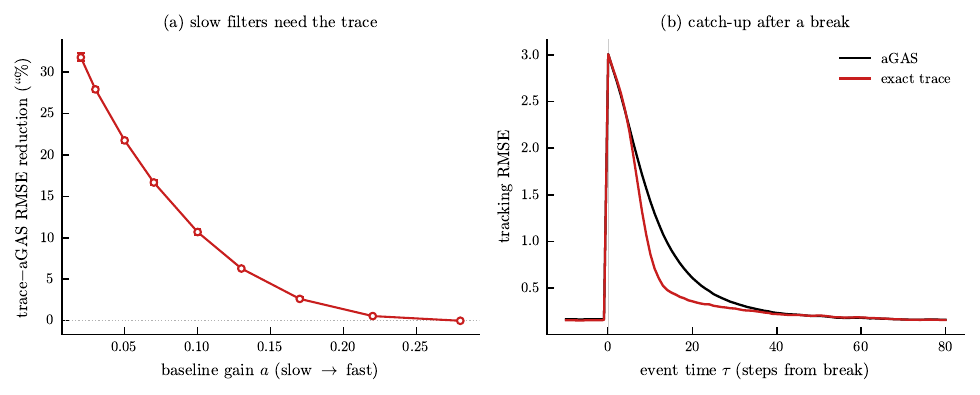}
\caption{\textbf{Recursive credit helps when consequences are long-lived
(controlled, Gaussian local level).} (a) Median filtered-state RMSE reduction of
the exact trace over aGAS against the baseline gain \(a\), with bootstrap Monte-Carlo
standard errors: large for slow filters, vanishing for fast ones. (b) Tracking RMSE in
event time around level breaks for aGAS and the exact trace, with bootstrap
\(95\%\) bands; the trace reaches three-quarters recovery about six steps sooner
(\(95\%\) confidence interval \([5,6]\)).}
\label{fig:memory_helps}
\end{figure}

A controlled fixed-gain experiment isolates the memory gap on its own. In a Gaussian local level, Figure~\ref{fig:memory_helps}(a) sweeps the baseline
gain. The exact trace's filtered-state RMSE reduction over aGAS rises from near zero
for a fast filter to about a third for a slow one. This gradient tracks the
\(1/(2\alpha)\) under-weighting of one-step feedback
(Proposition~\ref{prop:canonical_myopia},
Proposition~\ref{prop:trace_truncation_error}). The score is linear here, so the
exact trace and the quasi-trace coincide. Panel~(b) makes the mechanism visible in event time around level breaks. The trace's
deep credit raises the gain and closes the post-break tracking gap about twice as
fast over ten to twenty steps. Under re-estimated gains this tracking advantage
disappears (Section~\ref{subsec:numerical_nfl}). Its online counterpart, the regret
result above, does not.

\subsection{Exactness is not stability}
\label{subsec:numerical_threshold}

\begin{figure}[t]
\centering
\includegraphics[width=\linewidth]{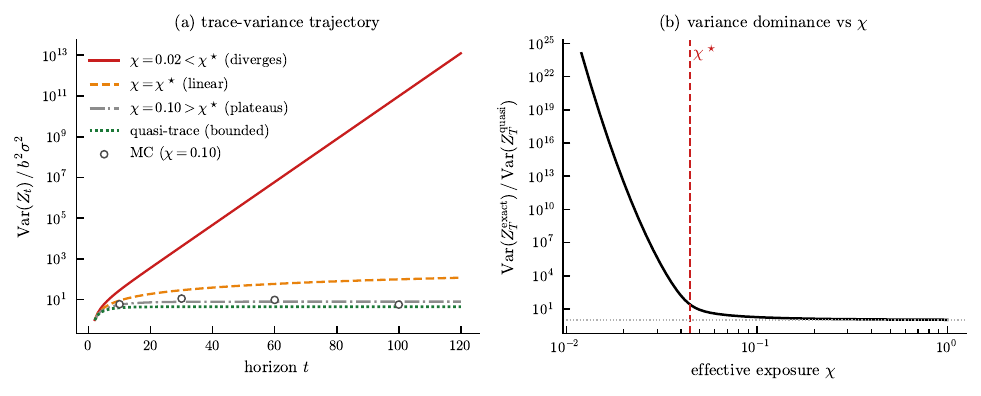}
\caption{\textbf{The variance threshold \(\chi^\star\) (controlled, scalar
independent-score benchmark; open-loop).} (a)
Normalised exact-trace variance against the horizon for exposures below, at, and
above \(\chi^\star\), where the variance diverges, grows linearly, or plateaus, with the quasi-trace bounded
and Monte-Carlo markers where the variance is finite. (b) Closed-form exact/quasi
variance ratio against the effective exposure \(\chi\); the dominance explodes as
\(\chi\) crosses below \(\chi^\star\).}
\label{fig:flagship_threshold}
\end{figure}

The central numerical result is that exact credit is not necessarily stable credit. The exact trace is the right benchmark because it is the pathwise derivative of the realised predictive loss. In nonlinear filters, however, the same trace can become a high-variance online signal because old credit is transported through realised Jacobians.
The scalar benchmark of Theorem~\ref{thm:variance_dominance} makes this mechanism explicit. In that benchmark, \(\mathrm{Var}(Z_t)=b^2\sigma^2(1-\rho_2^{\,t-1})/(1-\rho_2)\)
with \(\rho_2=a^2+c^2\sigma^2\). Here \(a=\beta-\alpha\) is the benchmark transport in Assumption~\ref{ass:benchmark}.
It is not the baseline gain used in Figure~\ref{fig:flagship_threshold}.
Once \(\rho_2\geq1\), the exact-trace variance diverges with the horizon. The quasi-trace, by contrast, transports old credit through the predictable coefficient \(\widehat A=a\), and its variance remains bounded.
Figure~\ref{fig:flagship_threshold}(a) shows the three regimes: bounded variance, linear growth at the threshold, and divergence beyond the threshold. Figure~\ref{fig:flagship_threshold}(b) plots the closed-form exact/quasi variance ratio against the effective exposure \(\chi\). The ratio is close to one above the threshold and grows by several orders of magnitude as \(\chi\) falls below \(\chi^\star=\alpha^2/\{1-(\beta-\alpha)^2\}\) as predicted by Corollary~\ref{cor:poisson_threshold}). A diverging variance cannot be estimated reliably with a finite Monte Carlo sample. Where the variance is finite, the Monte Carlo estimate matches the closed-form expression.

runs a controlled online Poisson filter under increasing curvature stress, measured by latent mobility. Panel~(a) reports the instability frequency of the exact trace. This frequency rises from zero to almost one as curvature stress increases. Panel~(b) reports the fraction of paths on which each recursive-credit method beats aGAS. The exact trace performs well at low stress, but collapses as realised transport becomes too noisy. The quasi-trace remains competitive over a much wider range.

This is the numerical counterpart of the curvature analysis in Section~\ref{sec:quasi_traces}. The Fisher transport keeps the realised score forcing unchanged, but removes the random curvature in the transport coefficient. Proposition~\ref{prop:mean_preservation} explains why this replacement preserves the mean under curvature matching. Proposition~\ref{prop:curvature_gap} identifies the cost of the replacement as a curvature gap. The quasi-trace is therefore the usable deep-credit object in the region where the exact trace becomes unstable. At extreme stress, even the quasi-trace loop deteriorates. The dominance of the quasi-trace is therefore a moderate-stress, away-from-the-threshold statement, not a uniform dominance claim.

\begin{figure}[t]
\centering
\includegraphics[width=\linewidth]{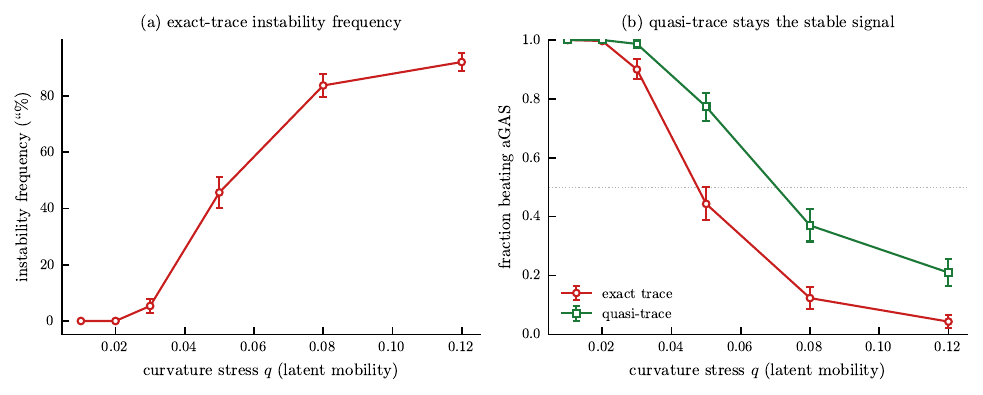}
\caption{\textbf{The quasi-trace is the stable deep-credit object (controlled,
Poisson count).} (a) Instability frequency of the exact trace, the fraction of paths
for which the exact-trace RMSE exceeds twice the aGAS RMSE, against curvature stress
\(q\), with binomial standard errors. (b) Fraction of paths beating aGAS for the
exact trace and the quasi-trace, with binomial standard errors; the quasi-trace
dominates the exact trace as stress rises. This closed-loop diagnostic is a
diagnostic for the trace signal, distinct from the open-loop variance divergence of
Theorem~\ref{thm:variance_dominance}.}
\label{fig:curvature_quasi}
\end{figure}

\subsection{The gain reaction}
\label{subsec:numerical_reaction}
\begin{figure}[t]
\centering
\includegraphics[width=\linewidth]{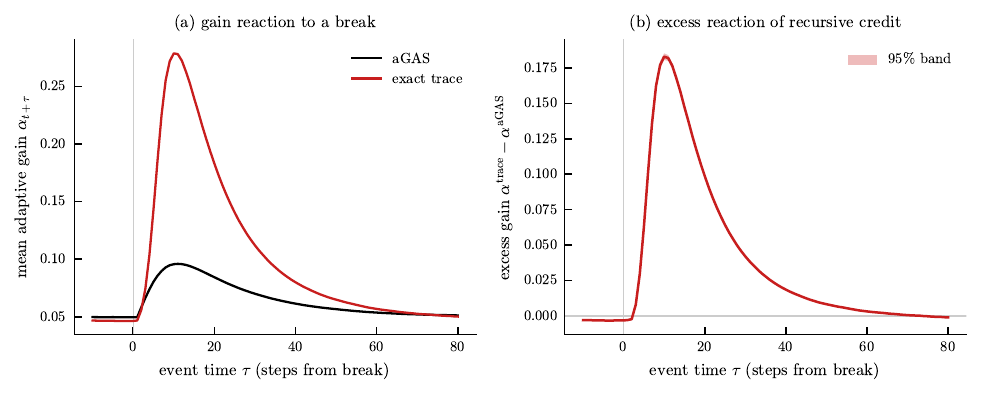}
\caption{\textbf{Recursive credit makes the gain react more strongly and more
persistently (controlled).} (a) Mean adaptive gain in event time around a break
for aGAS and the exact trace. (b) Excess gain (trace minus aGAS) with a
\(95\%\) band; the reaction peaks about ten steps after the break, and the band
excludes zero out to roughly seventy steps.}
\label{fig:reaction_gain}
\end{figure}

Proposition~\ref{prop:agas_truncation} should be read as a reaction result, not as a universal ranking of gain rules. Figure~\ref{fig:reaction_gain} aligns realised gains in event time around level breaks. Before the break, both adaptive gains remain close to the baseline. After the break, the trace-driven gain reacts more strongly and more persistently. The trace gain peaks at roughly three times the aGAS gain, around ten steps after the break. The excess gain then remains significantly positive for about seventy steps before fading.

This pattern is exactly the mechanism behind recursive credit. A one-step signal assigns credit only to the most recent gain decision. It therefore discards the delayed effect of a gain choice once that effect has moved beyond one period. The recursive trace keeps past gain decisions eligible while their consequences persist in the filtered state. The figure does not say that the trace must always dominate aGAS. It shows when recursive credit matters: after a break, when the gain decision affects several future losses rather than only the next one.

\subsection{The maximum-likelihood boundary}
\label{subsec:numerical_nfl}

Recursive credit provides a clear advantage in online learning, but this benefit disappears after comprehensive offline re-estimation. This distinction is sharp: when static parameters are re-estimated path by path using maximum likelihood, the refitting process absorbs gain dynamics into the fitted policy. As a result, the fitted likelihood equalises the tracking performance across different credit signals.

Table~\ref{tab:no_free_lunch} illustrates this boundary in the Gaussian local-level model. For each level of latent mobility, we fit each method separately on every path and then filter against the latent state. The fitted baseline gain \(\hat a\) increases with mobility. Across all fitted gains, the trace's RMSE advantage over aGAS is statistically negligible. When mobility is smooth, a constant gain is nearly optimal, so adaptation contributes little to tracking and recursive credit offers minimal improvement over one-step feedback. This finding reflects the scope of recursive credit, not a failure of the method. Its benefits are realised in the online, non-stationary, long-horizon regime described in Section~\ref{subsec:numerical_memory}, whereas offline re-estimation on a smooth design eliminates the advantage.

This outcome is not a contradiction. Section~\ref{subsec:numerical_identity} established the exact trace as the pathwise policy gradient, with both the trace and its one-step truncation serving as online estimates of this gradient. In contrast, offline maximum likelihood does not rely on per-period online estimates; instead, it optimises the gain policy in batch, leveraging full hindsight and the complete sample gradient. For smooth designs, the fitted trajectory closely resembles a constant-gain path, and at this fit, the online gain gradient is nearly zero—leaving little room for improvement through more accurate recursive gradient estimation. Online learning presents a different scenario: the target gain is continually evolving, the gradient remains persistently non-zero, and accurate estimation of delayed credit meaningfully reduces regret. Thus, the equalisation observed in Table~\ref{tab:no_free_lunch} is a property of the offline fitting process rather than an indication of correct model specification. The same pattern emerges in the misspecified equity panel discussed in Section~\ref{sec:empirical}.

The boundary is clean only under a bounded gain link. An unbounded exponential link, for example \(\alpha_t\propto e^{g_t}\) clipped at a ceiling, is numerically fragile. Deep credit can drive the gain to the ceiling, the truncation then saturates, and the per-path likelihood may develop heavy-tailed blow-ups and poor convergence. An apparent tie can then be a numerical artefact. The bounded logistic link used throughout,
\(
\alpha_t
=
a_{\mathrm L}
+
(a_{\mathrm H}-a_{\mathrm L})\sigma(b+g_t),
\)
removes this failure mode. Its derivative vanishes smoothly at the boundary, and the likelihood concentrates. The resulting tie is therefore genuine. Section~\ref{sec:empirical} carries the same boundary to data: offline tracking ties, while the online regime is where recursive credit earns its keep.

\begin{table}[t]
\centering
\small
\begin{tabular}{cccc}
\toprule
mobility \(q\) & fitted gain \(\hat a\) & converged (aGAS/trace/quasi) & trace\(-\)aGAS RMSE, \% (SE) \\
\midrule
0.005 & 0.027 & 96/92/92\% & \(-0.12\ (0.30)\) \\
0.01  & 0.065 & 98/96/96\% & \(-0.00\ (0.02)\) \\
0.02  & 0.126 & 98/100/100\% & \(0.00\ (0.01)\) \\
0.05  & 0.262 & 100/96/96\% & \(0.00\ (0.01)\) \\
\bottomrule
\end{tabular}
\caption{\textbf{The maximum-likelihood boundary: tracking ties once the gain is
re-estimated.} Fit-then-filter on the
Gaussian local level (\(M=50\) paths, \(T=1000\)): static parameters estimated per
path, then filtered against the latent state. The fitted baseline gain \(\hat a\)
rises with mobility; the trace's median RMSE reduction over aGAS is statistically zero
at every fitted gain, with bootstrap Monte-Carlo standard errors in parentheses.
Convergence is reported per method (aGAS/trace/quasi), and gaps are computed on paths
where all three converged. For smooth mobility a constant gain is near-optimal, so
adaptive recursive credit ties one-step feedback on tracking.}
\label{tab:no_free_lunch}
\end{table}

\section{Empirical application}
\label{sec:empirical}

We now test recursive credit on data, in the online regime where the theory predicts a benefit. The latent volatility is unobserved and the model is misspecified, so the purpose is not to recover a true state. The purpose is to compare online predictive performance. A single return series has limited power, so we use a panel of twelve international equity indices:SPX, NDX, DJI, FTSE,
DAX, CAC, STOXX50, NIKKEI, HSI, TSX, ASX, and BVSP. The sample contains daily close-to-close log returns from 2000 to 2024.

For each index, we first fit the static parameters once, by maximum likelihood at a constant gain, on an initial pre-crisis window. We then freeze those parameters. Each method learns only the gain online as new observations arrive. The step size and forgetting rate are chosen separately for each credit signal on the warmup sample, so no method is handicapped by tuning. The offline refit that equalises the methods in Section~\ref{subsec:numerical_nfl} never occurs. 
The empirical design is therefore the data counterpart of the online regret experiment in Section~\ref{subsec:numerical_memory}. Appendix~\ref{app:data} lists the series and gives the full estimation protocol.

We compare a constant gain, aGAS, and the Fisher quasi-trace. The evaluation statistic is accumulated online predictive log-score. We report results overall and by market regime: calm periods, turbulent periods, and the 2008 crisis window.

\begin{figure}[t]
\centering
\includegraphics[width=\linewidth]{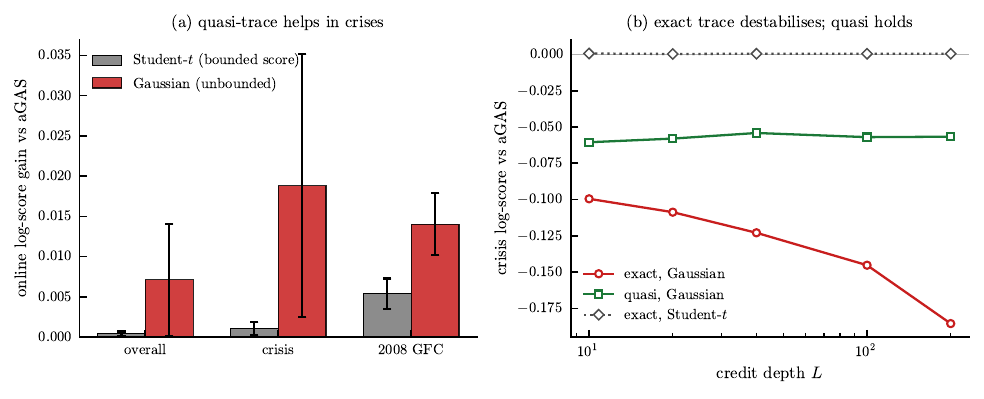}
\caption{\textbf{Recursive credit in the online regime, twelve-index
equity-volatility panel.} (a) Online predictive log-score gain of the quasi-trace
over aGAS, by regime (overall, turbulent tercile, 2008 crisis), for the bounded
Student-\(t\) score and the unbounded Gaussian score, with cross-series standard
errors. The gain is crisis-concentrated, and more than twice as large for the
non-robust score. (b)
Crisis log-score against credit depth \(L\). Under the Gaussian score the exact
trace destabilises and its crisis density collapses as \(L\) grows, while the
quasi-trace stays controlled. Under the Student-\(t\) score both are stable.}
\label{fig:empirical_online}
\end{figure}

Recursive credit lowers the crisis-window predictive loss.
Figure~\ref{fig:empirical_online}(a) reports the online log-score gain of the
quasi-trace over aGAS by regime, with a positive value meaning a lower predictive
loss. Over the whole out-of-sample period the gain is small and the methods
effectively tie, as the maximum-likelihood boundary predicts. In the 2008
crisis window the quasi-trace improves on aGAS in nine of the eleven markets with
data there, by about \(0.005\) nats per observation under the Student-\(t\) score.
The improvement is a cross-sectional regularity rather than a single-series forecast
win: a per-series Diebold--Mariano test reaches significance in only three of the
eleven markets, so
the evidence is the consistency of the sign across the panel, not power within any
one series. Table~\ref{tab:panel} lists the per-market gains and Diebold--Mariano
statistics.

\begin{table}[t]
\centering
\small
\begin{tabular}{@{}lrrrrr@{}}
\toprule
Index & overall & crisis & 2008 GFC & $\mathrm{DM}_{\mathrm{GFC}}$ & $p$ \\
\midrule
SPX & $+0.0006$ & $+0.0024$ & $+0.0052$ & $+2.14$ & $0.03$ \\
NDX & $+0.0003$ & $-0.0001$ & $+0.0083$ & $+2.46$ & $0.01$ \\
DJI & $+0.0019$ & $+0.0051$ & $+0.0061$ & $+1.52$ & $0.13$ \\
FTSE & $+0.0007$ & $-0.0002$ & $+0.0020$ & $+0.41$ & $0.68$ \\
DAX & $-0.0005$ & $-0.0007$ & $-0.0012$ & $-0.67$ & $0.50$ \\
CAC & $+0.0001$ & $+0.0004$ & $+0.0008$ & $+0.63$ & $0.53$ \\
STOXX50 & $-0.0004$ & $-0.0010$ & --- & --- & --- \\
NIKKEI & $-0.0001$ & $+0.0003$ & $+0.0092$ & $+1.83$ & $0.07$ \\
HSI & $+0.0011$ & $+0.0030$ & $+0.0202$ & $+1.32$ & $0.19$ \\
TSX & $+0.0018$ & $+0.0055$ & $+0.0081$ & $+2.00$ & $0.05$ \\
ASX & $+0.0008$ & $+0.0020$ & $+0.0024$ & $+1.91$ & $0.06$ \\
BVSP & $-0.0012$ & $-0.0044$ & $-0.0019$ & $-0.56$ & $0.58$ \\
\midrule
panel mean & $+0.0004$ & $+0.0010$ & $+0.0054$ & \multicolumn{2}{c}{$9/11$ positive, DM sig.\ $3/11$} \\
\bottomrule
\end{tabular}
\caption{\textbf{Per-market online results (Student-\(t\) score).} Online predictive
log-score gain of the quasi-trace over aGAS (nats per observation, positive means
lower predictive loss), by regime, with the 2008-crisis-window Diebold--Mariano
statistic and its two-sided \(p\)-value. The 2008 gain is positive in nine of the
eleven markets with data, and the DM statistic is significant in three, all in the
trace's favour---a cross-sectional regularity rather than a per-series win. EURO
STOXX 50 has no 2008 data.}
\label{tab:panel}
\end{table}

The quasi-trace, rather than the exact trace, is the deep-credit object to use in this empirical design. Figure~\ref{fig:empirical_online}(b) plots the crisis log-score as a function of credit depth. Under the bounded Student-(t) score, the exact trace and the quasi-trace are essentially indistinguishable at every depth. The realised Jacobians remain inside their stable region, so the variance divergence of Section~\ref{subsec:numerical_threshold} is not reached.

Under the unbounded Gaussian score, the picture changes. The exact trace transports the heavy-tailed realised curvature of the volatility-score Jacobian studied in Section~\ref{sec:quasi_traces}. As credit depth grows, the exact-trace crisis density collapses in eleven of the twelve markets. The quasi-trace remains controlled because old credit is transported through Fisher curvature instead of realised curvature. Thus the non-robust score is the case in which recursive credit is most valuable, but also the case in which exact deep credit is least stable. The Fisher quasi-trace delivers the benefit of recursive credit without carrying the realised-curvature instability.

The panel evidence therefore mirrors the controlled experiments. Recursive credit helps online and in crises, ties on unconditional tracking, and pays most when the score is least robust. The same equity-volatility panel appears in \cite{palmari2026gain}, but the object of that paper is one-step gain learning: choosing a single reaction speed. The object here is recursive credit: assigning credit to a gain rule whose consequences unfold over many future losses. The two studies therefore answer different questions.

\section{Conclusion}
\label{sec:conclusion}

How deep should credit reach in an adaptive score-driven filter? The answer relies on a straightforward diagnostic: is the score linear, and does the filter track effectively? If the score is linear, realised and expected transport are identical, eliminating curvature noise and making the exact eligibility trace the natural credit signal. In contrast, if the score is nonlinear but the filter tracks well, curvature noise becomes the dominant constraint. In this case, a long quasi-trace is preferable, as it preserves the realised score forcing while transporting past credit through expected rather than realised curvature. When tracking is unreliable, a shorter trace, or an interpolation between realised and expected transport, offers greater safety. The controlled experiments in Section~\ref{sec:numerical} support all three scenarios.

This principle is based on a single construction: the credit object is the pathwise derivative of cumulative predictive loss with respect to the gain policy. This derivative takes the form of an eligibility trace, transported by the filter Jacobians. Notably, the identity holds without requiring correct model specification or stationarity. The reach of credit is governed by the filter’s own contraction properties, not by an external discount factor. The aGAS score-product signal corresponds to the one-step truncation of this exact trace.

This construction leads to an implementable hierarchy. Every online signal departs from the exact gradient through four well-defined gaps: finite memory, window start, stale credit, and curvature. The first three are implementation errors—arising from limitations in memory, refresh cycles, and policy adjustments. The fourth, curvature, is an estimator choice. The exact trace propagates credit via realised Jacobians, which can amplify observation noise and may breach stability unless a moment-Lyapunov condition holds. In contrast, the quasi-trace routes credit through expected curvature, ensuring stability by design when contraction is predictable. In the benchmark case, it maintains the mean and weakly reduces variance.

The numerical and empirical results reinforce this hierarchy. In online gain learning, the exact trace achieves lower dynamic regret than its one-step truncation when gain decisions have lasting consequences and the optimal gain evolves slowly. In the twelve-index equity-volatility panel, recursive credit reduces crisis-window predictive loss, particularly with the less robust Gaussian score. While the empirical gains are generally modest, they are most pronounced during crises. This aligns with theory: recursive credit proves most valuable when the online target shifts and gain decisions have delayed effects.

The value of recursive credit is therefore conditional. It delivers benefits in online, non-stationary environments, but may offer little advantage after comprehensive offline re-estimation. Once static parameters are refitted via maximum likelihood, the refit can absorb gain dynamics and unconditional tracking relationships. Thus, the empirical findings represent a cross-sectional regularity aligned with the theory, rather than a universal ranking of filters.

Several questions remain open. First, the regret theory benchmarks convex realised current-policy losses. Extending the theory to nonconvex settings would require localisation or convex-surrogate arguments. Second, the joint asymptotic behaviour of estimated static parameters and online gain policies remains unaddressed, following the direction of in-fill and stability theories such as \cite{beutner2026consistency,donker2025stability}. Third, the variance-dominance result is proven only in a benchmark with independent scores and no persistent latent movement. Developing a dominance theory under mobility is a natural next step, as outlined in Section~\ref{sec:quasi_traces}. Such a theory would clarify optimal interpolation between realised and expected transport, identify when deep recursive credit justifies its variance under a moving target, and quantify the trace’s advantage under a misspecified, shifting optimum.

\appendix 
\section{Proofs for Section~\ref{sec:statistical_setup_gain_policy_objects}}
\label{app:setup_proofs}

\begin{proof}[Proof of Proposition~\ref{prop:local_kl}]
Fix \(\alpha\in\mathcal A\). By Definition~\ref{def:local_gain_loss} and by the
conditional density representation of \(\widetilde Q_{t+1}\), we have, almost
surely,
\[
    J_{t+1\mid t}^{\mathrm{loc}}(\alpha)
    =
    \mathsf E_t\!\left[
        -\log p\big(Y_{t+1}\mid \widehat\lambda_t(\alpha)\big)
    \right]
    =
    -\int_{\mathcal Y}
        \widetilde p_{t+1}(y)
        \log p\big(y\mid \widehat\lambda_t(\alpha)\big)
        \nu(\mathrm dy).
\]
Adding and subtracting
$
    \int_{\mathcal Y}
        \widetilde p_{t+1}(y)\log \widetilde p_{t+1}(y)
        \nu(\mathrm dy)
$
gives
\[
\begin{aligned}
    J_{t+1\mid t}^{\mathrm{loc}}(\alpha)
    &=
    -\int_{\mathcal Y}
        \widetilde p_{t+1}(y)\log \widetilde p_{t+1}(y)
        \nu(\mathrm dy)  +
    \int_{\mathcal Y}
        \log\!\left(
            \frac{\widetilde p_{t+1}(y)}
                 {p(y\mid \widehat\lambda_t(\alpha))}
        \right)
        \widetilde p_{t+1}(y)\nu(\mathrm dy).
\end{aligned}
\]
The first term is \(C_{t+1}\), while the second term is
$
    \mathsf{KL}\!\left(
        \widetilde Q_{t+1}\,\Vert\,
        P_{\widehat\lambda_t(\alpha)}
    \right),
$
with the usual extended-value convention.
\end{proof}

\begin{proof}[Proof of Proposition~\ref{prop:canonical_myopia}]
From \eqref{eq:canonical_residual},
\[
    r_t^\alpha=\delta q^t,
    \qquad
    q=1-\alpha.
\]
Hence
\[
    G_N^{\mathrm{loc}}(\alpha)
    =
    \sum_{t=1}^{N-1}r_t^\alpha r_{t-1}^\alpha
    =
    \delta^2\sum_{t=1}^{N-1}q^{2t-1}.
\]
Substituting \eqref{eq:canonical_residual} into the loss \(L_N\) and recording the derivative of \(q\) in \(\alpha\) gives
\[
    L_N(\alpha)
    =
    \frac{\delta^2}{2}
    \sum_{t=0}^{N-1}q^{2t},
    \qquad
    \partial_\alpha q=-1.
\]
Therefore
\[
    -\partial_\alpha L_N(\alpha)
    =
    \delta^2\sum_{t=1}^{N-1}tq^{2t-1},
\]
which gives the expression for \(G_N^{\mathrm{pol}}\).

It remains to compare the two sums as \(\alpha\downarrow0\). The corresponding
infinite series are
\[
    \sum_{t\geq1}q^{2t-1}
    =
    \frac{q}{1-q^2},
    \qquad
    \sum_{t\geq1}tq^{2t-1}
    =
    \frac{q}{(1-q^2)^2}.
\]
The finite sums are asymptotically equivalent to these series when
\(N_\alpha\alpha\to\infty\). Indeed, write \(x=q^2\). The relative tail of the
first series is
\(\sum_{t\geq N}q^{2t-1}\big/\sum_{t\geq1}q^{2t-1}=x^{N-1}\), while, using
\(\sum_{t\geq N}tx^{t}=x^{N}\{N(1-x)+x\}/(1-x)^2\), the relative tail of the
second is \(x^{N-1}\{N(1-x)+x\}\). Since
\(\log x=2\log(1-\alpha)\leq-2\alpha\) and \(1-x=\alpha(2-\alpha)\leq2\alpha\),
both relative tails are bounded by \((1+2N\alpha)\e^{-2(N-1)\alpha}\), which
vanishes when \(N_\alpha\alpha\to\infty\).
Their ratio is
\[
    \frac{1}{1-q^2}
    =
    \frac{1}{\alpha(2-\alpha)}
    \sim
    \frac{1}{2\alpha},
\]
which proves the claim.
\end{proof}

\section{Proofs for Section~\ref{sec:eligibility_traces}}
\label{app:eligibility_trace_proofs}

\begin{remark}[Primitive sufficient conditions for Assumption~\ref{ass:measurable_trace_versions}]
\label{rem:primitive_measurable_versions}
Assumption~\ref{ass:measurable_trace_versions} can be verified by induction on
the finite horizon. Suppose that \(X_1\) is \(\mathcal F_0\)-measurable, that
\(K\subset\operatorname{int}(\Phi)\) is compact, and that the relevant state
paths remain in the domain of the filter for all \(u\in K\). Assume that, for
each \(t\), the maps
\[
    (\omega,x,u)\mapsto F(x,Y_t(\omega),u),\qquad
    (\omega,x,u)\mapsto D_xF(x,Y_t(\omega),u),\qquad
    (\omega,x,u)\mapsto D_uF(x,Y_t(\omega),u)
\]
are jointly
$
    \mathcal F_t\otimes\mathcal B(\mathcal X)\otimes\mathcal B(K)
$
measurable and continuous in \((x,u)\) almost surely. Assume also that
\(\pi\) and \(D\pi\) are continuous, and that
\[
    (\omega,\lambda)
    \mapsto
    \partial_\lambda\ell(Y_t(\omega),\lambda)
\]
is jointly
\(\mathcal F_t\otimes\mathcal B(\Lambda)\)-measurable and continuous in
\(\lambda\) almost surely. Then the recursions for
\[
    X_t^u,\quad Z_t^u,\quad z_t^u,\quad P_t^u,\quad
    \ell_{\lambda,t}^u,\quad h_t^u
\]
yield jointly measurable versions with the continuity in \(u\) required in
Assumption~\ref{ass:measurable_trace_versions}. The assumption is stated
abstractly because compact-state restrictions, links, and boundary behaviour
are model-specific.
\end{remark}

\begin{proof}[Proof of Proposition~\ref{prop:trace_gradient}]
Fix the realised observation path \(y_{1:T}\). By the trace recursion
\eqref{eq:trace_recursion} and the initial condition \(Z_1^\phi=0\),
iteration gives, for \(t=1,\ldots,T\),
\[
    Z_t^\phi
    =
    \sum_{j=1}^{t-1}
    \Pi_{t,j}^\phi B_j^\phi,
\]
with the empty sum equal to zero when \(t=1\). This proves the unrolled trace
identity.

It remains to express the gradient of the finite-horizon policy loss. By the
chain rule and the definition of the one-period contribution \(h_t^\phi\),
\[
    \nabla_\phi L_T^{\mathrm{pol}}(\phi)
    =
    \sum_{t=1}^{T}
    h_t^\phi
    =
    \sum_{t=1}^{T}
    (z_t^\phi)^\top\ell_{\lambda,t}^\phi .
\]
Using \(z_t^\phi=P_t^\phi Z_t^\phi\) and substituting the unrolled trace gives
\[
\begin{aligned}
    \nabla_\phi L_T^{\mathrm{pol}}(\phi)
    &=
    \sum_{t=1}^{T}
    \left(
        P_t^\phi
        \sum_{j=1}^{t-1}
        \Pi_{t,j}^\phi B_j^\phi
    \right)^\top
    \ell_{\lambda,t}^\phi                                      \\
    &=
    \sum_{t=1}^{T}
    \sum_{j=1}^{t-1}
    (B_j^\phi)^\top(\Pi_{t,j}^\phi)^\top(P_t^\phi)^\top
    \ell_{\lambda,t}^\phi                                      \\
    &=
    \sum_{j=1}^{T-1}
    (B_j^\phi)^\top
    \sum_{t=j+1}^{T}
    (\Pi_{t,j}^\phi)^\top(P_t^\phi)^\top
    \ell_{\lambda,t}^\phi .
\end{aligned}
\]
This is \eqref{eq:credit_assignment_decomposition}.
\end{proof}

\begin{proof}[Proof of Corollary~\ref{cor:expected_policy_gradient}]
Let \(u_0\in\mathcal U\) be as in the statement. Since \(\mathcal U\) is
convex and
\[
    \sup_{u\in\mathcal U}
    \big\|\nabla_u L_T^{\mathrm{pol}}(u)\big\|
    \leq M_T
\]
almost surely, the mean-value inequality gives, for every \(u\in\mathcal U\),
\[
    \big|L_T^{\mathrm{pol}}(u)\big|
    \leq
    \big|L_T^{\mathrm{pol}}(u_0)\big|
    +
    M_T\|u-u_0\|
\]
almost surely. Hence \(\mathcal J_T^{\mathrm{pol}}(u)\) is finite on
\(\mathcal U\), almost surely.

Let \(h\in\mathbb R^d\) be such that \(\phi+h\in\mathcal U\). By the
fundamental theorem of calculus applied pathwise,
\[
    L_T^{\mathrm{pol}}(\phi+h)
    -
    L_T^{\mathrm{pol}}(\phi)
    =
    \int_0^1
    \big\langle
        \nabla_u L_T^{\mathrm{pol}}(\phi+s h),
        h
    \big\rangle
    \,\mathrm ds .
\]
Subtracting
\(\langle\nabla_u L_T^{\mathrm{pol}}(\phi),h\rangle\) and taking conditional
expectations gives
\[
\begin{aligned}
    &\mathcal J_T^{\mathrm{pol}}(\phi+h)
    -
    \mathcal J_T^{\mathrm{pol}}(\phi)
    -
    \Big\langle
        \mathsf E_0[
            \nabla_u L_T^{\mathrm{pol}}(\phi)
        ],
        h
    \Big\rangle                                                    \\
    &\qquad =
    \mathsf E_0\!\left[
        \int_0^1
        \Big\langle
            \nabla_u L_T^{\mathrm{pol}}(\phi+s h)
            -
            \nabla_u L_T^{\mathrm{pol}}(\phi),
            h
        \Big\rangle
        \,\mathrm ds
    \right].
\end{aligned}
\]
Take any sequence \(h_n\to0\) and divide by \(\|h_n\|\). For almost every
\(\omega\) the continuity of \(u\mapsto \nabla_u L_T^{\mathrm{pol}}(u,\omega)\)
makes the rescaled integrand converge to zero, and it is dominated by
\(2M_T\), which is conditionally integrable since \(\mathsf E_0[M_T]<\infty\);
the same domination makes \(\mathsf E_0[\nabla_\phi L_T^{\mathrm{pol}}(\phi)]\)
almost surely finite. Conditional dominated convergence along \(h_n\) gives a
zero limit, the same for every sequence by continuity, so
\[
    \mathcal J_T^{\mathrm{pol}}(\phi+h)
    -
    \mathcal J_T^{\mathrm{pol}}(\phi)
    =
    \Big\langle
        \mathsf E_0[
            \nabla_u L_T^{\mathrm{pol}}(\phi)
        ],
        h
    \Big\rangle
    +
    o(\|h\|).
\]
Thus \(\mathcal J_T^{\mathrm{pol}}\) is differentiable at \(\phi\), with
\[
    \nabla_\phi \mathcal J_T^{\mathrm{pol}}(\phi)
    =
    \mathsf E_0[
        \nabla_\phi L_T^{\mathrm{pol}}(\phi)
    ].
\]
Using the pathwise identity
\[
    \nabla_\phi L_T^{\mathrm{pol}}(\phi)
    =
    \sum_{t=1}^{T} h_t^\phi
    =
    \sum_{t=1}^{T}
    (z_t^\phi)^\top\ell_{\lambda,t}^\phi
\]
gives \eqref{eq:expected_policy_gradient}.
\end{proof}

\begin{proof}[Proof of Corollary~\ref{cor:random_policy_evaluation}]
We use the standard composition property of product-measurable maps. If
\(R:\Omega\times K\to\mathbb R^p\) is
\(\mathcal F_t\otimes\mathcal B(K)\)-measurable and \(U_t\) is
\(K\)-valued and \(\mathcal F_t\)-measurable, then
\[
    \omega\mapsto R(\omega,U_t(\omega))
\]
is \(\mathcal F_t\)-measurable. Applying this property to the jointly
measurable version of \(h_t^u\) gives the first claim.

If \(U_t\) is \(\mathcal F_{t-1}\)-measurable, the same composition argument applied to the
\(\mathcal F_{t-1}\otimes\mathcal B(K)\)-measurable versions of
\[
    X_t^u,\qquad Z_t^u,\qquad z_t^u,\qquad P_t^u
\]
gives the stated \(\mathcal F_{t-1}\)-measurability. Applying the composition
argument to the \(\mathcal F_t\otimes\mathcal B(K)\)-measurable versions of
\[
    \ell_{\lambda,t}^u,\qquad h_t^u
\]
gives their \(\mathcal F_t\)-measurability.
\end{proof}

\section{Proofs for Section~\ref{sec:trace_regret}}
\label{app:trace_regret_proofs}

\begin{proof}[Proof of Proposition~\ref{prop:trace_truncation_error}]
Fix \(\phi\in\Phi_0\) and \(t\in\{1,\ldots,T\}\). If \(L\geq t-1\), then the
truncated trace in \eqref{eq:truncated_full_trace} contains all terms in the
unrolled trace \eqref{eq:unrolled_trace_pathwise}, and
\(Z_t^\phi=Z_t^{\phi,L}\). Suppose therefore that \(L<t-1\). Then
\[
    Z_t^\phi-Z_t^{\phi,L}
    =
    \sum_{j=1}^{t-L-1}
    \Pi_{t,j}^\phi B_j^\phi .
\]
By Assumption~\ref{ass:trace_stability},
\[
\begin{aligned}
    \|Z_t^\phi-Z_t^{\phi,L}\|
    &\leq
    \sum_{j=1}^{t-L-1}
    \|\Pi_{t,j}^\phi\|\,\|B_j^\phi\|        \\
    &\leq
    C_\Pi^{\mathrm{tr}} C_B^{\mathrm{tr}}
    \sum_{j=1}^{t-L-1}
    \rho_{\mathrm{tr}}^{\,t-j-1}.
\end{aligned}
\]
With \(k=t-j-1\), the last sum is bounded by
\[
    \sum_{k=L}^{t-2}\rho_{\mathrm{tr}}^k
    \leq
    \sum_{k=L}^{\infty}\rho_{\mathrm{tr}}^k
    =
    \frac{\rho_{\mathrm{tr}}^L}{1-\rho_{\mathrm{tr}}}.
\]
This proves \eqref{eq:full_trace_truncation_bound}.

Since
\[
    z_t^\phi-z_t^{\phi,L}
    =
    P_t^\phi\big(Z_t^\phi-Z_t^{\phi,L}\big),
\]
the bound \eqref{eq:predictive_trace_truncation_bound} follows from
\(\|P_t^\phi\|\leq C_P^{\mathrm{tr}}\). Finally,
\[
    \nabla_\phi \ell_t(\phi)-\widehat\nabla_\phi^{\,L}\ell_t(\phi)
    =
    (z_t^\phi-z_t^{\phi,L})^\top\ell_{\lambda,t}^\phi.
\]
Therefore,
\[
    \|\nabla_\phi \ell_t(\phi)-\widehat\nabla_\phi^{\,L}\ell_t(\phi)\|
    \leq
    \|z_t^\phi-z_t^{\phi,L}\|\,\|\ell_{\lambda,t}^\phi\|,
\]
and \eqref{eq:gradient_trace_truncation_bound} follows from
\(\|\ell_{\lambda,t}^\phi\|\leq C_\ell^{\mathrm{tr}}\).
\end{proof}

\begin{proof}[Proof of Theorem~\ref{thm:truncated_trace_regret}]
Fix \(\phi^\star\in\Phi_0\). By convexity of \(\ell_t\),
\[
    \ell_t(\phi_t)-\ell_t(\phi^\star)
    \leq
    \big\langle \nabla_\phi \ell_t(\phi_t),\phi_t-\phi^\star\big\rangle .
\]
Let
\[
    e_t^L
    =
    \widehat\nabla_\phi^{\,L}\ell_t(\phi_t)
    -
    \nabla_\phi \ell_t(\phi_t).
\]
Then
\[
\begin{aligned}
    \big\langle \nabla_\phi \ell_t(\phi_t),\phi_t-\phi^\star\big\rangle
    &=
    \big\langle
        \widehat\nabla_\phi^{\,L}\ell_t(\phi_t),
        \phi_t-\phi^\star
    \big\rangle
    -
    \big\langle e_t^L,\phi_t-\phi^\star\big\rangle  \\
    &\leq
    \big\langle
        \widehat\nabla_\phi^{\,L}\ell_t(\phi_t),
        \phi_t-\phi^\star
    \big\rangle
    +
    D_\Phi\varepsilon_L ,
\end{aligned}
\]
because \(\|\phi_t-\phi^\star\|\leq D_\Phi\) and
\(\|e_t^L\|\leq\varepsilon_L\).

By non-expansiveness of Euclidean projection,
\[
    \|\phi_{t+1}-\phi^\star\|^2
    \leq
    \big\|
        \phi_t-\mu\widehat\nabla_\phi^{\,L}\ell_t(\phi_t)
        -\phi^\star
    \big\|^2 .
\]
Expanding the square and rearranging gives
\[
    \big\langle
        \widehat\nabla_\phi^{\,L}\ell_t(\phi_t),
        \phi_t-\phi^\star
    \big\rangle
    \leq
    \frac{
        \|\phi_t-\phi^\star\|^2
        -
        \|\phi_{t+1}-\phi^\star\|^2
    }{2\mu}
    +
    \frac{\mu}{2}
    \big\|
        \widehat\nabla_\phi^{\,L}\ell_t(\phi_t)
    \big\|^2 .
\]
Using
\(\|\widehat\nabla_\phi^{\,L}\ell_t(\phi_t)\|\leq G\), summing over
\(t=1,\ldots,T\), and telescoping the squared-distance term yields
\[
    \sum_{t=1}^{T}
    \{\ell_t(\phi_t)-\ell_t(\phi^\star)\}
    \leq
    \frac{\|\phi_1-\phi^\star\|^2}{2\mu}
    +
    \frac{\mu T G^2}{2}
    +
    D_\Phi T\varepsilon_L .
\]
Finally, \(\|\phi_1-\phi^\star\|\leq D_\Phi\), which proves
\eqref{eq:truncated_trace_regret_bound}.
\end{proof}

\begin{proof}[Proof of Corollary~\ref{cor:dynamic_regret}]
The per-step inequalities in the proof of
Theorem~\ref{thm:truncated_trace_regret} hold verbatim with \(\phi^\star\) replaced
by \(\phi^\star_t\), giving
\[
    \ell_t(\phi_t)-\ell_t(\phi^\star_t)
    \leq
    \frac{\|\phi_t-\phi^\star_t\|^2-\|\phi_{t+1}-\phi^\star_t\|^2}{2\mu}
    +\frac{\mu}{2}\big\|\widehat\nabla_\phi^{\,L}\ell_t(\phi_t)\big\|^2
    +D_\Phi\varepsilon_L .
\]
Summing over \(t=1,\ldots,T\) and using
\(\|\widehat\nabla_\phi^{\,L}\ell_t(\phi_t)\|\leq G\), it remains to bound
\(S=\sum_{t=1}^{T}\{\|\phi_t-\phi^\star_t\|^2-\|\phi_{t+1}-\phi^\star_t\|^2\}\).
Re-indexing,
\[
    S
    =
    \|\phi_1-\phi^\star_1\|^2-\|\phi_{T+1}-\phi^\star_T\|^2
    +\sum_{t=1}^{T-1}\big\{\|\phi_{t+1}-\phi^\star_{t+1}\|^2-\|\phi_{t+1}-\phi^\star_t\|^2\big\}.
\]
Each summand equals
\(\langle \phi^\star_t-\phi^\star_{t+1},\,2\phi_{t+1}-\phi^\star_t-\phi^\star_{t+1}\rangle\),
which is at most \(2D_\Phi\|\phi^\star_{t+1}-\phi^\star_t\|\) because
\(\phi_{t+1},\phi^\star_t,\phi^\star_{t+1}\in\Phi_0\) and
\(\|2\phi_{t+1}-\phi^\star_t-\phi^\star_{t+1}\|\leq 2D_\Phi\). Hence
\(S\leq D_\Phi^2+2D_\Phi P_T\), and \eqref{eq:dynamic_regret_bound} follows.
\end{proof}

\begin{proof}[Proof of Corollary~\ref{cor:logarithmic_trace_length}]
Substituting \(\mu=D_\Phi/(G\sqrt T)\) into
\eqref{eq:truncated_trace_regret_bound} gives
\[
    \frac{D_\Phi^2}{2\mu}
    +
    \frac{\mu T G^2}{2}
    =
    D_\Phi G\sqrt T .
\]
Since \(\varepsilon_L=G\rho_{\mathrm{tr}}^L\), this proves
\eqref{eq:log_trace_precondition}. The condition on \(L\) is equivalent to
\(\rho_{\mathrm{tr}}^L\leq T^{-1/2}\), because
\(\rho_{\mathrm{tr}}\in(0,1)\). Substituting this inequality into the second
term in \eqref{eq:log_trace_precondition} gives
\eqref{eq:log_trace_regret_bound}.
\end{proof}

\begin{proof}[Proof of Proposition~\ref{prop:trace_length_mse_decomposition}]
By \eqref{eq:lag_credit_sum},
\[
    h_t^{\phi,L}
    =
    \sum_{k=0}^{L-1}C_{t,k}^\phi,
    \qquad
    g_t^\phi
    =
    \sum_{k\geq0}\overline{C}_{t,k}^\phi .
\]
Using the decomposition
\(C_{t,k}^\phi=\overline{C}_{t,k}^\phi+\xi_{t,k}^\phi\), we obtain
\[
    h_t^{\phi,L}-g_t^\phi
    =
    \sum_{k=0}^{L-1}\xi_{t,k}^\phi
    -
    \sum_{k\geq L}\overline{C}_{t,k}^\phi .
\]
Set
\[
    S_{t,L}^\phi
    :=
    \sum_{k=0}^{L-1}\xi_{t,k}^\phi,
    \qquad
    R_{t,L}^\phi
    :=
    \sum_{k\geq L}\overline{C}_{t,k}^\phi .
\]
Then
\[
    h_t^{\phi,L}-g_t^\phi
    =
    S_{t,L}^\phi-R_{t,L}^\phi .
\]
Because \(S_{t,L}^\phi\) is a sum of the conditionally mean-zero terms
\(\xi_{t,k}^\phi\),
\[
    \mathsf E[S_{t,L}^\phi\mid\mathcal H_t]=0,
\]
whereas \(R_{t,L}^\phi\) is \(\mathcal H_t\)-measurable. Pulling this
\(\mathcal H_t\)-measurable factor out of the conditional expectation, the cross
term \(-2\langle\mathsf E[S_{t,L}^\phi\mid\mathcal H_t],R_{t,L}^\phi\rangle\)
vanishes. Therefore,
\[
\begin{aligned}
    \mathsf E\!\left[
        \|h_t^{\phi,L}-g_t^\phi\|^2
        \,\middle|\,\mathcal H_t
    \right]
    &=
    \mathsf E\!\left[
        \|S_{t,L}^\phi-R_{t,L}^\phi\|^2
        \,\middle|\,\mathcal H_t
    \right] \\
    &=
    \mathsf E\!\left[
        \|S_{t,L}^\phi\|^2
        \,\middle|\,\mathcal H_t
    \right]
    +
    \|R_{t,L}^\phi\|^2,
\end{aligned}
\]
because the cross term is
\[
    -2\left\langle
        \mathsf E[S_{t,L}^\phi\mid\mathcal H_t],
        R_{t,L}^\phi
    \right\rangle
    =
    0.
\]
This proves \eqref{eq:trace_length_mse_identity}.

Subtracting \eqref{eq:trace_length_mse_identity} at \(L\) from the same identity
at \(L+1\) gives
\[
\begin{aligned}
    &\mathsf E\!\left[
        \|h_t^{\phi,L+1}-g_t^\phi\|^2
        \,\middle|\,\mathcal H_t
    \right]
    -
    \mathsf E\!\left[
        \|h_t^{\phi,L}-g_t^\phi\|^2
        \,\middle|\,\mathcal H_t
    \right] \\
    &\qquad =
    \|R_{t,L+1}^\phi\|^2-\|R_{t,L}^\phi\|^2
    +
    \mathcal V_{t,L+1}^\phi-\mathcal V_{t,L}^\phi .
\end{aligned}
\]
The left-hand side is negative if and only if
\eqref{eq:exact_marginal_trace_rule} holds.

Finally,
\[
    R_{t,L+1}^\phi
    =
    R_{t,L}^\phi-\overline{C}_{t,L}^\phi .
\]
Hence
\[
\begin{aligned}
    \|R_{t,L}^\phi\|^2-\|R_{t,L+1}^\phi\|^2
    &=
    \|R_{t,L}^\phi\|^2
    -
    \|R_{t,L}^\phi-\overline{C}_{t,L}^\phi\|^2 \\
    &=
    2\langle R_{t,L}^\phi,\overline{C}_{t,L}^\phi\rangle
    -
    \|\overline{C}_{t,L}^\phi\|^2,
\end{aligned}
\]
which proves \eqref{eq:exact_bias_reduction_alignment}.
\end{proof}

\begin{proof}[Proof of Corollary~\ref{cor:trace_length_envelope}]
By Proposition~\ref{prop:trace_length_mse_decomposition},
\[
    \mathsf E\!\left[
        \|h_t^{\phi,L}-g_t^\phi\|^2
        \,\middle|\,\mathcal H_t
    \right]
    =
    \|R_{t,L}^\phi\|^2+\mathcal V_{t,L}^\phi .
\]
The envelope \eqref{eq:directional_bias_envelope} gives
\[
    \|R_{t,L}^\phi\|^2
    \leq
    (\mathfrak B_t^\phi)^2\rho_{\mathrm{sig}}^{2L}.
\]
It remains to bound the conditional variance term. Expanding the squared norm,
\[
    \mathcal V_{t,L}^\phi
    =
    \sum_{k=0}^{L-1}
    \sum_{\ell=0}^{L-1}
    \mathsf E\!\left[
        \langle \xi_{t,k}^\phi,\xi_{t,\ell}^\phi\rangle
        \,\middle|\,\mathcal H_t
    \right].
\]
Using \eqref{eq:trace_noise_covariance_envelope} and taking absolute values,
\[
    \mathcal V_{t,L}^\phi
    \leq
    v_t^\phi
    \sum_{k=0}^{L-1}
    \sum_{\ell=0}^{L-1}
    \rho_{\mathrm{noise}}^{k+\ell}\gamma_{|k-\ell|}.
\]
The diagonal terms are bounded by
\[
    v_t^\phi \gamma_0
    \sum_{k=0}^{L-1}\rho_{\mathrm{noise}}^{2k}.
\]
For the off-diagonal terms, group the pairs by
\(h=|\ell-k|\geq1\) (each unordered pair counted twice, giving the factor
\(2\)). Since all summands are nonnegative, extending the inner sum to
\(k\leq L-1\) and the outer sum to \(h\to\infty\) only enlarges the bound:
\[
\begin{aligned}
    2v_t^\phi
    \sum_{h=1}^{L-1}
    \gamma_h
    \sum_{k=0}^{L-1-h}
    \rho_{\mathrm{noise}}^{2k+h}
    &\leq
    2v_t^\phi
    \left(
        \sum_{h=1}^{\infty}\gamma_h\rho_{\mathrm{noise}}^h
    \right)
    \sum_{k=0}^{L-1}\rho_{\mathrm{noise}}^{2k}.
\end{aligned}
\]
Combining the diagonal and off-diagonal bounds with
\eqref{eq:trace_noise_covariance_sum} gives
\[
    \mathcal V_{t,L}^\phi
    \leq
    v_t^\phi \Xi_\rho
    \sum_{k=0}^{L-1}\rho_{\mathrm{noise}}^{2k}.
\]
This proves \eqref{eq:trace_length_mse_envelope}.

It remains to minimise the envelope in the interior case. Write
\[
    b_t^\phi:=(\mathfrak B_t^\phi)^2,
    \qquad
    c_t^\phi:=v_t^\phi \Xi_\rho,
    \qquad
    r:=\rho_{\mathrm{noise}}.
\]
For \(L\geq1\),
\[
\begin{aligned}
    Q_t^\phi(L+1)-Q_t^\phi(L)
    &=
    b_t^\phi\rho_{\mathrm{sig}}^{2(L+1)}
    -
    b_t^\phi\rho_{\mathrm{sig}}^{2L}
    +
    c_t^\phi r^{2L} \\
    &=
    -b_t^\phi(1-\rho_{\mathrm{sig}}^2)
    \rho_{\mathrm{sig}}^{2L}
    +
    c_t^\phi r^{2L}.
\end{aligned}
\]
Since \(0<\rho_{\mathrm{sig}}<r\leq1\), \(b_t^\phi>0\), and
\(c_t^\phi>0\),
\[
    Q_t^\phi(L+1)-Q_t^\phi(L)<0
\]
if and only if
\[
    L
    <
    \frac{
        \log\!\left\{
            b_t^\phi(1-\rho_{\mathrm{sig}}^2)/c_t^\phi
        \right\}
    }{
        2\log(r/\rho_{\mathrm{sig}})
    }
    =
    \tau_t^\phi .
\]
Thus the envelope decreases for integer \(L<\tau_t^\phi\), increases for
integer \(L>\tau_t^\phi\), and is flat between two adjacent lengths only when
\(\tau_t^\phi\) is itself an integer. Hence the smallest integer minimiser over
\(L\geq1\) is
\[
    \max\{1,\lceil\tau_t^\phi\rceil\},
\]
which proves \eqref{eq:trace_length_envelope_minimiser}.
\end{proof}

\section{Proofs for Section~\ref{sec:stale_traces}}
\label{app:stale_trace_proofs}

\begin{proof}[Proof of Lemma~\ref{lem:window_path_discrepancy}]
At \(k=a_t\), the bound is zero because
\(X_{a_t\mid t}^{\mathrm R}=\bar X_{a_t}\). Suppose the bound holds at some
\(k\in\{a_t,\ldots,t-1\}\). Using the two Lipschitz bounds in
\eqref{eq:window_state_policy_lipschitz},
\[
\begin{aligned}
    \|X_{k+1\mid t}^{\mathrm R}-\bar X_{k+1}\|
    &=
    \|F(X_{k\mid t}^{\mathrm R},y_k,\phi_t)
      -F(\bar X_k,y_k,\phi_k)\| \\
    &\leq
    \rho_{\mathrm{win}}
    \|X_{k\mid t}^{\mathrm R}-\bar X_k\|
    +
    L_F\|\phi_t-\phi_k\|.
\end{aligned}
\]
Substituting the induction hypothesis gives
\[
\begin{aligned}
    \|X_{k+1\mid t}^{\mathrm R}-\bar X_{k+1}\|
    &\leq
    L_F
    \sum_{\ell=a_t}^{k-1}
    \rho_{\mathrm{win}}^{\,k-\ell}
    \|\phi_t-\phi_\ell\|
    +
    L_F\|\phi_t-\phi_k\| \\
    &=
    L_F
    \sum_{\ell=a_t}^{k}
    \rho_{\mathrm{win}}^{\,k-\ell}
    \|\phi_t-\phi_\ell\|.
\end{aligned}
\]
This is \eqref{eq:window_path_discrepancy} with \(k+1\) in place of \(k\).
\end{proof}

\begin{proof}[Proof of Theorem~\ref{thm:stored_trace_staleness}]
We first record a uniform trace bound. From
\eqref{eq:stored_window_trace}, \eqref{eq:window_jacobian_bounds}, and
\(\|\bar B_k\|\leq C_B^{\mathrm{win}}\),
\[
    \|\widetilde Z_k^L\|
    \leq
    C_B^{\mathrm{win}}
    \sum_{j=a_t}^{k-1}
    \rho_{\mathrm{win}}^{\,k-1-j}
    \leq
    \frac{C_B^{\mathrm{win}}}{1-\rho_{\mathrm{win}}}.
\]
Applying the window Jacobian bounds \eqref{eq:window_jacobian_bounds} and the
forcing bound \(C_B^{\mathrm{win}}\) to the refreshed-window trace recursion
\eqref{eq:refreshed_window_trace} in the same way gives
\[
    \|Z_{k\mid t}^{\mathrm R,L}\|
    \leq
    \frac{C_B^{\mathrm{win}}}{1-\rho_{\mathrm{win}}}.
\]

Set
\[
    E_k:=\|Z_{k\mid t}^{\mathrm R,L}-\widetilde Z_k^L\|.
\]
Since both traces are initialised at zero at \(a_t\), \(E_{a_t}=0\). From
\eqref{eq:refreshed_window_trace} and \eqref{eq:stored_window_trace},
\[
\begin{aligned}
    Z_{k+1\mid t}^{\mathrm R,L}-\widetilde Z_{k+1}^L
    &=
    A_{k\mid t}^{\mathrm R}
    \big(Z_{k\mid t}^{\mathrm R,L}-\widetilde Z_k^L\big) \\
    &\quad+
    \big(A_{k\mid t}^{\mathrm R}-\bar A_k\big)\widetilde Z_k^L
    +
    \big(B_{k\mid t}^{\mathrm R}-\bar B_k\big).
\end{aligned}
\]
The Jacobians \(A_{k\mid t}^{\mathrm R}=D_xF(X_{k\mid t}^{\mathrm R},y_k,\phi_t)\)
and \(\bar A_k=D_xF(\bar X_k,y_k,\phi_k)\) differ in both the state and the
policy argument, so \eqref{eq:window_jacobian_lipschitz} gives
\(\|A_{k\mid t}^{\mathrm R}-\bar A_k\|\leq L_A\{\|X_{k\mid t}^{\mathrm R}-\bar X_k\|+\|\phi_t-\phi_k\|\}\),
and the same bound with \(L_B\) for \(\|B_{k\mid t}^{\mathrm R}-\bar B_k\|\). With
\(\|A_{k\mid t}^{\mathrm R}\|\leq\rho_{\mathrm{win}}\) from
\eqref{eq:window_jacobian_bounds} and the trace bound
\(\|\widetilde Z_k^L\|\leq C_B^{\mathrm{win}}/(1-\rho_{\mathrm{win}})\) above,
taking norms in the recursion gives
\[
    E_{k+1}
    \leq
    \rho_{\mathrm{win}}E_k
    +
    C_{\mathrm{Z}}
    \left\{
        \|X_{k\mid t}^{\mathrm R}-\bar X_k\|
        +
        \|\phi_t-\phi_k\|
    \right\},
\]
where the state and policy coefficients coincide at
\[
    C_{\mathrm{Z}}
    =
    L_B+
    \frac{L_A C_B^{\mathrm{win}}}{1-\rho_{\mathrm{win}}}.
\]
Iterating this inequality gives
\[
    E_t
    \leq
    C_{\mathrm{Z}}
    \sum_{k=a_t}^{t-1}
    \rho_{\mathrm{win}}^{\,t-1-k}
    \left\{
        \|X_{k\mid t}^{\mathrm R}-\bar X_k\|
        +
        \|\phi_t-\phi_k\|
    \right\}.
\]

The direct policy term is
\[
    \sum_{k=a_t}^{t-1}
    \rho_{\mathrm{win}}^{\,t-1-k}
    \|\phi_t-\phi_k\|
    =
    \sum_{r=1}^{L}
    \rho_{\mathrm{win}}^{\,r-1}\Delta_{t,r}.
\]
For the state term, Lemma~\ref{lem:window_path_discrepancy} gives
\[
\begin{aligned}
    &\sum_{k=a_t}^{t-1}
    \rho_{\mathrm{win}}^{\,t-1-k}
    \|X_{k\mid t}^{\mathrm R}-\bar X_k\| \\
    &\qquad\leq
    L_F
    \sum_{k=a_t}^{t-1}
    \rho_{\mathrm{win}}^{\,t-1-k}
    \sum_{\ell=a_t}^{k-1}
    \rho_{\mathrm{win}}^{\,k-1-\ell}
    \|\phi_t-\phi_\ell\|.
\end{aligned}
\]
Changing the order of summation yields
\[
    L_F
    \sum_{\ell=a_t}^{t-2}
    (t-1-\ell)\rho_{\mathrm{win}}^{\,t-2-\ell}
    \|\phi_t-\phi_\ell\|
    =
    L_F
    \sum_{r=2}^{L}
    (r-1)\rho_{\mathrm{win}}^{\,r-2}\Delta_{t,r}.
\]
Combining the direct and state-propagation terms gives
\[
    E_t
    \leq
    C_{\mathrm{Z}}\mathcal S_{t,L},
\]
which is \eqref{eq:stored_trace_staleness_bound}.
\end{proof}

\begin{proof}[Proof of Corollary~\ref{cor:trace_gradient_staleness}]
Write
\[
    h_t^{{\mathrm R},L}
    =
    \big(Z_{t\mid t}^{\mathrm R,L}\big)^\top
    \big(P_{t\mid t}^{\mathrm R}\big)^\top
    \ell_{\lambda,t\mid t}^{\mathrm R},
    \qquad
    \widetilde h_t^L
    =
    \big(\widetilde Z_t^L\big)^\top
    \bar P_t^\top
    \bar\ell_{\lambda,t}.
\]
Then
\[
\begin{aligned}
    \|h_t^{{\mathrm R},L}-\widetilde h_t^L\|
    &\leq
    C_P^{\mathrm{win}}C_\ell^{\mathrm{win}}
    \|Z_{t\mid t}^{\mathrm R,L}-\widetilde Z_t^L\|  \\
    &\quad+
    \|\widetilde Z_t^L\|
    \left\|
        \big(P_{t\mid t}^{\mathrm R}\big)^\top
        \ell_{\lambda,t\mid t}^{\mathrm R}
        -
        \bar P_t^\top\bar\ell_{\lambda,t}
    \right\|.
\end{aligned}
\]
The first term is bounded by
Theorem~\ref{thm:stored_trace_staleness}. Also,
\[
    \|\widetilde Z_t^L\|
    \leq
    M_Z
    :=
    \frac{C_B^{\mathrm{win}}}{1-\rho_{\mathrm{win}}}.
\]
For the terminal factor,
\[
\begin{aligned}
    &\left\|
        \big(P_{t\mid t}^{\mathrm R}\big)^\top
        \ell_{\lambda,t\mid t}^{\mathrm R}
        -
        \bar P_t^\top\bar\ell_{\lambda,t}
    \right\| \\
    &\qquad\leq
    C_\ell^{\mathrm{win}}
    \|P_{t\mid t}^{\mathrm R}-\bar P_t\|
    +
    C_P^{\mathrm{win}}
    \|\ell_{\lambda,t\mid t}^{\mathrm R}-\bar\ell_{\lambda,t}\|  \\
    &\qquad\leq
    \big(
        C_\ell^{\mathrm{win}}L_P
        +
        C_P^{\mathrm{win}}L_\ell
    \big)
    \|X_{t\mid t}^{\mathrm R}-\bar X_t\|.
\end{aligned}
\]
By Lemma~\ref{lem:window_path_discrepancy},
\[
    \|X_{t\mid t}^{\mathrm R}-\bar X_t\|
    \leq
    L_F
    \sum_{r=1}^{L}
    \rho_{\mathrm{win}}^{\,r-1}\Delta_{t,r}
    \leq
    L_F\mathcal S_{t,L}.
\]
Combining these inequalities gives
\eqref{eq:trace_gradient_staleness_bound}.
\end{proof}

\begin{proof}[Proof of Corollary~\ref{cor:slow_policy_movement}]
The step-size condition implies, for \(r\geq1\),
\[
    \Delta_{t,r}
    =
    \|\phi_t-\phi_{t-r}\|
    \leq
    \sum_{q=1}^{r}
    \|\phi_{t-q+1}-\phi_{t-q}\|
    \leq
    r\Gamma .
\]
Therefore,
\[
    \mathcal S_{t,L}
    \leq
    \Gamma
    \sum_{r=1}^{L}r\rho_{\mathrm{win}}^{\,r-1}
    +
    L_F\Gamma
    \sum_{r=2}^{L}r(r-1)\rho_{\mathrm{win}}^{\,r-2}.
\]
Extending the finite sums to infinite sums gives
\[
    \sum_{r=1}^{\infty}r\rho_{\mathrm{win}}^{\,r-1}
    =
    \frac{1}{(1-\rho_{\mathrm{win}})^2},
    \qquad
    \sum_{r=2}^{\infty}r(r-1)\rho_{\mathrm{win}}^{\,r-2}
    =
    \frac{2}{(1-\rho_{\mathrm{win}})^3}.
\]
The claim follows from Corollary~\ref{cor:trace_gradient_staleness}.
\end{proof}

\begin{proof}[Proof of Theorem~\ref{thm:stored_trace_regret}]
The proof is the projection argument of
Theorem~\ref{thm:truncated_trace_regret}, with one additional error term. By
convexity of \(\ell_t\),
\[
    \ell_t(\phi_t)-\ell_t(\phi^\star)
    \leq
    \big\langle \nabla_\phi \ell_t(\phi_t),\phi_t-\phi^\star\big\rangle .
\]
Adding and subtracting \(\widehat\nabla_\phi^{\,L}\ell_t(\phi_t)\) and
\(\widetilde h_t^L\) gives
\[
    \nabla_\phi \ell_t(\phi_t)
    =
    \widetilde h_t^L
    +
    \{\widehat\nabla_\phi^{\,L}\ell_t(\phi_t)-\widetilde h_t^L\}
    +
    \{\nabla_\phi \ell_t(\phi_t)-\widehat\nabla_\phi^{\,L}\ell_t(\phi_t)\}.
\]
Using \(\|\phi_t-\phi^\star\|\leq D_\Phi\), the truncation bound
\(\|\nabla_\phi \ell_t(\phi_t)-\widehat\nabla_\phi^{\,L}\ell_t(\phi_t)\|
\leq\varepsilon_L\) from \eqref{eq:trace_regret_constants}, and the
definition of \(\delta_t^{\mathrm{stale}}\),
\[
    \ell_t(\phi_t)-\ell_t(\phi^\star)
    \leq
    \big\langle \widetilde h_t^L,\phi_t-\phi^\star\big\rangle
    +
    D_\Phi\delta_t^{\mathrm{stale}}
    +
    D_\Phi\varepsilon_L .
\]
By non-expansiveness of the Euclidean projection,
\[
    \big\langle \widetilde h_t^L,\phi_t-\phi^\star\big\rangle
    \leq
    \frac{\|\phi_t-\phi^\star\|^2-\|\phi_{t+1}-\phi^\star\|^2}{2\mu}
    +
    \frac{\mu}{2}\|\widetilde h_t^L\|^2 .
\]
Summing over \(t=1,\ldots,T\), telescoping the squared-distance terms, and
using \(\|\phi_1-\phi^\star\|\leq D_\Phi\) and
\(\|\widetilde h_t^L\|\leq\widetilde G\) proves
\eqref{eq:stored_trace_regret_bound}.
\end{proof}

\section{Proofs for Section~\ref{sec:quasi_traces}}
\label{app:quasi_trace_proofs}

\begin{proof}[Proof of Proposition~\ref{prop:quasi_stability}]
The product bound \eqref{eq:quasi_product_bound} is submultiplicativity of the
operator norm together with \(\|\widehat A_t\|\leq\widehat\rho\). Unrolling
\eqref{eq:quasi_trace_recursion} from \(Z^{\mathrm Q}_1=0\) gives
\(Z^{\mathrm Q}_t=\sum_{j=1}^{t-1}\widehat\Pi_{t,j}B_j^\phi\), so
\(\|Z^{\mathrm Q}_t\|\leq\sum_{j=1}^{t-1}\widehat\rho^{\,t-1-j}\|B_j^\phi\|\)
almost surely. Minkowski's inequality in \(L^p\) gives
\[
    \big(\mathsf E\|Z^{\mathrm Q}_t\|^p\big)^{1/p}
    \leq
    \sum_{j=1}^{t-1}\widehat\rho^{\,t-1-j}
    \big(\mathsf E\|B_j^\phi\|^p\big)^{1/p}
    \leq
    \frac{1}{1-\widehat\rho}\sup_{j\geq1}
    \big(\mathsf E\|B_j^\phi\|^p\big)^{1/p},
\]
which is \eqref{eq:quasi_moment_bound}.
\end{proof}

\begin{proof}[Proof of Proposition~\ref{prop:curvature_gap}]
Subtracting the trace recursion \eqref{eq:trace_recursion} from the quasi-trace
recursion \eqref{eq:quasi_trace_recursion}, and using that both share the
forcing \(B_t^\phi\),
\[
    D_{t+1}
    =
    \widehat A_t Z^{\mathrm Q}_t-A_t^\phi Z_t^\phi
    =
    \widehat A_t(Z^{\mathrm Q}_t-Z_t^\phi)
    +(\widehat A_t-A_t^\phi)Z_t^\phi
    =
    \widehat A_t D_t-\xi_t Z_t^\phi .
\]
Iterating from \(D_1=0\) gives the unrolled form
\(D_t=-\sum_{j=1}^{t-1}\widehat\Pi_{t,j}\xi_j Z_j^\phi\). The pathwise bound
follows from \eqref{eq:quasi_product_bound} and the geometric sum
\(\sum_{j=1}^{t-1}\widehat\rho^{\,t-1-j}\leq(1-\widehat\rho)^{-1}\); the
\(L^2\) bound follows by Minkowski as in
Proposition~\ref{prop:quasi_stability}.
\end{proof}

\begin{proof}[Proof of Proposition~\ref{prop:mean_preservation}]
With deterministic transport the products \(\widehat\Pi_{t,j}\) are
non-random, so by \eqref{eq:curvature_gap_recursion}
\(\mathsf E[D_t]=-\sum_{j=1}^{t-1}\widehat\Pi_{t,j}\mathsf E[\xi_jZ_j^\phi]\).
The trace \(Z_j^\phi\) is \(\mathcal F_{j-1}\)-measurable, so the tower
property gives
\(\mathsf E[\xi_jZ_j^\phi]
=\mathsf E[\mathsf E_{j-1}[\xi_j]\,Z_j^\phi]
=\mathsf E[m_jZ_j^\phi]=0\) under the matching condition \(m_j=0\). Hence
\(\mathsf E[D_t]=0\).
\end{proof}

\begin{proof}[Proof of Theorem~\ref{thm:variance_dominance}]
Unroll both recursions. With
\(\Pi_{t,j}=\prod_{l=j+1}^{t-1}(a+cu_l)\) and
\(\widehat\Pi_{t,j}=a^{t-1-j}\),
\[
    Z_t^\phi=b\sum_{j=1}^{t-1}\Pi_{t,j}u_j,
    \qquad
    Z^{\mathrm Q}_t=b\sum_{j=1}^{t-1}a^{t-1-j}u_j .
\]

\emph{(i)} Each summand carries the factor \(u_j\), which is independent of
\(\Pi_{t,j}\) (a function of \(u_l\), \(l>j\)) and of \(a^{t-1-j}\); since
\(\mathsf E u_j=0\), both means are zero.

\emph{(ii)} By independence and \(\mathsf E u_j=0\), the cross terms vanish and
\(\Var(Z^{\mathrm Q}_t)=b^2\sigma^2\sum_{j=1}^{t-1}a^{2(t-1-j)}\), a geometric
sum equal to the stated expression.

\emph{(iii)} Write \(T_j=b\Pi_{t,j}u_j\). For \(j<k\), the product
\(\mathsf E[T_jT_k]\) factorises by independence into a product that contains
the factor \(\mathsf E[u_j]=0\), so all cross terms vanish. The diagonal terms
are
\(\mathsf E[T_j^2]=b^2\sigma^2\prod_{l>j}\mathsf E[(a+cu_l)^2]
=b^2\sigma^2\rho_2^{\,t-1-j}\), using
\(\mathsf E[(a+cu_l)^2]=a^2+c^2\sigma^2=\rho_2\). Summing the geometric series
gives (iii), with the limit \(b^2\sigma^2(t-1)\) at \(\rho_2=1\).

\emph{(iv)} Since \(\rho_2=a^2+c^2\sigma^2\geq a^2\), comparing (ii) and (iii)
term by term gives \(\Var(Z_t^\phi)\geq\Var(Z^{\mathrm Q}_t)\), strict for
\(t\geq3\) when \(c^2\sigma^2>0\). The ratio of the lag-\(k\) diagonal terms is
\(\rho_2^{k}/a^{2k}=(1+c^2\sigma^2/a^2)^k\).

\emph{(v)} If \(\rho_2=1\) the closed form in (iii) is \(b^2\sigma^2(t-1)\),
which diverges; if \(\rho_2>1\) the leading term
\(b^2\sigma^2\rho_2^{\,t-1}/(\rho_2-1)\) diverges. In both cases
\(\Var(Z_t^\phi)\to\infty\), while the series in
(ii) is bounded by \(b^2\sigma^2/(1-a^2)\) since \(a^2<1\).

\emph{(vi)} Replacing \(c\) by \(wc\) gives
\(\rho_2(w)=a^2+w^2c^2\sigma^2\), nondecreasing in \(w\); each term of (iii)
is nondecreasing in \(\rho_2\), hence so is \(\Var(Z^{(w)}_t)\).
\end{proof}

\begin{proof}[Proof of Corollary~\ref{cor:poisson_threshold}]
Substitute \(a=\beta-\alpha\), \(c=-\alpha\), \(\sigma^2=1/\chi\) into
\(\rho_2=a^2+c^2\sigma^2\) of Theorem~\ref{thm:variance_dominance}. By
Theorem~\ref{thm:variance_dominance}(iii) and~(v), \(\Var(Z_t^\phi)\) is bounded
in \(t\) when \(\rho_2<1\) and diverges when \(\rho_2\geq1\), so divergence is
equivalent to \(\rho_2\geq1\). The condition \(\rho_2\geq1\) reads
\((\beta-\alpha)^2+\alpha^2/\chi\geq1\), i.e.\
\(\chi\leq\alpha^2/\{1-(\beta-\alpha)^2\}=\chi^\star\), which is the stated
equivalence. The amplification
factor is \((1+c^2\sigma^2/a^2)^k=\{1+\alpha^2/(\chi(\beta-\alpha)^2)\}^k\).
\end{proof}

\begin{proof}[Proof of Theorem~\ref{thm:quasi_regret}]
The argument is that of Theorem~\ref{thm:truncated_trace_regret}, with the
exact signal replaced by the truncated quasi signal. By convexity,
\(\ell_t(\phi_t)-\ell_t(\phi^\star)\leq\langle\nabla_\phi \ell_t(\phi_t),
\phi_t-\phi^\star\rangle\). Decompose
\[
    \nabla_\phi \ell_t(\phi_t)
    =h^{\mathrm Q,L}_t
    +\{h^{\mathrm Q}_t-h^{\mathrm Q,L}_t\}
    +\{\nabla_\phi \ell_t(\phi_t)-h^{\mathrm Q}_t\}.
\]
The discarded part of the truncated quasi-trace is
\(\sum_{j<t-L}\widehat\Pi_{t,j}B_j^\phi\), of norm at most
\(C_B^{\mathrm{tr}}\widehat\rho^{\,L}/(1-\widehat\rho)\) by
\eqref{eq:quasi_product_bound}; multiplying by
\(C_P^{\mathrm{tr}}C_\ell^{\mathrm{tr}}\) bounds the first brace by
\(\widehat\varepsilon_L\). The third brace equals
\(-(P_t^\phi D_t)^\top\ell_{\lambda,t}^\phi\) in norm at most
\(\delta^{\mathrm{curv}}_t\). With \(\|\phi_t-\phi^\star\|\leq D_\Phi\),
\[
    \ell_t(\phi_t)-\ell_t(\phi^\star)
    \leq
    \langle h^{\mathrm Q,L}_t,\phi_t-\phi^\star\rangle
    +D_\Phi\widehat\varepsilon_L
    +D_\Phi\delta^{\mathrm{curv}}_t .
\]
Non-expansiveness of the projection gives
\(\langle h^{\mathrm Q,L}_t,\phi_t-\phi^\star\rangle
\leq\{\|\phi_t-\phi^\star\|^2-\|\phi_{t+1}-\phi^\star\|^2\}/(2\mu)
+\mu\|h^{\mathrm Q,L}_t\|^2/2\), with
\(\|h^{\mathrm Q,L}_t\|\leq\widehat G\) again by
\eqref{eq:quasi_product_bound}. Summing over \(t\) and telescoping proves
\eqref{eq:quasi_regret_bound}.
\end{proof}

\section{Data and estimation details}
\label{app:data}

The empirical panel of Section~\ref{sec:empirical} comprises twelve international
equity indices, in daily close-to-close log returns in percent
(\(r_t=100\,\Delta\log P_t\)), sourced from Yahoo Finance and held as a
self-contained copy. Table~\ref{tab:data} lists the series. Only the close is used;
open, high, and low are available but unused. A return is dropped only when the
underlying close is non-finite or non-positive, and the series carry no interior gaps
beyond this. Because trading calendars differ across exchanges, the panel is compared
cross-sectionally rather than aligned to common dates. The EURO STOXX 50 history
begins in 2007, so that series is shorter than the others.

\begin{table}[t]
\centering
\small
\begin{tabular}{@{}llllr@{}}
\toprule
Index & Ticker & Market (country) & Sample & Obs. \\
\midrule
SPX & \texttt{\textasciicircum GSPC} & S\&P 500 (US) & 2000--2024 & 6288 \\
NDX & \texttt{\textasciicircum NDX} & NASDAQ-100 (US) & 2000--2024 & 6288 \\
DJI & \texttt{\textasciicircum DJI} & Dow Jones Industrial Average (US) & 2000--2024 & 6288 \\
FTSE & \texttt{\textasciicircum FTSE} & FTSE 100 (UK) & 2000--2024 & 6313 \\
DAX & \texttt{\textasciicircum GDAXI} & DAX 40 (Germany) & 2000--2024 & 6347 \\
CAC & \texttt{\textasciicircum FCHI} & CAC 40 (France) & 2000--2024 & 6389 \\
STOXX50 & \texttt{\textasciicircum STOXX50E} & EURO STOXX 50 (Eurozone) & 2007--2024 & 4451 \\
NIKKEI & \texttt{\textasciicircum N225} & Nikkei 225 (Japan) & 2000--2024 & 6125 \\
HSI & \texttt{\textasciicircum HSI} & Hang Seng (Hong Kong) & 2000--2024 & 6159 \\
TSX & \texttt{\textasciicircum GSPTSE} & S\&P/TSX Composite (Canada) & 2000--2024 & 6278 \\
ASX & \texttt{\textasciicircum AXJO} & S\&P/ASX 200 (Australia) & 2000--2024 & 6315 \\
BVSP & \texttt{\textasciicircum BVSP} & Ibovespa (Brazil) & 2000--2024 & 6190 \\
\bottomrule
\end{tabular}
\caption{\textbf{The twelve-index equity-volatility panel.} Daily close-to-close log
returns in percent from Yahoo Finance, 2000--2024. Tickers are Yahoo symbols;
``Obs.'' is the number of returns after differencing. The EURO STOXX 50 series begins
in 2007.}
\label{tab:data}
\end{table}

Every fit minimises the cumulative predictive loss
\(L_T^{\mathrm{pol}}(\theta)=\sum_{t\ge\mathrm{burn}}\ell(y_t,\ell_t(\theta))\), the
negative predictive log-likelihood of the deterministic recursion, never a filtered
target. For the Student-\(t\) volatility filter \(\ell\) is the negative log-density
of \(t_\nu(0,e^{f})\), with the degrees of freedom \(\nu=6\) fixed. Static parameters
are estimated through an unconstrained reparametrisation with no box clipping: the
intercept \(\omega\) is free, the persistence \(\beta\in(0,1)\) is a logistic map, and
the gain scales \(a,\gamma\ge0\) are softplus maps. The gain uses the bounded logistic
link \(\alpha_t=a_{\mathrm L}+(a_{\mathrm H}-a_{\mathrm L})\,\sigma(b+g_t)\) with
bracket \([a_{\mathrm L},a_{\mathrm H}]=[10^{-4},0.5]\) and intercept \(b\), the offset
that sets the neutral gain; the unbounded exponential link is retained only as the
cautionary arm of Section~\ref{subsec:numerical_nfl}. On each series the base
parameters \((\omega,\beta)\) are estimated once by constant-gain maximum likelihood
on the pre-crisis warmup window and then frozen, after which the gain is learned
online. The gain step size and memory are selected on the same warmup and held fixed,
so no offline refit equalises the credit gradient. Optimisation uses quasi-Newton
L-BFGS for the constant-gain fit and nonlinear conjugate gradients for the adaptive
fits, from common starting values \((\omega,\beta,\alpha)=(0,0.95,0.05)\) along a
constant-to-aGAS-to-trace continuation ladder, to a gradient tolerance of
\(10^{-7}\). Paths that fail to converge are reported as such, and where the gain
memory is weakly identified the median, win fraction, and blow-up rate replace the
mean. Uncertainty is quantified by paired Monte-Carlo standard errors under common
random numbers in the simulations, with a multi-seed robustness check of the
headline, and on the panel by cross-series standard errors and by
autocorrelation-consistent Diebold--Mariano statistics.

\end{document}